\documentclass[11pt,a4paper]{article}
\usepackage[T1]{fontenc}
\usepackage{lmodern}
\usepackage[english]{babel}
\usepackage[margin=24mm]{geometry}
\usepackage{mathtools,amssymb,amsthm}
\usepackage{microtype}
\usepackage[hidelinks]{hyperref}
\hypersetup{
  pdftitle={The infinitesimal generator of the KPZ fixed point},
  pdfauthor={Lukas Gr{\"a}fner, Massimiliano Gubinelli, Nicolas Perkowski}
}

\numberwithin{equation}{section}
\newtheorem{theorem}{Theorem}[section]
\newtheorem{lemma}[theorem]{Lemma}
\newtheorem{proposition}[theorem]{Proposition}
\newtheorem{corollary}[theorem]{Corollary}
\newtheorem*{restatedlemma}{Lemma~\ref{lem:selection-trace}}
\theoremstyle{definition}
\newtheorem{definition}[theorem]{Definition}
\theoremstyle{remark}
\newtheorem{remark}[theorem]{Remark}

\newcommand{\mathd}{\mathop{}\!\mathrm{d}}
\newcommand{\affiliation}[1]{\\[2pt]\small\shortstack[c]{#1}}
\newcommand{\email}[1]{\\ \small\textit{Email:} \href{mailto:#1}{\texttt{#1}}}

\begin{document}

\title{
  The infinitesimal generator\\
  of the KPZ fixed point
}

\author{
  Lukas Gr{\"a}fner
  \affiliation{Department of Statistics, University of Warwick,\\
  Coventry CV4 7AL, United Kingdom}
  \email{lukas.grafner@warwick.ac.uk}
  \\[1.2em]
  Massimiliano Gubinelli
  \affiliation{Mathematical Institute, University of Oxford,\\
  Andrew Wiles Building, Radcliffe Observatory Quarter,\\
  Woodstock Road, Oxford OX2 6GG, United Kingdom}
  \email{massimiliano.gubinelli@maths.ox.ac.uk}
  \\[1.2em]
  Nicolas Perkowski
  \affiliation{Institut f{\"u}r Mathematik, Freie Universit{\"a}t Berlin,\\
  Arnimallee 7, 14195 Berlin, Germany\\
  and Max Planck Institute for Mathematics in the Sciences,\\
  Leipzig, Germany}
  \email{perkowski@math.fu-berlin.de}
}

\date{}
\maketitle

\begin{abstract}
  We identify the infinitesimal generator of the stationary slope of the KPZ
  fixed point on $L^2 (\mu)$, where $\mu$ is the law of a spatial white noise.
  It is the closure of the inviscid Burgers operator on a domain specified by
  a certain regularity and monotonicity condition. For weak solutions of
  inviscid Burgers whose path laws have suitable regularity, agreement in law
  with the KPZ fixed point is equivalent to vanishing of a viscosity defect.
  The monotonicity condition gives a quantitative bound on this defect. The
  weak resolvent equation admits nonzero solutions for zero right hand side if
  we do not impose the monotonicity of the solution. We relate this
  nonuniqueness to anomalous dissipation, which we prove for every nonconstant
  observable.

  We construct the semigroup by comparing stochastic Burgers evolutions at
  different viscosities, without using stochastic integrability. An energy
  estimate for the quadratic current yields a weak formulation as an energy
  Lagrangian flow. We also explore the short time asymptotics of the semigroup
  and we show that although the Ornstein--Uhlenbeck operator disappears from
  the generator in the inviscid limit, it reappears at order $t^{4 / 3}$ in
  the short-time expansion. On the scale $t^{2 / 3}$, slope increments tested
  against smooth functions converge to a fractional Brownian motion of Hurst
  parameter $2 / 3$, which is independent of the initial white noise.

  {\emph{Artificial intelligence played a central role in this work. The key
  mathematical ideas originated in the AI-generated research
  drafts~\cite{Observables,KPZCurrent,KPZKinetic} or emerged in subsequent
  interactions with large language models. We refer to the declaration at the
  end of the introduction for a detailed account of these contributions.}}
\end{abstract}

\clearpage
\tableofcontents

\section{Introduction and setup}

What equation does the KPZ fixed point satisfy? For its stationary slope there
is an answer suggested by scaling, and a simple argument against it. Consider
the stochastic Burgers equation on $\mathbb{R}$,
\[ \partial_t u = \nu \partial_{xx} u + \partial_x u^2 + \sqrt{2 \nu}
   \, \partial_x \xi, \]
started from spatial white noise, independently of the space-time white noise
$\xi$. Under the $1 : 2 : 3$ scaling the viscosity $\nu$ tends to zero. We are
left, formally, with
\[ \partial_t u = \partial_x u^2 . \]
However, the scaling limit is not an entropy solution of this equation: Taking
a two-sided Brownian motion $B$ as initial height, the entropy solution is
given by $u = \partial_x h$, where
\[ h_t (x) = \sup_{y \in \mathbb{R}} \left\{ B (y) - \frac{(x - y)^2}{4 t}
   \right\} . \]
For every $t > 0$, $h_t (x) + x^2 / (4 t)$ is convex in $x$, so that $u_t$ is
locally of bounded variation. Yet for every $\nu > 0$ the slope at time $t$ is
again white noise, which carries over to the limit $\nu \rightarrow 0$. This
shows that the stationary slope of the KPZ fixed point is not the entropy
solution of the inviscid Burgers equation, as discussed by
Corwin~\cite{Corwin2016} and Quastel~\cite{Quastel2026KPZ}. For the
statistics of the Hopf--Lax solution with these data see Frachebourg and
Martin~\cite{Frachebourg2000}. But it raises the natural question whether
the slope of the fixed point is a weak solution to the inviscid Burgers
equation, randomly evolving in the family of weak solutions.

We show that this is indeed the case. Moreover, the unique weak solution is
characterized by the vanishing of a certain viscosity defect, which compares
the law of the candidate solution to that of the stochastic Burgers equation
at positive viscosity. A sufficient condition is given through a one-sided
bound on the dependence of observables on the initial height. We also discuss
that the randomness in the weak solution is measured by the strict dissipation
of the $L^2$ norm in the backward Kolmogorov equation.

\paragraph{The fixed point and its slope.} The equation of Kardar, Parisi and
Zhang~\cite{Kardar1986} describes the evolution of a growing interface. Its
spatial derivative solves the stochastic Burgers equation above. Two scaling
limits of exclusion processes illustrate the distinction between the KPZ
equation and the KPZ fixed point. In the weakly asymmetric regime Bertini and
Giacomin~\cite{Bertini1997} obtained the Cole--Hopf solution of the KPZ
equation. For totally asymmetric exclusion, Matetski, Quastel and
Remenik~\cite{Matetski2021} constructed the KPZ fixed point as a Markov
process on height profiles and obtained Fredholm determinant formulas for its
transition probabilities. Aggarwal, Corwin and Hegde~\cite{Aggarwal2024}
have since proved convergence to the fixed point for ASEP and the stochastic
six-vertex model.

Corwin, Quastel and Remenik~\cite{Corwin2015} proposed a variational
description of the limiting evolution. In our normalization it reads
\[ \mathfrak{h}_t (x) = \sup_{y \in \mathbb{R}} \{B (y) +\mathcal{L}(0, y ; t,
   x)\} . \]
Here $\mathcal{L}$ is a stochastic process called the \textit{directed
landscape}. It is independent of $B$ and contains the same parabolic term as
the Hopf--Lax formula. Dauvergne, Ortmann and Vir{\'a}g~\cite{Dauvergne2022}
constructed this process from Brownian last passage percolation. The
identification of the variational evolution with the fixed point follows from
the work of Nica, Quastel and Remenik~\cite[Corollary~4.2]{Nica2020}.
Vir{\'a}g~\cite{Virag2020} and Wu~\cite{Wu2026} proved convergence of the
KPZ equation to the fixed point. Wu also proved convergence of the full field
of narrow wedge solutions to the directed landscape. In a complementary
result, Himwich and Parekh~\cite[Corollary~1.12]{Himwich2025} showed that
for fixed continuous initial data of at most linear growth the rescaled height
and its driving white noise have independent limits.

The invariance of Brownian increments proved in~\cite{Matetski2021} gives
stationarity of $\mathfrak{u}_t = \partial_x \mathfrak{h}_t$ with invariant
law $\mu$, the law of spatial white noise. More generally, Dunlap and
Sorensen~\cite[Theorem~1.3]{Dunlap2026} showed that the extremal invariant
measures of the KPZ fixed point modulo additive constants are precisely the
laws of two-sided Brownian motions with drift. Since adding a constant to the
initial height adds the same constant at later times, the Markov property
passes to the slope. Matetski, Quastel and Remenik already singled out this
process as the stochastic Burgers fixed point and studied its space-time
covariance. Quastel~\cite[Section~6]{Quastel2026KPZ} asks whether the KPZ
fixed point satisfies a stochastic partial differential equation. We address
the corresponding question for the stationary slope. We work with the backward
Kolmogorov equation on functions of the initial profile. Quastel and
Remenik~\cite{Quastel2022} derived an equation in a different set of
variables, the Kadomtsev--Petviashvili equation for the dependence of the
height distribution on the observation points and thresholds.

\paragraph{From energy solutions to the generator.} The difficulty with the
square of white noise is already present at positive viscosity. In their work
on weakly asymmetric particle systems, Gon{\c c}alves and
Jara~\cite{Goncalves2014} introduced energy solutions and used the
second-order Boltzmann--Gibbs principle to identify the quadratic nonlinearity
after integration in time. Gubinelli and Jara~\cite{Gubinelli2013} showed
how to estimate such time integrals using the forward and backward dynamics.
Gubinelli and Perkowski~\cite{Gubinelli2018Energy} proved uniqueness of
stationary energy solutions by recovering the Cole--Hopf transformation.

A different route to uniqueness starts from the formal generator on $L^2
(\mu)$,
\[ L^{\nu} = \nu L_0 + G, \qquad GF (u) = - \int_{\mathbb{R}} \partial_x D_x F
   (u) \, u (x)^2 \mathd x, \]
where $L_0$ is the Ornstein--Uhlenbeck generator of the linear equation at
viscosity $\nu = 1$ and $D$ is the Malliavin derivative. Even for a linear
observable $F (u) = u (f)$, the integral on the right is in general only a
distribution on Gaussian space. In~\cite{Gubinelli2020} Gubinelli and
Perkowski constructed a domain on which the singular parts of $\nu L_0 F$ and
$GF$ cancel. Gr{\"a}fner's thesis~\cite{Grafner2025} and the work of
Gr{\"a}fner, Perkowski and Popat~\cite{Grafner2026} develop the duality
between regularity of solutions of the backward equation and uniqueness for a
martingale problem tested against cylinder functions. Gr{\"a}fner and
Perkowski~\cite{Graefner2024} used a related duality argument for SDEs with
supercritical distributional drift.

At zero viscosity the term which provided the cancellation disappears. Our
starting point is to ask how much regularity of the resolvent survives this
limit. A second ingredient comes from the research notes on the KPZ fixed
point that one of us (M.G.) made public in the \texttt{math-well}
repository~\cite{Observables,KPZCurrent,KPZKinetic}. These AI-generated
drafts already contain a construction by comparison of viscosities and a
selection criterion for the evolution of observables. We give proofs of the
results we use from the drafts, indicating the precise overlap below.

\paragraph{Comparing two viscosities.} Quastel and Sarkar~\cite{Quastel2023}
proposed comparing dynamics with a common nonlinearity by varying the
symmetric part of the generator. We use this idea independently of their
convergence results, whose scope is discussed in the
corrigendum~\cite{Quastel2026Corrigendum}. Write $P_t^{\nu}$ for the
stochastic Burgers semigroup. Differentiating $\langle \Psi, P_s^{\kappa} P_{t
- s}^{\nu} \Phi \rangle$ in $s$ leaves a factor
\[ (\nu - \kappa) \langle (P_s^{\kappa})^{\ast} \Psi, (- L_0) P_{t - s}^{\nu}
   \Phi \rangle = (\nu - \kappa) \int_{\mathbb{R}} \mathbb{E} [\partial_x D_x
   (P_s^{\kappa})^{\ast} \Psi \partial_x D_x P_{t - s}^{\nu} \Phi] \mathd x.
\]
Estimating the two factors separately by the energy $\| \partial_x D_x \cdot
\|_{L^2_x L^2_{\mu}}$ costs $(\nu \kappa)^{- 1 / 2}$ after integration in
time. The key observation in~\cite[Section~4]{Observables} is that one can
bound the mixed form uniformly in both viscosities with the help of a suitable
correlation inequality on Wiener space. Indeed, the absolute values $|
\partial_x D_x (P_s^{\kappa})^{\ast} \Psi |$ and $| \partial_x D_x P_{t -
s}^{\nu} \Phi |$ can be dominated by functionals satisfying opposite
monotonicity conditions. The correlation inequality then allows us to upper
bound the expectation of the product by the product of the expectations.

The connection with directed polymers enters through the computation of these
derivatives. By the Cole--Hopf formula, the derivative of the height at $(t,
x)$ with respect to a perturbation $g$ of the initial height is the average of
$g$ under the polymer distribution of the starting point. The relation between
this distribution, averaged over the randomness, and the stationary two-point
function was predicted by Maes and Thiery~\cite{Maes2017} and proved by Gu
and Komorowski~\cite{Gu2023} and L{\'o}pez and Pimentel~\cite{Lopez2023}.
At the KPZ fixed point the corresponding derivative is simply $g (z_t (x))$,
where $z_t (x)$ is the maximizing starting point in the directed landscape
formula~\cite{Pimentel2022}.

Here we exploit the dependence of the polymer distribution on the initial
height $B$ before averaging. Raising $B$ outside an interval decreases the
probability of starting inside it. For the adjoint evolution the order is
reversed. Together with a smoothing argument this gives, for smooth bounded
cylinder functions $\Phi, \Psi \in \mathcal{C}$,
\[ | \langle \Psi, (P_t^{\nu} - P_t^{\kappa}) \Phi \rangle | \lesssim_{\Phi,
   \Psi} t | \nu - \kappa |, \qquad \|P_t^{\nu} \Phi - P_t^{\kappa} \Phi \|_2
   \lesssim_{\Phi} (t| \nu - \kappa |)^{1 / 4} . \]
Theorem~1.1 of~\cite{Observables} gives the second rate in $L^1 (\mu)$ and
strong convergence in $L^2 (\mu)$. The $L^2$ estimate above gives a direct
construction of the limiting Markov semigroup $P_t$ without using stochastic
integrability. We use Wu's theorem~\cite{Wu2026} in Section~\ref{sec:limiting-semigroup} to identify
$P_t$ with the semigroup of $\mathfrak{u}$.

\paragraph{Nonuniqueness and dissipation.} Let $L$ be the generator of $P_t$
and $R_{\lambda}$ its resolvent. For $\Phi \in \mathcal{C}$ we show in
Section~\ref{sec:generator} that $F = R_{\lambda} \Phi$ satisfies
\[ \langle F, (\lambda + G) V \rangle = \langle \Phi, V \rangle \qquad
   \text{for every polynomial cylinder function } V. \]
The pairing with $GV$ is defined by approximation. For every $\lambda > 0$ the
homogeneous equation has a nonzero bounded solution in the same BV and
weighted Sobolev space in which the resolvent takes its values. To see where
nonuniqueness comes from, combine the forward and backward resolvent equations
to obtain
\[ W_{\Phi} = (R_{\lambda} + R_{\lambda}^{\ast} - 2 \lambda R_{\lambda}
   R_{\lambda}^{\ast}) \Phi, \qquad (\lambda - G) W_{\Phi} = 0. \]
The reason $W_{\Phi}$ does not vanish is dissipation. Indeed,
\[ \langle \Phi, W_{\Phi} \rangle = - 2 \langle R_{\lambda}^{\ast} \Phi,
   L^{\ast} R_{\lambda}^{\ast} \Phi \rangle . \]
If this vanished for every $\Phi \in \mathcal{C}$, the adjoint semigroup would
preserve the $L^2$ norm. But in fact both semigroups strictly decrease the
norm of every nonconstant observable, which has direct probabilistic
interpretation for the forward semigroup: For every nonconstant $F \in L^2
(\mu)$ and every $t > 0$,
\[ 0 < \lim_{\nu \downarrow 0} 2 \nu \int_0^t \|(- L_0)^{1 / 2} P_s^{\nu}
   F\|_2^2 \mathd s = \|F\|_2^2 - \|P_t F\|_2^2 =\mathbb{E} [\mathrm{Var} (F
   (\mathfrak{u}_t) \mid \mathfrak{u}_0)], \]
reflecting that the dynamics are truly random. A similar result for linear
observables appears in~\cite[Corollary~6.3]{Observables}. For general $F$ we
first ask which observables of $\mathfrak{u}_0$ can be recovered from
$\mathfrak{u}_t$. Fix a smooth, compactly supported perturbation of the
initial height. By the Brownian Gibbs property of Corwin and
Hammond~\cite{Corwin2014} and the ordering of landscape geodesics,
conditionally on almost every initial profile there is positive probability
that the perturbation leaves the entire profile at time $t$ unchanged. A
recoverable observable must therefore be invariant under all such
perturbations and hence constant. Time reversal gives the claim in the other
direction.

This is anomalous dissipation for a transport equation on Gaussian space. For
the analogous relation between dissipation and conditional variance in passive
scalar transport see Drivas and Eyink~\cite{Drivas2017}. Examples of
anomalous dissipation and its connections with nonuniqueness and spontaneous
stochasticity are studied in~\cite{Drivas2022,Colombo2023,Johansson2026}.

\paragraph{Selecting the generator.} We give a way of recovering the generator
from $G$ and $L_0$. The criterion tests an observable against the viscous
evolution in the opposite time direction. In Section~\ref{sec:viscosity-defect} we show that
vanishing of the resulting viscosity defect characterizes the resolvent among
weak solutions of finite BV seminorm. In Section~\ref{sec:one-sided-bv} we give a sufficient
condition involving only the observable itself. It is inspired by the
condition on reversed transition operators in~\cite[Section~7]{Observables}.
The ordinary BV bound means that $|F (u + g') - F (u) | \lesssim
\|g\|_{\infty}$. Motivated by the monotonicity of the polymer distribution
described above, we strengthen this to a one-sided BV condition which controls
the height derivative locally under increases ($\mathcal{A}_{\downarrow}$) or
decreases ($\mathcal{A}_{\uparrow}$) of the height elsewhere. With
$\mathcal{D}_{\downarrow} = \{F \in \mathcal{A}_{\downarrow} : GF \in L^2
(\mu)\}$ and $\mathcal{D}_{\uparrow}$ defined analogously, we obtain in
particular
\[ L = \overline{G|_{\mathcal{D}_{\downarrow}}}, \qquad L^{\ast} = \overline{-
   G|_{\mathcal{D}_{\uparrow}}} . \]
The direction of time enters through the choice of domain. We discuss the
connection with submodularity of the height evolution, see also Section~12.4
of~\cite{KPZKinetic}.

\paragraph{The equation along trajectories.} In Section~\ref{sec:weak-burgers} we give a weak
formulation of the inviscid Burgers equation. We test the chain rule for
polynomial cylinder functions against observables $\Psi$ of the past up to
time $s$, taking the limit in the mollified square only after taking
expectations. We give two criteria which single out the stationary slope
$\mathfrak{u}$ of the KPZ fixed point among weak solutions. Both are
formulated in terms of the observables
\[ \Psi_{[s, t]} (v) = \int_s^t \mathbb{E} [\Psi \mid u_r = v] \mathd r. \]
The first criterion requires an ordinary BV bound on $\Psi_{[s, t]}$ and the
vanishing of the viscosity defect in its comparison with the forward viscous
semigroup. The second requires the one-sided BV condition $\Psi_{[s, t]} \in
\mathcal{A}_{\uparrow}$. It implies the first by giving an order $\nu$ bound
on the viscosity defect. Both criteria characterize the law of $\mathfrak{u}$.
In both cases the Markov property follows from the comparison. Uniqueness
without assuming the Markov property is also treated
in~\cite[Theorem~1.2]{KPZCurrent}.

Nonuniqueness of the weak resolvent equation by itself does not give two
different Markov processes. The companion drafts
\cite{MathWell2026Nonuniqueness,MathWell2026Scale} propose constructions of
distinct stationary Markov laws with the same inviscid quadratic current,
including a family with exact KPZ scaling. We do not use these constructions
here.

Next, we address taking the limit in the Burgers nonlinearity as a random
variable and not just tested in expectation. Can we take the limit in the
square along individual trajectories? For fixed mollifiers a result of this
kind in $p$-variation, $p > 3 / 2$, is given
in~\cite[Theorem~1.1]{KPZCurrent}. We obtain a slightly weaker result, where
we have to average the mollifiers over spatial scales. A coalescence estimate
of Zhang~\cite{Zhang2026} allows us to control the correlations of the
errors at different scales. This gives an energy estimate for the quadratic
current and, in the sense of~\cite{Perkowski2026} adapted to the present
equation, an energy Lagrangian flow. The same vanishing defect criterion as
for weak solutions gives uniqueness of this flow. For $\mu$-almost every
initial slope the equation then holds almost surely, locally uniformly in time
and simultaneously for all smooth compactly supported spatial tests.

\paragraph{What remains of the viscosity?} The equilibrium two-point function
has long played a central role in KPZ theory. Pr{\"a}hofer and
Spohn~\cite{Prahofer2004} computed the stationary scaling function using the
polynuclear growth model. For stationary TASEP, Ferrari and
Spohn~\cite{Ferrari2006} obtained the limiting height distributions and
Baik, Ferrari and P{\'e}ch{\'e}~\cite{Baik2014} proved convergence of the
two-point function. For the stationary KPZ equation, Bal{\'a}zs, Quastel and
Sepp{\"a}l{\"a}inen~\cite{Balazs2011} proved that the second spatial moment
of the slope covariance grows like $t^{4 / 3}$ at large times.

At the fixed point, Pimentel~\cite{Pimentel2022} identified the two-point
function with the law of the maximizing starting point, an identity predicted
in~\cite{Maes2017,LeDoussal2017}. Thus, with $c_{\mathrm{KPZ}} =\mathbb{E}
[z_1 (0)^2]$, a Taylor expansion gives
\[ \mathbb{E} [(\mathfrak{u}_t (f) -\mathfrak{u}_0 (f))^2] = c_{\mathrm{KPZ}}
   t^{4 / 3} \|f' \|_{L^2 (\mathbb{R})}^2 + o (t^{4 / 3}), \]
as also recorded in~\cite[(10.8)]{Observables}. In Section~\ref{sec:short-times} we ask what
replaces this calculation for nonlinear observables. Using the local Gaussian
projection and change of slope from Section~7 of~\cite{KPZCurrent}, we
obtain, for $\Phi, \Psi \in \mathcal{C}$,
\[ \langle \Psi, P_t \Phi \rangle = \langle \Psi, \Phi \rangle + t \langle
   \Psi, G \Phi \rangle + \frac{c_{\mathrm{KPZ}}}{2} t^{4 / 3} \langle \Psi,
   L_0 \Phi \rangle + o (t^{4 / 3}) . \]
The operator lost in the vanishing viscosity limit reappears in the first
correction to the inviscid equation. This also explains why the domain
question cannot be avoided. Although the weak time derivative at zero exists,
the semigroup property and the expansion give $\|P_t \Phi - \Phi \|_2
\simeq_{\Phi} t^{2 / 3}$ for every nonconstant $\Phi \in \mathcal{C}$. In
particular $D (L) \cap \mathcal{C}=\mathbb{R}$.

Finally we identify the fluctuations on this scale. The fractional Brownian
limit in the uniform topology is already stated in Theorem~7.1
of~\cite{KPZKinetic}. Using the spatial mixing estimate of Himwich and
Parekh~\cite{Himwich2025}, we prove that
\[ \varepsilon^{- 2 / 3} (\mathfrak{u}_{\varepsilon t} -\mathfrak{u}_0) (f)
   \Longrightarrow \sqrt{c_{\mathrm{KPZ}}} \, \mathcal{B}_t
   (f'), \]
where $\mathcal{B}$ is a cylindrical fractional Brownian motion on $L^2
(\mathbb{R})$ with Hurst parameter $2 / 3$, independent of the initial white
noise. For any finite family of spatial test functions the convergence holds
in $C^{\alpha}$ in time on compact intervals for $0 < \alpha < 2 / 3$, stably
with respect to the initial slope.

\paragraph{Acknowledgements.} L. Gr{\"a}fner acknowledges funding from the UKRI
Future Leaders Fellowship MR/W008246/1, ``Large-scale universal behaviour of
Random Interfaces and Stochastic Operators". M.~Gubinelli acknowledges support
from the UKRI Frontier Research grant ``Stochastic Analysis of Quantum
fields'' (EP/Z534328/1) and of the Simons Collaboration on Probabilistic QFT.
N.~Perkowski acknowledges support from the Deutsche Forschungsgemeinschaft
(DFG, German Research Foundation) -- Project-ID 516748464 -- TRR 388 ``Rough
Analysis, Stochastic Dynamics and Related Fields''. This paper has been
written with TeXmacs (\href{https://www.texmacs.org}{\nolinkurl{www.texmacs.org}}).

\paragraph{Use of artificial intelligence.} Large language models contributed
substantially to the mathematical arguments and to the writing of this paper.

The project grew out of our work on the generator of the stochastic Burgers
equation~\cite{Gubinelli2020,Grafner2025,Grafner2026}. Before using language
models on this problem, N. Perkowski had planned to obtain estimates uniform
in the viscosity, to supplement the weak Kolmogorov equation with a selection
principle and to develop a notion of energy solution for inviscid Burgers. His
original approach relied on Wu's convergence theorem~\cite{Wu2026} to pass
to the limit.

M. Gubinelli made a series of AI-generated research drafts on the KPZ fixed
point publicly available in his \texttt{math-well}
repository~(\href{https://github.com/mgubi/math-well}{URL}). The comparison
argument in~\cite{Observables} allowed us to construct the limiting
semigroup directly, leaving only its identification to Wu's theorem. The order
argument in the same draft led to our one-sided BV condition. We describe the
contributions of these drafts, including those
of~\cite{KPZCurrent,KPZKinetic} to the results on the quadratic current and
short-time fluctuations, in the introduction.

The subsequent development of the project took place in extensive dialogue
with several large language models. Their contributions went well beyond the
elaboration of the ideas contained in the original research drafts. In
particular, large language models produced proofs of the nonuniqueness of
solutions to the weak resolvent equation, strict and anomalous dissipation,
the energy estimate for the quadratic current and the short-time asymptotics
of the semigroup.

We prepared the manuscript section by section in dialogue with these models,
which also drafted substantial portions of the text. We checked and revised
the mathematical arguments as we incorporated them into the manuscript. The
interaction involved repeated discussions of individual proof steps, the
identification of implicit assumptions, the correction of errors and the
exploration of alternative arguments, leading to revisions of definitions,
theorem statements and proofs.

\section{Setup}\label{sec:setup}

\paragraph{The stochastic Burgers equation and the KPZ fixed point.} For $\nu >
0$ we consider the stochastic Burgers equation on $\mathbb{R}$,
\[ \partial_t u = \nu \partial_{xx} u + \partial_x u^2 + \sqrt{2 \nu}
   \partial_x \xi, \]
where $\xi$ is a space-time white noise. Throughout we consider stationary
energy solutions, i.e. we take $u_0 = \eta$ to be a spatial white noise
independent of $\xi$, and we write $\mu$ for the law of $\eta$. Recall from
\cite{Gubinelli2018Energy} that the stationary energy solution is unique and
given by $u = \partial_x h$, where $h$ is the Cole--Hopf solution to the KPZ
equation
\[ \partial_t h = \nu \partial_{xx} h + (\partial_x h)^2 + \sqrt{2 \nu} \xi,
   \qquad h_0 = B, \]
with $B$ the two-sided Brownian motion such that $\partial_x B = \eta$ and $B
(0) = 0$. In particular, we have $h = \nu \log Z$, where
\[ \partial_t Z = \nu \partial_{xx} Z + \sqrt{2 / \nu} Z \xi, \qquad Z_0 =
   e^{B / \nu} . \]
We write $(P_t^{\nu})_{t \geqslant 0}$ for the transition semigroup of $u$,
acting on $L^2 (\mu)$, and $L^{\nu}$ and $R_{\lambda}^{\nu} = (\lambda -
L^{\nu})^{- 1}$ for its infinitesimal generator and resolvent, respectively.
Since time reversal changes the sign of the nonlinearity, as does replacing
$u$ by $- u$, we have
\[ (P_t^{\nu})^{\ast} = JP_t^{\nu} J, \qquad JF (u) \coloneqq F (- u) . \]
We write $\mathfrak{h}$ for the KPZ fixed point in our normalization, i.e.
\[ \mathfrak{h}_t (x ; h_0) = \frac{1}{\sqrt{2}}
   \mathfrak{h}^{\mathrm{MQR}}_{2 \sqrt{2} t} (x ; \sqrt{2} h_0), \]
where $\mathfrak{h}^{\mathrm{MQR}}$ denotes the KPZ fixed point in the
normalization of \cite{Matetski2021}. We are interested in the stationary
slope process
\[ \mathfrak{u}= \partial_x \mathfrak{h}, \qquad \mathfrak{h}_0 = B, \]
and we denote its transition semigroup, infinitesimal generator and resolvent
on $L^2 (\mu)$ by $(P_t)_{t \geqslant 0}$, $L$ and $R_{\lambda}$,
respectively.

\paragraph{Function spaces.} We write $\langle \cdot, \cdot \rangle$ and
$\| \cdot \|_2$ for the scalar product and norm in $L^2 (\mu)$. We denote by
$\mathcal{C}$ the space of cylinder functions
\[ \mathcal{C} \coloneqq \{ \Phi (u) = \varphi (u (f_1), \ldots, u (f_d)), d \in
   \mathbb{N}, \varphi \in C_b^{\infty} (\mathbb{R}^d), f_1, \ldots, f_d \in
   C_c^{\infty} (\mathbb{R}) \}, \]
and by $\mathcal{P}$ the corresponding space with $\varphi$ a polynomial. We
write $D$ for the Malliavin derivative on the Gaussian space associated with
$\mu$, so that
\[ D_x \Phi (u) = \sum_{i = 1}^d \partial_i \varphi (u (f_1), \ldots, u (f_d))
   f_i (x), \qquad D_f \Phi = \int_{\mathbb{R}} f (x) D_x \Phi \mathd x. \]
For $F \in L^2 (\mu)$ we write
\[ F = \sum_{n \geqslant 0} I_n (f_n), \qquad \|F\|_2^2 = \sum_{n \geqslant 0}
   n! \|f_n \|_{L^2 (\mathbb{R}^n)}^2 \]
for its Wiener chaos expansion with symmetric kernels $f_n$. We denote by
$\mathcal{N}$ the number operator and by $L_0$ the generator of the stationary
Ornstein--Uhlenbeck process solving the linear stochastic Burgers equation
with $\nu = 1$. On the $n$-th Wiener chaos we have
\[ \mathcal{N}I_n (f_n) = nI_n (f_n), \qquad L_0 I_n (f_n) = I_n \left(
   \sum_{i = 1}^n \partial_{x_i}^2 f_n \right) . \]
In particular, for cylinder functions $F, H$ we have
\[ \langle (- L_0)^{1 / 2} F, (- L_0)^{1 / 2} H \rangle = \int_{\mathbb{R}}
   \mathbb{E} [\partial_x D_x F \, \partial_x D_x H] \mathd x. \]
For $s, \alpha \in \mathbb{R}$ we define $\mathcal{H}^s_{\alpha}$ as the
completion of $\mathcal{P}$ with respect to the norm
\[ \|F\|_{\mathcal{H}^s_{\alpha}} \coloneqq \|(1 +\mathcal{N})^{\alpha} (1 -
   L_0)^{s / 2} F\|_2 . \]
We have $\mathcal{C} \subseteq \mathcal{H}^s_{\alpha}$ for every $s, \alpha
\in \mathbb{R}$, and we identify the dual of $\mathcal{H}^s_{\alpha}$ with
$\mathcal{H}^{- s}_{- \alpha}$ under the $L^2 (\mu)$ pairing.

We will frequently use the seminorm
\[ [F]_{\mathrm{BV}} \coloneqq \sup_{\substack{
     0 \neq g \in C_c^{\infty} (\mathbb{R})\\
     \int_{\mathbb{R}} g = 0
   }} \frac{\|F (\cdot + g) - F\|_{L^{\infty} (\mu)}}{\| \int_{-
   \infty}^{\cdot} g (y) \mathd y\|_{\infty}} = \sup_{0 \neq g \in
   C_c^{\infty} (\mathbb{R})} \frac{\|F (\cdot + g') - F\|_{L^{\infty}
   (\mu)}}{\|g\|_{\infty}} . \]
Thus $[F]_{\mathrm{BV}}$ measures the Lipschitz continuity of $F$ with respect
to uniform perturbations of the height. The notation is motivated by the
identity
\[ D_{g'} F = - \int_{\mathbb{R}} g (x) \partial_x D_x F \mathd x \]
for cylinder functions. More generally, we show in
Lemma~\ref{lem:malliavin-BV-bound} that for $F \in L^2 (\mu)$ with
$[F]_{\mathrm{BV}} < \infty$ the distribution $- \partial_x DF$ is a random
finite signed measure with
\[ \| \|- \partial_x DF\|_{\mathcal{M}(\mathbb{R})} \|_{L^{\infty} (\mu)} =
   [F]_{\mathrm{BV}} . \]
For $p, q \in [1, \infty]$ we use the mixed norm notation
\[ \| \partial_x D \Phi \|_{L^p_x L^q_{\mu}} \coloneqq \| x \mapsto \|
   \partial_x D_x \Phi \|_{L^q (\mu)} \|_{L^p (\mathbb{R})} . \]
Note that for $\Phi \in \mathcal{C}$ the function $x \mapsto \| \partial_x D_x
\Phi \|_{L^q (\mu)}$ is continuous and compactly supported. Moreover, by the
fundamental theorem of calculus and the Cameron--Martin theorem, for $g \in
C_c^{\infty} (\mathbb{R})$ we have
\[ | \Phi (u + g') - \Phi (u) | = \left| \int_0^1 \int_{\mathbb{R}} g (x)
   \partial_x D_x \Phi (u + rg') \mathd x \mathd r \right| \leqslant
   \|g\|_{\infty} \| \partial_x D \Phi \|_{L^1_x L^{\infty}_{\mu}} \]
almost surely, and consequently
\begin{equation}
  \label{eq:BV-bound-by-dD} [\Phi]_{\mathrm{BV}} \leqslant \| \partial_x D
  \Phi \|_{L^1_x L^{\infty}_{\mu}} .
\end{equation}
\paragraph{The Burgers generator.} The infinitesimal generator of the
stochastic Burgers equation is formally given by
\[ L^{\nu} = \nu L_0 + G, \qquad GF (u) = - \int_{\mathbb{R}} u (x)^2
   \partial_x D_x F (u) \mathd x. \]
Since $u$ is a spatial white noise under $\mu$, the right hand side is in
general ill-defined as an element of $L^2 (\mu)$, even for cylinder functions.
We recall from \cite{Gubinelli2020} how to make sense of $G$ as an operator
taking values in Sobolev spaces of negative regularity.

We decompose $G = G^+ + G^-$, where $G^+$ raises the chaos order by one and
$G^-$ lowers it by one. Writing $k_{i : j} = (k_i, \ldots, k_j)$ and using the
Fourier transform
\[ \hat{f} (k) = \int_{\mathbb{R}^n} e^{- 2 \pi \mathrm{i} k \cdot x} f (x)
   \mathd x, \]
we have for $F = \sum_{n \geqslant 0} I_n (f_n) \in \mathcal{P}$
\begin{align*}
  \widehat{(G^+ F)_n} (k_{1 : n}) & = - 2 \pi \mathrm{i} (n - 1) (k_1 + k_2)
  \hat{f}_{n - 1} (k_1 + k_2, k_{3 : n}),\\
  \widehat{(G^- F)_n} (k_{1 : n}) & = - 2 \pi \mathrm{i} n (n + 1) k_1
  \int_{\mathbb{R}} \hat{f}_{n + 1} (p, k_1 - p, k_{2 : n}) \mathd p,
\end{align*}
where the right hand sides are understood to be symmetrized in $k_1, \ldots,
k_n$ and to vanish for $n < 2$ and $n < 1$, respectively. In particular,
\[ \langle G^+ F, H \rangle = - \langle F, G^- H \rangle, \qquad F, H \in
   \mathcal{P}, \]
so that $G$ is formally skew-symmetric.

By Lemma~2.8 and Section~5.3 of \cite{Gubinelli2020} we have for every
$\beta \in \mathbb{R}$
\begin{align*}
  \|G^+ F\|_{\mathcal{H}^{s - 3 / 2}_{\beta}} & \lesssim_{s, \beta}
  \|F\|_{\mathcal{H}^s_{\beta + 1}}, \qquad s < 1,\\
  \|G^- F\|_{\mathcal{H}^{s - 3 / 2}_{\beta}} & \lesssim_{s, \beta}
  \|F\|_{\mathcal{H}^s_{\beta + 1}}, \qquad s > 1 / 2,
\end{align*}
where the second estimate also follows from the first one by duality. In
particular, taking $s = 3 / 4$, we obtain
\[ \|GF\|_{\mathcal{H}^{- 3 / 4}_{\beta - 1}} \lesssim_{\beta}
   \|F\|_{\mathcal{H}^{3 / 4}_{\beta}}, \]
and hence the skew-symmetry extends by continuity to
\[ \langle GF, H \rangle = - \langle F, GH \rangle, \qquad F \in
   \mathcal{H}^{3 / 4}_{\beta}, \qquad H \in \mathcal{H}^{3 / 4}_{1 - \beta} .
\]

\section{Malliavin regularity and comparison of stochastic Burgers semigroups}\label{sec:viscous-semigroups}

\subsection{Malliavin regularity}

The Malliavin derivative of $h$ with respect to $B$ solves formally
\[ \partial_t D_y h = \nu \partial_{x x} D_y h + 2 \partial_x h \partial_x D_y
   h, \qquad D_y h_0 (x) = \mathbf{1}_{0 \leqslant y \leqslant x} -
   \mathbf{1}_{x < y < 0} . \]
We note that this is a Kolmogorov backward equation, and therefore for some
(absolutely continuous because of uniform ellipticity) stochastic process
$X^x$, and conditionally on $(B, \xi)$
\[ D_y h_t (x) =\mathbb{E} [(\mathbf{1}_{0 \leqslant y \leqslant \cdot} -
   \mathbf{1}_{\cdot < y < 0}) (X_t^x)] = \begin{cases}
     \mathbb{P} (X_t^x \geqslant y), & y \geqslant 0,\\
     -\mathbb{P} (X_t^x < y), & y < 0.
   \end{cases} \]
Writing $\pi_{t, x} = \operatorname{law} (X_t^x | \xi, B)$ for the random probability
measure that gives the conditional law of $X^x_t$, we have
\[ D_y h_t (x) = \pi_{t, x} ([y, \infty)) - \mathbf{1}_{y < 0} . \]
Moreover, writing $W$ for a Brownian motion independent of $(B, \xi)$, the
process $X^x$ solves
\[ X_s^x = x + 2 \int_0^s u (t - r, X_r^x) \mathd r + \sqrt{2 \nu} W_s, \qquad
   0 \leqslant s \leqslant t. \]
Consequently,
\[ X_s^x - x = 2 \int_0^s u (t - r, (X_r^x - x) + x) \mathd r + \sqrt{2 \nu}
   W_s . \]
Thus $X^x - x$ solves the same equation as $X^0$, with $u$ replaced by its
spatial translation $u (\cdot, \cdot + x)$. Since $u$ is invariant in law
under spatial translations and independent of $W$, we obtain
\[ X_t^x - x \overset{(d)}{=} X^0_t, \]
where the identity in law is with respect to $B, \xi, W$. This gives for every
bounded measurable $f$
\[ \int_{\mathbb{R}} f (y) \pi_{t, x}^{\nu} (\mathd y) = \int_{\mathbb{R}} f
   (x + y) \pi_{t, 0}^{\nu} (\mathd y) . \]
In other words, the random probability measure $\pi_{t, x}^{\nu} (x + \mathd
y)$ is invariant in law under changes of $x$.

The argument above is formal. It is rigorous if the noise $\xi$ is smooth,
also with $\nu \partial_{x x}$ replaced by a L{\'e}vy generator, and one could
then pass to the limit with pathwise theories. In the current setting the
Cole--Hopf transform gives a direct proof.

\begin{lemma}
  \label{lem:polymer-measure}
  Let $\nu, t > 0$ and $x \in \mathbb{R}$. There
  exists a random probability measure $\pi_{t, x} = \pi_{t, x}^{\nu}$ such
  that
  \[ D_y h_t (x) = \pi_{t, x} ([y, \infty)) - \mathbf{1}_{y < 0} . \]
  Moreover, $\pi_{t, x}$ satisfies the following shift invariance in law, for
  deterministic test functions $f$,
  \[ \int f (y) \pi_{t, x} (\mathd y) \overset{(d)}{=} \int f (x + y) \pi_{t,
     0} (\mathd y), \]
  where in $\overset{(d)}{=}$ we consider the joint distribution over $(B,
  \xi)$.
\end{lemma}

\begin{proof}
  By the Cole--Hopf transform we have $h = \nu \log Z$, where
  \[ \partial_t Z = \nu \partial_{x x} Z + \sqrt{\frac{2}{\nu}} Z \xi, \qquad
     Z_0 = e^{\frac{h_0}{\nu}} . \]
  We have the representation
  \[ Z_t (x) = \int_{\mathbb{R}} Z (0, x ; t, y) \exp \left( \frac{h_0
     (y)}{\nu} \right) \mathd y, \]
  and therefore
  \begin{align*}
    h_t (x) & = \nu \log \left( \int_{\mathbb{R}} Z (0, x ; t, y) \exp
    \left( \frac{h_0 (y)}{\nu} \right) \mathd y \right)\\
    & = \nu \log \left( \int_{\mathbb{R}} Z (0, x ; t, y) \exp \left(
    \frac{1}{\nu} \langle u_0, \mathbf{1}_{0 \leqslant \cdot \leqslant y}
    - \mathbf{1}_{y < \cdot < 0} \rangle \right) \mathd y \right) .
  \end{align*}
  The Malliavin derivative of $h_t (x)$ with respect to $u_0$ is therefore
  \[ D_y h_t (x) = \frac{\int_{\mathbb{R}} Z (0, x ; t, z) \exp \left(
     \frac{h_0 (z)}{\nu} \right) (\mathbf{1}_{0 \leqslant y \leqslant z} -
     \mathbf{1}_{z < y < 0}) \mathd z}{Z_t (x)} . \]
  Let us introduce the random polymer measure
  \[ \pi_{t, x} (\mathd z) \coloneqq \frac{Z (0, x ; t, z) \exp \left( \frac{h_0
     (z)}{\nu} \right)}{Z_t (x)} \mathd z, \]
  so that
  \begin{align*}
    D_y h_t (x) & = \int_{\mathbb{R}} (\mathbf{1}_{0 \leqslant y \leqslant
    z} - \mathbf{1}_{z < y < 0}) \pi_{t, x} (\mathd z)\\
    & = \mathbf{1}_{y \geqslant 0} \pi_{t, x} ([y, \infty)) -
    \mathbf{1}_{y < 0} \pi_{t, x} ((- \infty, y))\\
    & = \mathbf{1}_{y \geqslant 0} \pi_{t, x} ([y, \infty)) -
    \mathbf{1}_{y < 0} (1 - \pi_{t, x} ([y, \infty)))\\
    & = \pi_{t, x} ([y, \infty)) - \mathbf{1}_{y < 0},
  \end{align*}
  Moreover, recalling that $h_0 = B$,
  \begin{align*}
    \int f (y) \pi_{t, x} (\mathd y) & = \int f (z) \pi_{t, x} (\mathd z)\\
    & = \int f (y) \frac{Z (0, x ; t, y) \exp \left( \frac{B (y)}{\nu}
    \right)}{\int_{\mathbb{R}} Z (0, x ; t, z) \exp \left( \frac{B (z)}{\nu}
    \right) \mathd z} \mathd y\\
    & = \int f (y + x) \frac{Z (0, x ; t, y + x) \exp \left( \frac{B (y +
    x) - B (x)}{\nu} \right)}{\int_{\mathbb{R}} Z (0, x ; t, z + x) \exp
    \left( \frac{B (z + x) - B (x)}{\nu} \right) \mathd z} \mathd y\\
    & \overset{(d)}{=} \int f (y + x) \frac{Z (0, 0 ; t, y) \exp \left(
    \frac{B (y)}{\nu} \right)}{\int_{\mathbb{R}} Z (0, 0 ; t, z) \exp \left(
    \frac{B (z)}{\nu} \right) \mathd z} \mathd y\\
    & = \int f (y + x) \pi_{t, 0} (\mathd y),
  \end{align*}
  where in $\overset{(d)}{=}$ we considered the joint distribution over $(B,
  \xi)$.
\end{proof}

\begin{corollary}
  \label{cor:resolvent-first-malliavin}
  Let $\Phi \in \mathcal{C}$ be a
  cylinder function and let $\nu, t > 0$. Then
  \begin{equation}
    \label{eq:resolvent-first-malliavin-BV} [P_t^{\nu} \Phi]_{\mathrm{BV}}
    \leqslant [\Phi]_{\mathrm{BV}} .
  \end{equation}
  Moreover, setting
  \[ K_{t, \Phi}^{\nu} (B, \mathd y) \coloneqq \int_{\mathbb{R}} \| \partial_x
     D_x \Phi \|_{L^{\infty} (\mu)} \mathbb{E}_{\xi} [\pi_{t, x}^{\nu} (\mathd
     y)] \mathd x, \]
  we have
  \begin{equation}
    \label{eq:resolvent-first-malliavin-K-bound} | \partial_y D_y P_t^{\nu}
    \Phi | (\mathd y) \leqslant K_{t, \Phi}^{\nu} (B, \mathd y),
  \end{equation}
  where
  \begin{equation}
    \label{eq:resolvent-first-malliavin-K-properties} K_{t, \Phi}^{\nu} (B,
    \mathbb{R}) = \| \partial_x D \Phi \|_{L^1_x L^{\infty} (\mu)}, \qquad
    \mathbb{E} [K_{t, \Phi}^{\nu} (B, \mathd y)] \leqslant \| \partial_x D
    \Phi \|_{L^{\infty}_x L^{\infty}_{\mu}} \mathd y.
  \end{equation}
\end{corollary}

\begin{proof}
  Let $g \in C_c^{\infty} (\mathbb{R})$. By the previous lemma and the chain
  rule,
  \begin{align*}
    D_{g'} P_t^{\nu} \Phi & = - \int_{\mathbb{R}} \mathbb{E}_{\xi}
    [\partial_x D_x \Phi (u_t) (\pi_{t, x}^{\nu} (g) - g (0))] \mathd x\\
    & = - \int_{\mathbb{R}} \mathbb{E}_{\xi} [\partial_x D_x \Phi (u_t)
    \pi_{t, x}^{\nu} (g)] \mathd x,
  \end{align*}
  since $\int_{\mathbb{R}} \partial_x D_x \Phi \mathd x = 0$. Here
  differentiation under the expectation is justified by dominated convergence,
  since by the Cole--Hopf representation
  \[ \|h_t (B + \delta g) - h_t (B)\|_{\infty} \leqslant | \delta |
     \|g\|_{\infty} . \]
  Since $\pi_{t, x}^{\nu}$ is a probability measure, by stationarity and
  Lemma~\ref{lem:malliavin-BV-bound},
  \[ |D_{g'} P_t^{\nu} \Phi | \leqslant \|g\|_{\infty} \mathbb{E}_{\xi} \left[
     \int_{\mathbb{R}} | \partial_x D_x \Phi (u_t) | \mathd x \right]
     \leqslant \|g\|_{\infty} [\Phi]_{\mathrm{BV}}, \]
  which proves~\eqref{eq:resolvent-first-malliavin-BV} by another application
  of Lemma~\ref{lem:malliavin-BV-bound}.

  On the other hand, by stationarity,
  \[ | \langle - \partial_y D_y P_t^{\nu} \Phi, g \rangle | \leqslant
     \int_{\mathbb{R}} \| \partial_x D_x \Phi \|_{L^{\infty} (\mu)}
     \mathbb{E}_{\xi} [\pi_{t, x}^{\nu} (|g|)] \mathd x = \int_{\mathbb{R}} |g
     (y) | K_{t, \Phi}^{\nu} (B, \mathd y), \]
  which proves~\eqref{eq:resolvent-first-malliavin-K-bound}.

  Finally, since $\pi_{t, x}^{\nu}$ is a probability measure,
  \[ K_{t, \Phi}^{\nu} (B, \mathbb{R}) = \| \partial_x D \Phi \|_{L^1_x
     L^{\infty}_{\mu}} . \]
  By spatial translation invariance, writing $\rho_t^{\nu} \coloneqq \mathbb{E}
  [\pi_{t, 0}^{\nu}]$, we have
  \[ \mathbb{E} [K_{t, \Phi}^{\nu} (B, \mathd y)] = (\| \partial_x D_x \Phi
     \|_{L^{\infty} (\mu)} \ast \rho_t^{\nu}) (y) \mathd y \leqslant \|
     \partial_x D \Phi \|_{L^{\infty}_x L^{\infty}_{\mu}} \mathd y, \]
  which establishes \eqref{eq:resolvent-first-malliavin-K-properties} and
  concludes the proof.
\end{proof}

\begin{lemma}[Tilting and monotonicity of the polymer measure]
  \label{lem:polymer-tilt}
  Let $\nu, t > 0$ and $x \in \mathbb{R}$, and write
  $\pi_{t, x}^{\nu} (B, \mathd y)$ for the polymer measure of
  Lemma~\ref{lem:polymer-measure} with initial height $B$. It has a density
  $q_{t, x}^{\nu} (B, y)$ with respect to Lebesgue measure. Moreover, for
  every bounded measurable $g : \mathbb{R} \to \mathbb{R}$ and the same
  realization of $\xi$,
  \begin{equation}
    \label{eq:polymer-tilt} \pi_{t, x}^{\nu} (B + g, \mathd y) = \frac{e^{g
    (y) / \nu}}{\pi_{t, x}^{\nu} (B, e^{g / \nu})} \pi_{t, x}^{\nu} (B, \mathd
    y) .
  \end{equation}
  In particular, the polymer measure does not change if we add a constant to
  the height, and the following properties hold.
  \begin{enumerate}
    \item\label{it:tilt-bound}
    For every bounded measurable $g$ we have
    \[ \pi_{t, x}^{\nu} (B + g, \mathd y) \leqslant e^{\mathrm{osc} (g) / \nu}
       \pi_{t, x}^{\nu} (B, \mathd y), \]
    where $\mathrm{osc} (g) = \sup g - \inf g$.

    \item\label{it:tilt-set}
    If $g \geqslant 0$ and $g = 0$ on a Borel set $I$, then
    \[ \pi_{t, x}^{\nu} (B + g, I) \leqslant \pi_{t, x}^{\nu} (B, I) . \]
    \item\label{it:tilt-density}
    The density $q_{t, x}^{\nu} (B, y)$ depends on $B$ only through the
    increments $B - B (y)$. If $g \geqslant 0$ and $g (y) = 0$, then
    \[ q_{t, x}^{\nu} (B + g, y) \leqslant q_{t, x}^{\nu} (B, y) . \]
  \end{enumerate}
  The measure $K_{t, \Phi}^{\nu} (B, \mathd y)$ of
  Corollary~\ref{cor:resolvent-first-malliavin} has the density
  \[ K_{t, \Phi}^{\nu} (B, y) = \int_{\mathbb{R}} \| \partial_x D_x \Phi
     \|_{L^{\infty}_{\mu}} \mathbb{E}_{\xi} [q_{t, x}^{\nu} (B, y)] \mathd x,
  \]
  and (\ref{it:tilt-bound})--(\ref{it:tilt-density}) hold with $K_{t, \Phi}^{\nu}$ in place of $\pi_{t, x}^{\nu}$
  and of $q_{t, x}^{\nu}$. Finally, for $g$ as in (\ref{it:tilt-set}) or (\ref{it:tilt-density}), respectively,
  \[ K_{t, \Phi}^{\nu} (- B - g, I) \geqslant K_{t, \Phi}^{\nu} (- B, I),
     \qquad K_{t, \Phi}^{\nu} (- B - g, y) \geqslant K_{t, \Phi}^{\nu} (- B,
     y) . \]
\end{lemma}

\begin{proof}
  The propagator $Z (0, x ; t, z)$ does not depend on the initial height. By
  the definition of the polymer measure in the proof of
  Lemma~\ref{lem:polymer-measure},
  \[ q_{t, x}^{\nu} (B, y) = \frac{Z (0, x ; t, y) e^{B (y) /
     \nu}}{\int_{\mathbb{R}} Z (0, x ; t, z) e^{B (z) / \nu} \mathd z} =
     \frac{Z (0, x ; t, y)}{\int_{\mathbb{R}} Z (0, x ; t, z) e^{(B (z) - B
     (y)) / \nu} \mathd z} . \]
  Replacing $B$ by $B + g$ multiplies the numerator of the first expression by
  $e^{g (y) / \nu}$ and the denominator by $\pi_{t, x}^{\nu} (B, e^{g /
  \nu})$, which is~\eqref{eq:polymer-tilt}. The second expression gives the
  first part of (\ref{it:tilt-density}). For (\ref{it:tilt-bound}) note that $e^{g (y) / \nu} \leqslant e^{\sup g
  / \nu}$ and $\pi_{t, x}^{\nu} (B, e^{g / \nu}) \geqslant e^{\inf g / \nu}$.
  For (\ref{it:tilt-set}) and the second part of (\ref{it:tilt-density}) the numerator
  in~\eqref{eq:polymer-tilt} equals one on $I$, respectively at $y$, while
  $\pi_{t, x}^{\nu} (B, e^{g / \nu}) \geqslant 1$. These properties are
  preserved by taking the expectation with respect to $\xi$ and integrating in
  $x$ against the nonnegative weight $\| \partial_x D_x \Phi
  \|_{L^{\infty}_{\mu}}$, which gives the claims for $K_{t, \Phi}^{\nu}$. The
  last two inequalities follow from~\eqref{eq:polymer-tilt} with $- B$ and $-
  g$ in place of $B$ and $g$, since then the numerator is again one and
  $\pi_{t, x}^{\nu} (- B, e^{- g / \nu}) \leqslant 1$.
\end{proof}

By interpolation, we could get from these bounds the estimate
\[ \mathbb{E} [| \Delta_{\delta} D_y P^{\nu}_t \Phi |^p]^{1 / p} \leqslant
   \mathbb{E} [| \Delta_{\delta} D_y P^{\nu}_t \Phi |]^{1 / p} \| \partial_x D
   \Phi \|_{L^1_x L^{\infty}_{\mu}}^{1 - 1 / p} \lesssim_{\Phi} \delta^{1 /
   p}, \]
and with $p = 2$ this would be sufficient to obtain $\mathcal{H}^{1 / 2 -}_0$
regularity. But $\mathcal{H}^{1 / 2 -}_0$ is not sufficient as input
regularity for $G^-$. As shown in Lemma~\ref{lem:BV-to-Sobolev} in the
Appendix, using hypercontractivity on Wiener-It{\^o} chaos, we can tilt the
interpolation to our favor and this gives us better control.

\begin{corollary}
  \label{cor:semigroup-regularity}
  Let $\Phi \in \mathcal{C}$. For all $s \in
  (0, 1)$ there exists $C_s > 1$ such that, uniformly in $\nu > 0$ and $t
  \geqslant 0$,
  \[ \| C_s^{-\mathcal{N}} P^{\nu}_t \Phi \|_{\mathcal{H}^s_0} \lesssim_{\Phi,
     s} 1. \]
  Moreover, for all $s \in (0, 1 / 2)$ we also have the unweighted estimate
  \[ \| P^{\nu}_t \Phi \|_{\mathcal{H}^s_0} \lesssim_{\Phi, s} 1. \]
\end{corollary}

\begin{proof}
  This follows directly from Corollary~\ref{cor:resolvent-first-malliavin}
  together with Lemma~\ref{lem:BV-to-Sobolev}.
\end{proof}

\subsection{Comparison of the semigroups}

We now want to compare the semigroups $P^{\nu}$ and $P^{\kappa}$ for different
viscosities $\nu, \kappa > 0$. For this purpose we first derive some
regularity estimates which are allowed to depend on the viscosity.

\begin{lemma}
  \label{lem:weak-kolmogorov}
  Let $\nu, T > 0$, $\alpha \in \mathbb{R}$, and
  let $\Phi \in L^2 (\mu) \cap \mathcal{H}^0_{\alpha}$. Then
  \[ \|P^{\nu}_{\cdot} \Phi \|_{L^{\infty}_T \mathcal{H}^0_{\alpha} \cap L^2_T
     \mathcal{H}_{\alpha}^1} + \|(P^{\nu}_{\cdot})^{\ast} \Phi
     \|_{L^{\infty}_T \mathcal{H}^0_{\alpha} \cap L^2_T
     \mathcal{H}_{\alpha}^1} \lesssim_{\nu, T, \alpha} \| \Phi
     \|_{\mathcal{H}^0_{\alpha} (\mu)} . \]
  Moreover, we have
  \[ \partial_t P^{\nu}_t \Phi = (\nu L_0 + G) P^{\nu}_t \Phi, \qquad
     \partial_t (P^{\nu}_t)^{\ast} \Phi = (\nu L_0 - G) (P^{\nu}_t)^{\ast}
     \Phi, \]
  where both equations are understood in the weak sense, with both sides
  tested against cylinder functions in $\mathcal{C}$, or more generally tested
  against elements of $L^2_T \mathcal{H}^1_{1 - \alpha}$.
\end{lemma}

\begin{proof}
  The energy estimate for the forward semigroup is shown in Lemma~3.1 of
  \cite{Gubinelli2020}, see also Section 5.3 therein for the extension to
  the real line. The estimate for the adjoint semigroup holds because it is
  the semigroup for the generator $\nu L_0 - G$ and none of the estimates
  depend on the sign of $G$.

  Now let $V \in \mathcal{C}$. By the cylinder function martingale problem,
  \[ M_t^V = V (u_t) - V (u_0) - \int_0^t (\nu L_0 + G) V (u_s) \mathd s \]
  is a martingale, where the integral is well defined by the It{\^o} trick
  since $(\nu L_0 + G) V \in \mathcal{H}_0^{- 1}$. Therefore,
  \begin{align*}
    \langle (P^{\nu}_t)^{\ast} \Phi - \Phi, V \rangle & = \mathbb{E} [\Phi
    (u_0) (V (u_t) - V (u_0))]\\
    & = \mathbb{E} \left[ \Phi (u_0) \int_0^t (\nu L_0 + G) V (u_s) \mathd
    s \right]\\
    & = \int_0^t \langle (P^{\nu}_s)^{\ast} \Phi, (\nu L_0 + G) V \rangle
    \mathd s,
  \end{align*}
  where the last identity is justified by approximation, using the It{\^o}
  trick on the left hand side and the regularity of $(P^{\nu}_s)^{\ast} \Phi$
  on the right hand side. This proves the claim for $(P^{\nu})^{\ast}$. The
  corresponding statements for $P^{\nu}$ follow by time reversal, since the
  time-reversed process is an energy solution with the opposite sign of the
  nonlinearity.

  Finally, since $\|G F\|_{\mathcal{H}_{\alpha - 1}^{- 1}} \lesssim_{\alpha}
  \|F\|_{\mathcal{H}_{\alpha}^1}$, we obtain from the energy estimate that
  \[ (\nu L_0 + G) P^{\nu}_{\cdot} \Phi \in L^2_T \mathcal{H}_{\alpha - 1}^{-
     1} . \]
  Therefore, the identity
  \[ \langle P^{\nu}_t \Phi - \Phi, V \rangle = \int_0^t \langle (\nu L_0 + G)
     P^{\nu}_s \Phi, V \rangle \mathd s, \]
  which we established above for $V \in \mathcal{C}$, extends by density to
  all $V \in \mathcal{H}_{1 - \alpha}^1$. In particular,
  \[ \partial_t P^{\nu}_{\cdot} \Phi = (\nu L_0 + G) P^{\nu}_{\cdot} \Phi \in
     L^2_T \mathcal{H}_{\alpha - 1}^{- 1} . \]
  The same argument applies to the adjoint semigroup.
\end{proof}

\begin{lemma}
  Let $\nu, \kappa, t > 0$ and let $\Phi, \Psi \in L^2 (\mu)$. Then for all $r
  \in [0, t]$
  \begin{align*}
    & \langle \Psi, P^{\kappa}_r P^{\nu}_{t - r} \Phi \rangle - \langle \Psi,
    P^{\nu}_t \Phi \rangle\\
    & = (\nu - \kappa) \int_0^r \langle (- L_0)^{1 / 2} (P^{\kappa}_s)^{\ast}
    \Psi, (- L_0)^{1 / 2} P^{\nu}_{t - s} \Phi \rangle \mathd s\\
    & = (\nu - \kappa) \int_0^r \mathbb{E} \left[ \int_{\mathbb{R}}
    \partial_y D_y (P^{\kappa}_s)^{\ast} \Psi \partial_y D_y P^{\nu}_{t - s}
    \Phi \right] \mathd s.
  \end{align*}
\end{lemma}

\begin{proof}
  Let first $\Phi, \Psi \in \mathcal{H}_{1 / 2}^0$ and therefore by the
  previous lemma
  \[ (P^{\kappa}_{\cdot})^{\ast} \Psi, P^{\nu}_{t - \cdot} \Phi \in L^2_t
     \mathcal{H}_{1 / 2}^1, \]
  and
  \[ \partial_s (P^{\kappa}_s)^{\ast} \Psi = (\kappa L_0 - G)
     (P^{\kappa}_s)^{\ast} \Psi, \qquad \partial_s P^{\nu}_{t - s} \Phi = -
     (\nu L_0 + G) P^{\nu}_{t - s} \Phi \]
  in $L^2_t \mathcal{H}_{- 1 / 2}^{- 1}$. Therefore, we obtain by the
  antisymmetry of $G$:
  \begin{align*}
    \partial_s \langle (P^{\kappa}_s)^{\ast} \Psi, P^{\nu}_{t - s} \Phi
    \rangle & = \langle (\kappa L_0 - G) (P^{\kappa}_s)^{\ast} \Psi,
    P^{\nu}_{t - s} \Phi \rangle - \langle (P^{\kappa}_s)^{\ast} \Psi, (\nu
    L_0 + G) P^{\nu}_{t - s} \Phi \rangle\\
    & = (\nu - \kappa) \langle (- L_0)^{1 / 2} (P^{\kappa}_s)^{\ast} \Psi,
    (- L_0)^{1 / 2} P^{\nu}_{t - s} \Phi \rangle .
  \end{align*}
  Integrating from $0$ to $r$ proves the claim for $\Phi, \Psi \in
  \mathcal{H}^0_{1 / 2}$. For $\Phi, \Psi \in L^2 (\mu) =\mathcal{H}^0_0$, we
  use the regularity $(P^{\kappa}_{\cdot})^{\ast} \Psi, P^{\nu}_{t -
  \cdot} \Phi \in L^2_t \mathcal{H}_0^1$ from
  Lemma~\ref{lem:weak-kolmogorov}, together with an approximation argument.
\end{proof}

Our next task is to bound the expectation on the right hand side. The key
observation is that the polymer density at $y$ is a decreasing function of the
initial height relative to its value at $y$, as stated in
Lemma~\ref{lem:polymer-tilt}. This allows us to use a correlation inequality
which bounds the expectation of a product by the product of the expectations.

\begin{lemma}
  \label{lem:mixed-dirichlet}
  Let $\nu, \kappa, t > 0$, $\Phi, \Psi \in
  \mathcal{C}$ and let $p, p' \in [1, \infty]$ with $1 / p + 1 / p' = 1$. Then
  for almost all $s \in (0, t)$ we have
  \begin{align*}
    & | \langle (- L_0)^{1 / 2} (P_s^{\kappa})^{\ast} \Psi, (- L_0)^{1 / 2}
    P_{t - s}^{\nu} \Phi \rangle |\\
    & \quad \leqslant \mathbb{E} \left[ \int_{\mathbb{R}} | \partial_y D_y
    (P_s^{\kappa})^{\ast} \Psi | | \partial_y D_y P_{t - s}^{\nu} \Phi |
    \mathd y \right] \leqslant \| \partial_x D \Psi \|_{L^p_x
    L^{\infty}_{\mu}} \| \partial_x D \Phi \|_{L^{p'}_x L^{\infty}_{\mu}} .
  \end{align*}
\end{lemma}

\begin{proof}
  The first inequality is obvious. For the second one we use the densities
  $K_{r, \Phi}^{\nu} (B, y)$ of Lemma~\ref{lem:polymer-tilt}, where $r > 0$.
  By \eqref{eq:resolvent-first-malliavin-K-bound} we have, for almost every
  $y$,
  \[ | \partial_y D_y P_{t - s}^{\nu} \Phi | \leqslant K_{t - s, \Phi}^{\nu}
     (B, y) . \]
  Similarly, since $(P_s^{\kappa})^{\ast} = JP_s^{\kappa} J$ and $\|
  \partial_x D_x J \Psi \|_{L^{\infty}_{\mu}} = \| \partial_x D_x \Psi
  \|_{L^{\infty}_{\mu}}$, we have
  \[ | \partial_y D_y (P_s^{\kappa})^{\ast} \Psi | \leqslant K_{s,
     \Psi}^{\kappa} (- B, y) . \]
  Therefore,
  \begin{align*}
    & \mathbb{E} \left[ \int_{\mathbb{R}} | \partial_y D_y
    (P_s^{\kappa})^{\ast} \Psi |\,| \partial_y D_y P_{t - s}^{\nu} \Phi | \mathd
    y \right]\\
    & \qquad \leqslant \int_{\mathbb{R}} \mathbb{E} [K_{s, \Psi}^{\kappa} (-
    B, y) K_{t - s, \Phi}^{\nu} (B, y)] \mathd y.
  \end{align*}

  Now fix $y \in \mathbb{R}$ and let $g \in C_c^{\infty} (\mathbb{R})$ be
  nonnegative and vanish on a neighbourhood of $y$. Shifting $u$ by $g'$
  amounts to shifting $B$ by $g - g (0)$, and the densities do not change if
  we add a constant to the height. Thus by Lemma~\ref{lem:polymer-tilt} the
  functionals
  \[ F (u) \coloneqq K_{t - s, \Phi}^{\nu} (B, y), \qquad H (u) \coloneqq K_{s,
     \Psi}^{\kappa} (- B, y) \]
  satisfy
  \[ F (u + g') \leqslant F (u), \qquad H (u + g') \geqslant H (u) . \]
  Applying the correlation inequality in Lemma~\ref{lem:Harris} with $I =
  \{y\}$, we obtain
  \begin{equation}
    \label{eq:mixed-dirichlet-pr2} \mathbb{E} [K_{t - s, \Phi}^{\nu} (B, y)
    K_{s, \Psi}^{\kappa} (- B, y)] \leqslant \mathbb{E} [K_{t - s, \Phi}^{\nu}
    (B, y)] \mathbb{E} [K_{s, \Psi}^{\kappa} (- B, y)] .
  \end{equation}
  Now recall from the proof of Corollary~\ref{cor:resolvent-first-malliavin}
  that
  \[ \mathbb{E} [K_{r, \Phi}^{\nu} (B, y)] = (\| \partial_x D \Phi
     \|_{L^{\infty}_{\mu}} \ast \rho_r^{\nu}) (y), \qquad \rho_r^{\nu}
     =\mathbb{E} [\pi_{r, 0}^{\nu}] . \]
  Since $\rho_r^{\nu}$ is a probability measure, we obtain by Young's
  inequality for convolutions
  \[ \| \mathbb{E} [K_{r, \Phi}^{\nu} (B, \cdot)] \|_{L^p} \leqslant \|
     \partial_x D \Phi \|_{L^p_x L^{\infty}_{\mu}} \]
  for all $p \in [1, \infty]$. The claim follows by H{\"o}lder's inequality
  and the symmetry in law of $B$.
\end{proof}

Combining the two previous results, we arrive at the following useful bound:

\begin{proposition}
  \label{prop:semigroup-difference}
  For all $\Phi, \Psi \in \mathcal{C}$ and
  $\nu, \kappa, t > 0$, $r \in [0, t]$ and $p, p' \in [1, \infty]$ with $1 / p
  + 1 / p' = 1$, we have
  \begin{equation}
    | \langle \Psi, P^{\kappa}_r P^{\nu}_{t - r} \Phi \rangle - \langle \Psi,
    P^{\nu}_t \Phi \rangle | \leqslant | \nu - \kappa | r \| \partial_x D \Psi
    \|_{L^p_x L^{\infty}_{\mu}} \| \partial_x D \Phi \|_{L^{p'}_x
    L^{\infty}_{\mu}},
  \end{equation}
  so for $r = t$ in particular
  \begin{equation}
    | \langle \Psi, (P^{\kappa}_t - P^{\nu}_t) \Phi \rangle | \leqslant | \nu
    - \kappa | t \| \partial_x D \Psi \|_{L^p_x L^{\infty}_{\mu}} \|
    \partial_x D \Phi \|_{L^{p'}_x L^{\infty}_{\mu}} .
  \end{equation}
\end{proposition}

\section{Semigroup and generator of the KPZ fixed point}

\subsection{Construction of the limiting semigroup}\label{sec:limiting-semigroup}

\begin{proposition}
  \label{prop:semigroup-convergence}
  There exists a strongly continuous Markov
  contraction semigroup $(P_t)_{t \geqslant 0}$ on $L^2 (\mu)$ with invariant
  measure $\mu$ such that, writing $P_t^0 = P_t$, for all $\Phi \in
  \mathcal{C}$, $\nu, \kappa, t \geqslant 0$,
  \begin{equation}
    \label{eq:semigroup-strong-comparison} \|P_t^{\nu} \Phi - P_t^{\kappa}
    \Phi \|_2 \lesssim (t| \nu - \kappa |)^{1 / 4} [\Phi]_{\mathrm{BV}}^{3 /
    4} \| \partial_x D \Phi \|_{L_x^1 L_{\mu}^{\infty}}^{1 / 4} .
  \end{equation}
  Moreover, for all $\Phi, \Psi \in \mathcal{C}$ and $p, p' \in [1, \infty]$
  with $1 / p + 1 / p' = 1$,
  \begin{equation}
    \label{eq:semigroup-FP-vs-nu} | \langle \Psi, (P_t^{\nu} - P_t) \Phi
    \rangle | \leqslant \nu t \| \partial_x D \Psi \|_{L_x^p L_{\mu}^{\infty}}
    \| \partial_x D \Phi \|_{L_x^{p'} L_{\mu}^{\infty}} .
  \end{equation}
  We have $P_t^{\ast} = JP_t J$, and for every $\Phi \in L^2 (\mu)$ and
  $\lambda > 0$, as $\nu \to 0$,
  \begin{align*}
    P_t^{\nu} \Phi & \longrightarrow P_t \Phi, & (P_t^{\nu})^{\ast} \Phi &
    \longrightarrow P_t^{\ast} \Phi,\\
    R_{\lambda}^{\nu} \Phi & \longrightarrow R_{\lambda} \Phi, &
    (R_{\lambda}^{\nu})^{\ast} \Phi & \longrightarrow R_{\lambda}^{\ast} \Phi
  \end{align*}
  strongly in $L^2 (\mu)$, with the convergence of the semigroups locally
  uniform in $t \geqslant 0$. In particular, integrating
  \eqref{eq:semigroup-strong-comparison} against $e^{- \lambda t} \mathd t$,
  we obtain
  \[ \|R_{\lambda}^{\nu} \Phi - R_{\lambda}^{\kappa} \Phi \|_2 \lesssim
     \lambda^{- 5 / 4} | \nu - \kappa |^{1 / 4} [\Phi]_{\mathrm{BV}}^{3 / 4}
     \| \partial_x D \Phi \|_{L_x^1 L_{\mu}^{\infty}}^{1 / 4} . \]
\end{proposition}

\begin{proof}
  We use the regularization $\Gamma (J_{\varepsilon})$ of
  Lemma~\ref{lem:regularization}. Let $\Phi \in \mathcal{C}$ and $\nu, \kappa
  > 0$. By Corollary~\ref{cor:resolvent-first-malliavin},
  \[ [(P_t^{\nu} - P_t^{\kappa}) \Phi]_{\mathrm{BV}} \leqslant 2
     [\Phi]_{\mathrm{BV}} . \]
  Since $(P_t^{\nu} - P_t^{\kappa}) \Phi$ is bounded, by
  Lemma~\ref{lem:BV-approximation} there exists a sequence $(F_n)_n \subseteq
  \mathcal{C}$ with $F_n \to (P_t^{\nu} - P_t^{\kappa}) \Phi$ in $L^2 (\mu)$
  and $[F_n]_{\mathrm{BV}} \leqslant 2 [\Phi]_{\mathrm{BV}}$. Since $\Gamma
  (J_{\varepsilon}) F_n \in \mathcal{C}$ by Lemma~\ref{lem:regularization}, we
  obtain by Proposition~\ref{prop:semigroup-difference} with $p = \infty$ and
  by~\eqref{eq:semigroup-smoothing},
  \begin{align*}
    | \langle \Gamma (J_{\varepsilon}) (P_t^{\nu} - P_t^{\kappa}) \Phi,
    (P_t^{\nu} - P_t^{\kappa}) \Phi \rangle | & = \lim_{n \to \infty} |
    \langle \Gamma (J_{\varepsilon}) F_n, (P_t^{\nu} - P_t^{\kappa}) \Phi
    \rangle |\\
    & \leqslant t | \nu - \kappa | \liminf_{n \to \infty} \| \partial_x D
    \Gamma (J_{\varepsilon}) F_n \|_{L_x^{\infty} L_{\mu}^{\infty}} \|
    \partial_x D \Phi \|_{L_x^1 L_{\mu}^{\infty}}\\
    & \lesssim \varepsilon^{- 1} t | \nu - \kappa | [\Phi]_{\mathrm{BV}} \|
    \partial_x D \Phi \|_{L_x^1 L_{\mu}^{\infty}} .
  \end{align*}

  Consequently, by the first estimate in~\eqref{eq:semigroup-smoothing},
  \begin{align*}
    \| (P_t^{\nu} - P_t^{\kappa}) \Phi \|_2^2 & = \langle (P_t^{\nu} -
    P_t^{\kappa}) \Phi, (1 - \Gamma (J_{\varepsilon})) (P_t^{\nu} -
    P_t^{\kappa}) \Phi \rangle\\
    & \qquad + \langle \Gamma (J_{\varepsilon}) (P_t^{\nu} - P_t^{\kappa})
    \Phi, (P_t^{\nu} - P_t^{\kappa}) \Phi \rangle\\
    & \lesssim \varepsilon [\Phi]_{\mathrm{BV}}^2 + \varepsilon^{- 1} t | \nu
    - \kappa | [\Phi]_{\mathrm{BV}} \| \partial_x D \Phi \|_{L_x^1
    L_{\mu}^{\infty}} .
  \end{align*}

  Optimizing over $\varepsilon > 0$ gives
  \eqref{eq:semigroup-strong-comparison}.

  In particular, $(P_t^{\nu} \Phi)_{\nu > 0}$ is Cauchy in $L^2 (\mu)$ as $\nu
  \to 0$, locally uniformly in $t \geqslant 0$. By density of $\mathcal{C}$
  and contractivity this extends to every $\Phi \in L^2 (\mu)$, and we denote
  the limit by $P_t \Phi$. The semigroup property, positivity, preservation of
  constants and invariance of $\mu$ pass to the limit by strong convergence.
  Strong continuity follows from the locally uniform convergence.

  Letting $\kappa \to 0$ in \eqref{eq:semigroup-strong-comparison} and in
  Proposition~\ref{prop:semigroup-difference} proves the two comparison
  estimates also for the limiting semigroup. Finally, since
  $(P_t^{\nu})^{\ast} = JP_t^{\nu} J$, we obtain $P_t^{\ast} = JP_t J$ and
  strong convergence of the adjoint semigroups. The strong resolvent
  convergence follows by dominated convergence.
\end{proof}

So far we did not use any stochastic integrability. We now use a result of
Wu~\cite{Wu2026}, which relies on stochastic integrability, to identify the
limiting semigroup with that constructed in \cite{Matetski2021}.

Recall that in our scaling convention the KPZ fixed point started in $h_0$ is
given by
\[ \mathfrak{h}_t (x ; h_0) = \frac{1}{\sqrt{2}}
   \mathfrak{h}^{\mathrm{MQR}}_{2 \sqrt{2} t} (x ; \sqrt{2} h_0), \]
where $\mathfrak{h}^{\mathrm{MQR}}$ denotes the KPZ fixed point in the
normalization of \cite{Matetski2021}. We write $\mathfrak{u}_t = \partial_x
\mathfrak{h}_t$ for its distributional spatial derivative. To check the
normalization, recall that the usual $1 : 2 : 3$ rescaling of the KPZ equation
with diffusivity $1 / 2$, coefficient $1 / 2$ in front of the nonlinearity and
noise strength $1$ is given, up to additive centering, by
\[ h_t^{[T]} (x) = 2^{1 / 3} T^{- 1 / 3} h_{Tt} (2^{1 / 3} T^{2 / 3} x) . \]
Consequently,
\[ \frac{1}{\sqrt{2}} h^{[T]}_{2 \sqrt{2} t} (x) \]
solves the KPZ equation in our normalization with $\nu = 2^{- 1 / 6} T^{- 1 /
3}$, up to additive centering.

\begin{proposition}
  \label{prop:semigroup-identification}
  The semigroup $(P_t)_{t \geqslant 0}$
  constructed in Proposition~\ref{prop:semigroup-convergence} is the
  transition semigroup of the stationary slope process $(\mathfrak{u}_t)_{t
  \geqslant 0}$ of the KPZ fixed point.
\end{proposition}

\begin{proof}
  Let $B$ be a two-sided Brownian motion with $B (0) = 0$ and write $\eta =
  \partial_x B$. Recall from \cite{Gubinelli2018Energy} that the stationary
  energy solution to the stochastic Burgers equation started in $\eta$ is
  given by the spatial derivative of the Cole--Hopf solution to the KPZ
  equation started in $B$.

  For a continuous function $h_0$ of at most linear growth, let $h^{\nu}$ be
  the Cole--Hopf solution to the KPZ equation started in $h_0$. By Theorem~1.8
  of \cite{Wu2026}, after a change of normalization and subtraction of a
  deterministic function of time,
  \[ h^{\nu} \longrightarrow \mathfrak{h} (\cdot ; h_0) \]
  in distribution in $C ((0, \infty) \times \mathbb{R})$ equipped with the
  topology of locally uniform convergence. The additive centering disappears
  upon taking the spatial derivative.

  In particular, for $\Phi \in \mathcal{C}$ and $t > 0$ we have
  \[ \lim_{\nu \rightarrow 0} \mathbb{E} [\Phi (\partial_x h_t^{\nu})]
     =\mathbb{E} [\Phi (\partial_x \mathfrak{h}_t (\cdot ; h_0))], \]
  since $h \mapsto \Phi (\partial_x h)$ is bounded and continuous on $C
  (\mathbb{R})$ equipped with the topology of locally uniform convergence.

  Since almost surely $B$ is of at most linear growth, we can apply this
  convergence conditionally on $B$ to obtain $P_t^{\nu} \Phi (\eta)
  \rightarrow \mathbb{E} [\Phi (\mathfrak{u}_t) \mid \mathfrak{u}_0 = \eta]$
  almost surely and therefore also in $L^2$ by dominated convergence. By
  Proposition~\ref{prop:semigroup-convergence} we obtain
  \[ P_t \Phi (\eta) =\mathbb{E} [\Phi (\mathfrak{u}_t) \mid \mathfrak{u}_0 =
     \eta] . \qedhere \]
\end{proof}

\begin{corollary}
  \label{cor:BV-contraction}
  Let $F \in L^2 (\mu)$ with $[F]_{\mathrm{BV}} <
  \infty$. Then for all $t \geqslant 0$ and $\lambda > 0$ we have
  \[ [P_t F]_{\mathrm{BV}}, [P_t^{\ast} F]_{\mathrm{BV}} \leqslant
     [F]_{\mathrm{BV}} \]
  and
  \[ [R_{\lambda} F]_{\mathrm{BV}}, [R_{\lambda}^{\ast} F]_{\mathrm{BV}}
     \leqslant \lambda^{- 1} [F]_{\mathrm{BV}} . \]
\end{corollary}

\begin{proof}
  For $F \in \mathcal{C}$ the first bound follows from
  Corollary~\ref{cor:resolvent-first-malliavin},
  Proposition~\ref{prop:semigroup-convergence} and lower semicontinuity of
  $[\cdot]_{\mathrm{BV}}$ under $L^2 (\mu)$ convergence. Indeed, by the
  Cameron--Martin theorem, convergence in probability is preserved under
  shifts by $g'$ for every $g \in C_c^{\infty} (\mathbb{R})$. The bound for
  the adjoint follows by conjugation with $J$, since $[JF]_{\mathrm{BV}} =
  [F]_{\mathrm{BV}}$. The resolvent bounds follow by integrating against $e^{-
  \lambda t} \mathd t$.

  For general $F \in L^2 (\mu)$ with $[F]_{\mathrm{BV}} < \infty$, let
  $F^{(n)} = (- n) \vee (F \wedge n)$. Since truncation is $1$-Lipschitz, we
  have
  \[ [F^{(n)}]_{\mathrm{BV}} \leqslant [F]_{\mathrm{BV}} . \]
  By Lemma~\ref{lem:BV-approximation} we can therefore choose $F_n \in
  \mathcal{C}$ with
  \[ \|F_n - F^{(n)} \|_{L^2 (\mu)} \leqslant n^{- 1}, \qquad
     [F_n]_{\mathrm{BV}} \leqslant [F]_{\mathrm{BV}} . \]
  Since $F_n \to F$ in $L^2 (\mu)$, the assertion follows by continuity of the
  semigroup and resolvent in $L^2 (\mu)$ and lower semicontinuity of the BV
  seminorm.
\end{proof}

\subsection{Description of the infinitesimal generator}\label{sec:generator}

Let now $L$ be the infinitesimal generator of the KPZ fixed point semigroup
$(P_t)_{t \geqslant 0}$ in $L^2 (\mu)$ and let, for $\lambda > 0$,
\[ R_{\lambda} = (\lambda - L)^{- 1} \]
be its resolvent. Since $L^{\nu} = \nu L_0 + G$, we expect that $L$ is a
realization of $G$. To make this precise, we will pass to the limit in the
weak resolvent equation for $R_{\lambda}^{\nu}$.

\paragraph{The weak pairing.} By Corollary~\ref{cor:BV-contraction}, for $\Phi
\in \mathcal{C}$ we have
\[ [R_{\lambda} \Phi]_{\mathrm{BV}} \leqslant \lambda^{- 1}
   [\Phi]_{\mathrm{BV}} . \]
We will show that this regularity suffices to make sense of the weak resolvent
equation
\[ \langle R_{\lambda} \Phi, (\lambda + G) V \rangle = \langle \Phi, V
   \rangle, \qquad V \in \mathcal{P}. \]
More generally, we would like to define
\[ \langle F, GV \rangle \]
for $F \in L^2 (\mu)$ with $[F]_{\mathrm{BV}} < \infty$. The difficulty is
that the Sobolev regularity $F \in \mathcal{H}^{1 / 2 - s}_0$ for $s > 0$ from
Lemma~\ref{lem:BV-to-Sobolev} is insufficient for this purpose. Indeed,
already for $V = u (f)$ and $F = \sum_{n \geqslant 0} I_n (f_n)$ we have
formally
\[ \langle F, GV \rangle = - 2 \int_{\mathbb{R}} f' (x) f_2 (x, x) \mathd x,
\]
and the Sobolev trace theorem requires more than $1 / 2$ derivative. The
improved regularity estimate of Lemma~\ref{lem:BV-to-Sobolev} requires an
additional assumption on the height derivative and it gives exponential chaos
weights. Instead, we bound the pairing directly in terms of
$[F]_{\mathrm{BV}}$, following the idea of \cite{Observables}, (7.6). The
key observation is that by Lemma~\ref{lem:malliavin-BV-bound} we can integrate
by parts in directions $g'$ with $g \in C_c^{\infty} (\mathbb{R})$ at a cost
of $[F]_{\mathrm{BV}} \|g\|_{\infty}$. This allows us to exploit the
cancellation between mollifiers at different scales.

Let $j \in C_c^{\infty} (\mathbb{R})$ be an even probability density supported
in $[- 1, 1]$, set $j_{\varepsilon} = \varepsilon^{- 1} j (\varepsilon^{- 1}
\cdot)$ and write $u_{\varepsilon} (x) = u (j_{\varepsilon, x})$ for
$j_{\varepsilon, x} = j_{\varepsilon} (x - \cdot)$. With $\diamond$ denoting
the Wick product, we define
\[ G_{\varepsilon} V = - \int_{\mathbb{R}} u_{\varepsilon} (x)^{\diamond 2}
   \partial_x D_x V \mathd x. \]
\begin{lemma}
  \label{lem:selection-trace}
  Let $s \in (0, 1 / 2)$, let $F \in L^2 (\mu)$
  with $[F]_{\mathrm{BV}} < \infty$, and let $V \in \mathcal{P}$. Then the
  pairing $\langle F, GV \rangle = \lim_{\varepsilon \rightarrow 0} \langle F,
  G_{\varepsilon} V \rangle$ is well defined, and it satisfies
  \begin{equation}
    \label{eq:selection-trace} | \langle F, GV \rangle | \lesssim_s
    (\|F\|_{L^2 (\mu)} + [F]_{\mathrm{BV}}) \|V\|_{\mathcal{H}^{1 + s}_2} .
  \end{equation}
  In particular, it extends continuously to $V \in \mathcal{H}^{1 + s}_2$.

  Moreover, if $F_n \to F$ weakly in $L^2 (\mu)$ and $\sup_n
  [F_n]_{\mathrm{BV}} < \infty$, then
  \[ \langle F_n, GV \rangle \longrightarrow \langle F, GV \rangle \]
  for all $V \in \mathcal{H}^{1 + s}_2$.
\end{lemma}

We give the proof in Appendix~\ref{app:weak-pairing}. Note that whenever $F$
has sufficient Sobolev regularity to define $\langle F, GV \rangle$ by
duality, the two definitions agree. Indeed, for $V \in \mathcal{P}$ we have
$G_{\varepsilon}^+ V \to G^+ V$ in $\mathcal{H}^{- r}_0$ for every $r > 1 /
2$, by dominated convergence in the Fourier representation of the chaos
kernels.

For $F \in L^2 (\mu)$ with $[F]_{\mathrm{BV}} < \infty$ we can therefore
define $GF$ in the weak sense by
\[ \langle GF, V \rangle \coloneqq - \langle F, GV \rangle, \qquad V \in
   \mathcal{P}. \]
In particular, $GF \in L^2 (\mu)$ means that this functional extends
continuously to $L^2 (\mu)$.

\paragraph{The resolvent equation and the generator.} We now pass to the limit
in the viscous resolvent equation. Along the way we obtain Sobolev regularity
estimates for $R_{\lambda} \Phi$ from the uniform estimates on the viscous
semigroups established in Section~\ref{sec:viscous-semigroups}.

\begin{proposition}
  For all $\Phi \in \mathcal{C}$ and $s \in (0, 1)$
  \[ \|C_s^{-\mathcal{N}} R_{\lambda} \Phi \|_{\mathcal{H}^s_0}
     \lesssim_{\Phi, s} \lambda^{- 1} . \]
  For $s \in (0, 1 / 2)$ we also have
  \[ \|R_{\lambda} \Phi \|_{\mathcal{H}^s_0} \lesssim_{\Phi, s} \lambda^{- 1}
     . \]
  Moreover,
  \[ (\lambda - G) R_{\lambda} \Phi = \Phi . \]
\end{proposition}

\begin{proof}
  By Proposition~\ref{prop:semigroup-convergence}, $R_{\lambda}^{\nu} \Phi
  \rightarrow R_{\lambda} \Phi$ strongly in $L^2 (\mu)$. Moreover, by
  Corollary~\ref{cor:semigroup-regularity}, the following bound holds
  uniformly in $\nu > 0$:
  \[ \|C_s^{-\mathcal{N}} R_{\lambda}^{\nu} \Phi \|_{\mathcal{H}^s_0}
     \leqslant \int_0^{\infty} e^{- \lambda t} \|C_s^{-\mathcal{N}} P_t^{\nu}
     \Phi \|_{\mathcal{H}^s_0} \mathd t \lesssim_{\Phi, s} \lambda^{- 1} . \]
  Consequently,
  \[ C_s^{-\mathcal{N}} R_{\lambda}^{\nu} \Phi \longrightarrow
     C_s^{-\mathcal{N}} R_{\lambda} \Phi \]
  weakly in $\mathcal{H}^s_0$, and the claimed estimate follows by weak lower
  semicontinuity of the norm. The unweighted estimate follows analogously.

  Let now $V \in \mathcal{P}$. By the weak Kolmogorov equation solved by
  $(P_t^{\nu})_{t \geqslant 0}$ we have
  \[ \langle R_{\lambda}^{\nu} \Phi, (\lambda - \nu L_0 + G) V \rangle =
     \langle \Phi, V \rangle . \]
  Since $R_{\lambda}^{\nu} \Phi \to R_{\lambda} \Phi$ weakly in $L^2 (\mu)$
  and $[R_{\lambda}^{\nu} \Phi]_{\mathrm{BV}} \leqslant \lambda^{- 1}
  [\Phi]_{\mathrm{BV}}$, Lemma~\ref{lem:selection-trace} gives
  \[ \langle R_{\lambda}^{\nu} \Phi, GV \rangle \longrightarrow \langle
     R_{\lambda} \Phi, GV \rangle . \]
  Moreover,
  \[ \nu | \langle R_{\lambda}^{\nu} \Phi, L_0 V \rangle | \leqslant
     \frac{\nu}{\lambda} \| \Phi \|_2 \|L_0 V\|_2 \longrightarrow 0. \]
  Therefore,
  \[ \langle R_{\lambda} \Phi, (\lambda + G) V \rangle = \langle \Phi, V
     \rangle, \]
  which proves the claim by taking the adjoint once more.
\end{proof}

The weak resolvent equation extends to right hand sides in $L^2 (\mu)$ with
finite BV seminorm.

\begin{corollary}
  \label{cor:selection-extension}
  Let $F \in L^2 (\mu)$ with $[F]_{\mathrm{BV}}
  < \infty$. Then
  \[ (\lambda - G) R_{\lambda} F = F, \qquad (\lambda + G) R_{\lambda}^{\ast}
     F = F. \]
\end{corollary}

\begin{proof}
  Approximate $F$ in $L^2 (\mu)$ by $(F_n)_n \subset \mathcal{C}$ with
  $[F_n]_{\mathrm{BV}} \leqslant [F]_{\mathrm{BV}}$ as in the proof of
  Corollary~\ref{cor:BV-contraction}. Since
  \[ (\lambda - G) R_{\lambda} F_n = F_n, \qquad [R_{\lambda}
     F_n]_{\mathrm{BV}} \leqslant \lambda^{- 1} [F]_{\mathrm{BV}}, \]
  the assertion follows from Lemma~\ref{lem:selection-trace} and conjugation
  with $J$.
\end{proof}

We can now identify the action of the generator on a core.

\begin{theorem}
  For any $\lambda > 0$ the space
  \[ \mathcal{D}_{\lambda} \coloneqq R_{\lambda} \mathcal{C} \]
  is a core for $L$. We have
  \[ \mathcal{D}_{\lambda} \subset \bigcap_{s \in (0, 1 / 2)} \mathcal{H}^s_0,
     \qquad C_s^{-\mathcal{N}} \mathcal{D}_{\lambda} \subset \mathcal{H}^s_0,
     \qquad s \in (0, 1), \]
  and
  \[ L|_{\mathcal{D}_{\lambda}} = G|_{\mathcal{D}_{\lambda}}, \qquad \text{so
     in particular } L = \overline{G|_{\mathcal{D}_{\lambda}}} . \]
\end{theorem}

\begin{proof}
  The regularity follows from the previous proposition. Moreover, for $\Phi
  \in \mathcal{C}$ we have
  \[ LR_{\lambda} \Phi = \lambda R_{\lambda} \Phi - \Phi = GR_{\lambda} \Phi .
  \]
  It remains to show that $\mathcal{D}_{\lambda}$ is a core. Let $F \in
  \mathrm{dom} (L)$ and let $(\Phi_n) \subset \mathcal{C}$ converge to
  $(\lambda - L) F$ in $L^2 (\mu)$. Then
  \[ F_n \coloneqq R_{\lambda} \Phi_n \longrightarrow F \]
  in $L^2 (\mu)$ and
  \[ LF_n = \lambda F_n - \Phi_n \longrightarrow LF \]
  in $L^2 (\mu)$, which proves the claim.
\end{proof}

\subsection{Nonuniqueness of the weak resolvent equation and anomalous
dissipation}

We have seen that $L$ agrees with $G$ on the core $R_{\lambda} \mathcal{C}$.
This raises the question if we can reconstruct $L$ from knowing $G$ on a
suitable core that is defined without reference to $R_{\lambda}$ or to the
semigroup of $L$ itself. A natural attempt could be to consider a domain for
$G$ consisting of sufficiently regular functions. Here we explain why
regularity alone is not sufficient.

\begin{proposition}
  \label{prop:selection-counterexample}
  For every $\lambda > 0$ there is a
  nonzero $F \in L^{\infty} (\mu)$ with $[F]_{\mathrm{BV}} < \infty$ and such
  that for all $s \in (0, 1)$ there exists $C_s > 1$ with $C_s^{-\mathcal{N}}
  F \in \mathcal{H}^s_0$, which solves
  \[ (\lambda - G) F = 0. \]
\end{proposition}

In particular, on the regularity class we obtained for the resolvent the weak
realization of $G$ is not dissipative. Indeed, for the functions from the
proposition we have
\[ \langle F, GF \rangle = \lambda \|F\|_2^2 > 0. \]
In fact, every $\lambda > 0$ is an eigenvalue of this realization of $G$, so
that by the Hille--Yosida theorem it admits no extension generating a strongly
continuous semigroup on $L^2 (\mu)$. Thus, to identify the generator of the
KPZ fixed point, we need an additional criterion which selects a suitable
restriction of $G$.

\begin{proof}
  The idea is to compare the forward and backward dynamics. For $\Phi \in
  \mathcal{C}$ let
  \[ W_{\Phi} = (R_{\lambda} + R_{\lambda}^{\ast} - 2 \lambda R_{\lambda}
     R_{\lambda}^{\ast}) \Phi . \]
  Note that for bounded $F$ with $[F]_{\mathrm{BV}} < \infty$ the resolvents
  preserve these two properties by Corollary~\ref{cor:BV-contraction}, so that
  $W_{\Phi} \in L^{\infty}$ and $[W_{\Phi}]_{\mathrm{BV}} < \infty$. By
  Corollary~\ref{cor:selection-extension}, for every bounded $F$ with
  $[F]_{\mathrm{BV}} < \infty$ we have
  \begin{equation}
    (\lambda - G) R_{\lambda} F = F, \qquad (\lambda + G) R_{\lambda}^{\ast} F
    = F, \label{eq:selection-two}
  \end{equation}
  and since $(\lambda - G) = - (\lambda + G) + 2 \lambda$ and taking $F =
  R_{\lambda}^{\ast} \Phi$ in the first equation, we obtain
  \[ (\lambda - G) W_{\Phi} = \Phi + (2 \lambda R_{\lambda}^{\ast} \Phi -
     \Phi) - 2 \lambda R_{\lambda}^{\ast} \Phi = 0. \]
  To see that $W_{\Phi}$ need not vanish, note that
  \begin{align}
    \langle \Phi, W_{\Phi} \rangle & = 2 \langle \Phi, R_{\lambda}^{\ast}
    \Phi \rangle - 2 \lambda \|R_{\lambda}^{\ast} \Phi \|_2^2 \nonumber\\
    & = 2 \langle (\lambda - L^{\ast}) R_{\lambda}^{\ast} \Phi,
    R_{\lambda}^{\ast} \Phi \rangle - 2 \lambda \|R_{\lambda}^{\ast} \Phi
    \|_2^2 \nonumber\\
    & = 2 \langle (- L^{\ast}) R_{\lambda}^{\ast} \Phi, R_{\lambda}^{\ast}
    \Phi \rangle \geqslant 0 \label{eq:selection-dissipation}
  \end{align}
  If this vanished for all $\Phi \in \mathcal{C}$, then using that
  $R_{\lambda}^{\ast} \mathcal{C}$ is a core for $L^{\ast}$ we would obtain
  that
  \[ \langle (- L^{\ast}) F, F \rangle = 0, \qquad F \in D (L^{\ast}) . \]
  Since for $F \in D (L^{\ast})$,
  \[ \partial_t \|P_t^{\ast} F\|_2^2 = 2 \langle P_t^{\ast} F, L^{\ast}
     P_t^{\ast} F \rangle = 0, \]
  this would imply by density that $P_t^{\ast}$ is an isometry, contradicting
  Lemma~\ref{lem:strict-dissipation} below.

  It remains to establish the claimed regularity, which would follow from
  Lemma~\ref{lem:BV-to-Sobolev} if we knew that $\mathbb{E} [| - \partial_x D
  W_{\Phi} | (\mathd x)] \leqslant M \mathd x$. Since we do not know this, we
  make use of spatial translation invariance to replace $W_{\Phi}$ by a random
  variable $F_{\varepsilon}$ which does satisfy the required uniform bound on
  $\mathbb{E} [| - \partial_x D F_{\varepsilon} | (\mathd x)]$. Write $\tau_y
  F (u) \coloneqq F (u (\cdot + y))$ and let $j \in C_c^{\infty} (\mathbb{R})$
  be an even probability density and $j_{\varepsilon} = \varepsilon^{- 1} j
  (\varepsilon^{- 1} \cdot)$. Set
  \[ F_{\varepsilon} \coloneqq \int_{\mathbb{R}} j_{\varepsilon} (y) \tau_y
     W_{\Phi} \mathd y. \]
  Since spatial translations act strongly continuously on $L^2 (\mu)$, we have
  $F_{\varepsilon} \to W_{\Phi}$ in $L^2 (\mu)$, and in particular
  $F_{\varepsilon} \neq 0$ for all sufficiently small $\varepsilon > 0$.
  Moreover,
  \[ \|F_{\varepsilon} \|_{\infty} \leqslant \|W_{\Phi} \|_{\infty}, \qquad
     [F_{\varepsilon}]_{\mathrm{BV}} \leqslant [W_{\Phi}]_{\mathrm{BV}} . \]
  Since $G^+$ and $G^-$ preserve the sum of the Fourier frequencies, $G$
  commutes with spatial translations. Consequently, by translation invariance
  of $\mu$, for every $V \in \mathcal{P}$ we have
  \[ \langle \tau_y W_{\Phi}, (\lambda + G) V \rangle = \langle W_{\Phi},
     (\lambda + G) \tau_{- y} V \rangle = 0. \]
  Integrating against $j_{\varepsilon} (y) \mathd y$ gives $(\lambda - G)
  F_{\varepsilon} = 0$ in the weak sense.

  By translation invariance of $\mu$ and linearity of the distributional
  derivative we obtain
  \begin{align*}
    \mathbb{E} [| - \partial_x D F_{\varepsilon} | (\mathd x)] & \leqslant
    (j_{\varepsilon} \ast \mathbb{E}[| - \partial_x DW_{\Phi} |]) (x) \mathd x
    \leqslant \|j_{\varepsilon} \|_{\infty} [W_{\Phi}]_{\mathrm{BV}} \mathd x,
  \end{align*}
  where the second step follows from Lemma~\ref{lem:malliavin-BV-bound}. The
  claimed regularity of $F = F_{\varepsilon}$ now follows from
  Lemma~\ref{lem:BV-to-Sobolev}.
\end{proof}

The following strict dissipation result is shown using the variational
characterization of the KPZ fixed point from \cite{Dauvergne2022}.

\begin{lemma}
  \label{lem:strict-dissipation}
  Let $t > 0$. Then for every nonconstant $F \in
  L^2 (\mu)$ we have
  \[ \max \{\|P_t F\|_2, \|P_t^{\ast} F\|_2 \} < \|F\|_2 . \]
\end{lemma}

\begin{proof}
  It suffices to prove the assertion for $P_t^{\ast}$, since $P_t =
  JP_t^{\ast} J$ and $J$ preserves the norm and maps nonconstant functions to
  nonconstant functions. Suppose that $\|P_t^{\ast} F\|_2 = \|F\|_2$. Since
  \[ P_t^{\ast} F (\mathfrak{u}_t) =\mathbb{E} [F (\mathfrak{u}_0) \mid
     \mathfrak{u}_t], \]
  there exists a measurable function $\Phi$ such that $F (\mathfrak{u}_0) =
  \Phi (\mathfrak{u}_t)$ almost surely. Recall the variational representation
  of the stationary KPZ fixed point
  \[ \mathfrak{h}_t (B) (x) = \sup_{y \in \mathbb{R}} \{B (y) +\mathcal{L}_t
     (y, x)\}, \qquad \mathfrak{u}_t = \partial_x \mathfrak{h}_t (B), \]
  where $B$ is a two-sided Brownian motion independent of the appropriately
  rescaled directed landscape $\mathcal{L}_t$. By Lemma~9.1 of
  \cite{Dauvergne2022}, for $y \leqslant y'$ and $x \leqslant x'$ we have
  \[ \mathcal{L}_t (y, x) +\mathcal{L}_t (y', x') \geqslant \mathcal{L}_t (y,
     x') +\mathcal{L}_t (y', x) . \]
  Let $g \in C_c^{\infty} (\mathbb{R})$, let $I$ be a compact interval
  containing the support of $g$ and let $a < \inf I$, $b > \sup I$. Consider
  the event
  \[ A = \{ \sup_{y \in I} \{B (y) +\mathcal{L}_t (y, 0)\}+\|g\|_{\infty} <
     \min_{z \in \{a, b\}} \{B (z) +\mathcal{L}_t (z, 0)\} \} . \]
  We claim that
  \begin{equation}
    \label{eq:strict-dissipation-conditional} \mathbb{P} (A \mid B) > 0 \qquad
    \text{almost surely} .
  \end{equation}
  Indeed, by the definition of the Airy sheet and its flip symmetry, see
  Definition~8.1 and Lemma~9.1 of \cite{Dauvergne2022}, the process $y
  \mapsto \mathcal{L}_t (y, 0)$ has the law of a rescaled and reflected top
  curve of the parabolic Airy line ensemble. By the Brownian Gibbs property
  \cite[Theorem~3.1]{Corwin2014}, conditionally on the other curves and on
  its values outside an interval containing $[a, b]$ in its interior, the top
  curve is a Brownian bridge with the prescribed endpoints, conditioned to
  stay above the second curve. For every fixed continuous $B$, we can choose a
  continuous path with these endpoints, strictly above the second curve, whose
  values at $a$ and $b$ are sufficiently large compared to its values on $I$
  so that the inequality defining $A$ holds. Since every sufficiently small
  uniform neighbourhood of this path has positive conditional probability,
  this proves~\eqref{eq:strict-dissipation-conditional}.

  On $A$, for all $x \geqslant 0$ and $y \in I$,
  \begin{align*}
    B (y) +\mathcal{L}_t (y, x) & \leqslant B (y) +\mathcal{L}_t (y, 0)
    +\mathcal{L}_t (b, x) -\mathcal{L}_t (b, 0)\\
    & < B (b) +\mathcal{L}_t (b, x) .
  \end{align*}

  Similarly, for $x \leqslant 0$ we can use $a$ instead of $b$. Consequently,
  on $A$ the suprema defining $\mathfrak{h}_t (B) (x)$ and $\mathfrak{h}_t (B
  + g) (x)$ can both be restricted to $y \notin I$ for every $x \in \mathbb{R}$,
  and therefore
  \[ \mathfrak{h}_t (B + g) = \mathfrak{h}_t (B), \qquad \text{on } A. \]
  On the other hand, by the Cameron-Martin theorem we have almost surely
  \begin{align*}
    F (\partial_x B) & = \Phi (\partial_x \mathfrak{h}_t (B)),\\
    F (\partial_x B + g') & = \Phi (\partial_x \mathfrak{h}_t (B + g)) .
  \end{align*}

  Here we used that adding a constant to the initial height does not affect
  the slope process, so that we can replace $B + g - g (0)$ by $B + g$.
  Consequently,
  \[ F (\partial_x B + g') = F (\partial_x B) \qquad \text{almost surely on }
     A. \]
  Since this equality is measurable with respect to $B$, it follows
  from~\eqref{eq:strict-dissipation-conditional} that
  \[ F (\eta + g') = F (\eta) \qquad \text{almost surely} . \]
  As $g \in C_c^{\infty} (\mathbb{R})$ was arbitrary, the Cameron--Martin
  formula yields
  \[ \mathbb{E} \left[ F (\eta) \exp \left( \eta (g') - \frac{1}{2} \|g'
     \|_{L^2 (\mathbb{R})}^2 \right) \right] =\mathbb{E} [F (\eta)] . \]
  Since the set of derivatives of functions in $C_c^{\infty} (\mathbb{R})$ is
  dense in $L^2 (\mathbb{R})$ and the Wick exponentials are total in $L^2
  (\mu)$, we conclude that $F$ is constant.
\end{proof}

\begin{corollary}[Anomalous dissipation]
  \label{cor:anomalous-dissipation}
  For every nonconstant $\Phi \in L^2 (\mu)$
  and every $t > 0$ we have
  \[ \lim_{\nu \to 0} 2 \nu \int_0^t \|(- L_0)^{1 / 2} P_s^{\nu} \Phi \|_2^2
     \mathd s = \| \Phi \|_2^2 - \|P_t \Phi \|_2^2 =\mathbb{E} [\mathrm{Var}
     (\Phi (\mathfrak{u}_t) \mid \mathfrak{u}_0)] > 0. \]
\end{corollary}

\begin{proof}
  By Lemma~2.22 of \cite{Gubinelli2020} and its extension to the real line
  in Section~5.3 therein, we have
  \[ \langle F, L^{\nu} F \rangle = - \nu \|(- L_0)^{1 / 2} F\|_2^2, \qquad F
     \in D (L^{\nu}) . \]
  Applying this identity to $P_s^{\nu} \Phi$ and integrating in time, we
  obtain
  \[ \|P_t^{\nu} \Phi \|_2^2 + 2 \nu \int_0^t \|(- L_0)^{1 / 2} P_s^{\nu} \Phi
     \|_2^2 \mathd s = \| \Phi \|_2^2, \]
  first for $\Phi \in D (L^{\nu})$ and then for all $\Phi \in L^2 (\mu)$ by
  density. The first equality now follows from the strong convergence of the
  semigroups in Proposition~\ref{prop:semigroup-convergence}. The second
  equality follows from stationarity and the law of total variance, and strict
  positivity follows from Lemma~\ref{lem:strict-dissipation}.
\end{proof}

\begin{remark}
  We can interpret the Kolmogorov equation
  \[ \partial_t F^{\nu} = (\nu L_0 + G) F^{\nu} \]
  as an infinite-dimensional transport-diffusion equation on Gaussian space
  with a divergence-free singular drift.
  Corollary~\ref{cor:anomalous-dissipation} shows that this equation exhibits
  anomalous dissipation for every nonconstant initial condition in $L^2
  (\mu)$. The limiting dissipation measures precisely the randomness of the
  KPZ fixed point conditional on its initial condition, despite the fact that
  both the viscosity and the noise strength vanish in the limit. For the
  corresponding phenomenon in finite-dimensional transport-diffusion equations
  and its relation to nonuniqueness of the limiting transport equation, see
  e.g. \cite{Drivas2022,Colombo2023,Johansson2026}.

  To see how this relates to the nonuniqueness of our weak resolvent equation,
  consider the carr{\'e} du champ $\Gamma_L (F) = L (F^2) - 2 FLF$ whenever
  the right hand side is defined. For $F \in D (L)$ we can always define its
  integral by
  \begin{align*}
    \mathcal{E}_L (F) & \coloneqq \lim_{t \downarrow 0} \frac{1}{t} \int (P_t
    (F^2) - (P_t F)^2) \mathd \mu = \lim_{t \downarrow 0} \frac{\|F\|_2^2 -
    \|P_t F\|_2^2}{t} = - 2 \langle F, LF \rangle,
  \end{align*}
  where we use the extension of $P_t$ to $L^1 (\mu)$ and invariance of $\mu$.
  Similarly,
  \[ \mathcal{E}_{L^{\ast}} (F) = \lim_{t \downarrow 0} \frac{1}{t}
     \mathbb{E} [\mathrm{Var} (F (\mathfrak{u}_0) \mid \mathfrak{u}_t)],
     \qquad F \in D (L^{\ast}) . \]
  Let now $\Phi \in \mathcal{C}$ and set $F_{\nu} = (R_{\lambda}^{\nu})^{\ast}
  \Phi$. Applying Lemma~2.22 of \cite{Gubinelli2020} for the adjoint
  generator and using the strong resolvent convergence, we have
  \begin{align*}
    \lim_{\nu \to 0} 2 \nu \|(- L_0)^{1 / 2} F_{\nu} \|_2^2 & = \lim_{\nu \to
    0} (2 \langle \Phi, F_{\nu} \rangle - 2 \lambda \|F_{\nu} \|_2^2)
    =\mathcal{E}_{L^{\ast}} (R_{\lambda}^{\ast} \Phi) = \langle \Phi,
    W_{\Phi} \rangle .
  \end{align*}

  Thus, whenever the limiting dissipation is strictly positive, $W_{\Phi}$ is
  a nontrivial solution to the homogeneous equation $(\lambda - G) W_{\Phi} =
  0$, and
  \[ \|(- L_0)^{1 / 2} (R_{\lambda}^{\nu})^{\ast} \Phi \|_2 \simeq_{\lambda,
     \Phi} \nu^{- 1 / 2} . \]
  This also explains why the formal skew-symmetry of $G$ does not extend to
  the generator $L$. While $L$ agrees with $G$ on a core, the regularity of
  elements of this core is insufficient to justify the formal cancellation
  $\langle F, GF \rangle = 0$. In particular, we have with
  $\mathcal{D}_{\lambda} = R_{\lambda} \mathcal{C}$ and
  $\mathcal{D}_{\lambda}^{\ast} = R^{\ast}_{\lambda} \mathcal{C}$
  \[ L = \overline{G|_{\mathcal{D}_{\lambda}}}, \qquad L^{\ast} = \overline{-
     G|_{\mathcal{D}_{\lambda}^{\ast}}}, \qquad \text{but} \qquad L^{\ast}
     \neq - L. \]
  The direction of time thus enters through the choice of domain for the
  forward and backward generators.
\end{remark}

\subsection{Selection by the viscosity defect}\label{sec:viscosity-defect}

Set
\[ \mathcal{A}_{\mathrm{BV}} = \{F \in L^2 (\mu) : [F]_{\mathrm{BV}} <
   \infty\} . \]
For $\lambda > 0$ and $\Phi \in L^2 (\mu)$ we call $F \in
\mathcal{A}_{\mathrm{BV}}$ a weak solution of $(\lambda - G) F = \Phi$ if
\[ \lambda \langle F, V \rangle + \langle F, GV \rangle = \langle \Phi, V
   \rangle, \qquad V \in \mathcal{P}, \]
where the second pairing is defined in Lemma~\ref{lem:selection-trace}. In
particular $GF = \lambda F - \Phi \in L^2 (\mu)$.
Proposition~\ref{prop:selection-counterexample} shows that the equation alone
does not determine $F$. We identify the solution selected by the viscous
dynamics by testing $F$ against the adjoint evolution at positive viscosity.

Let $\Gamma (J_{\varepsilon})$ be the regularization of
Lemma~\ref{lem:regularization} and write
\[ \mathcal{B}_{\varepsilon} (F, H) = \langle F, (- L_0) \Gamma
   (J_{\varepsilon})^2 H \rangle . \]
We integrate in time before removing the smoothing.

\begin{proposition}
  \label{prop:selection-comparison}
  Let $F \in \mathcal{A}_{\mathrm{BV}}$. For
  every $t, \nu > 0$ and $\Psi \in \mathcal{C}$ the viscosity defect
  \[ \mathfrak{m}_t^{\nu} (F, \Psi) = \lim_{\varepsilon \downarrow 0} \nu
     \mathcal{B}_{\varepsilon} (F, \int_0^t (P_r^{\nu})^{\ast} \Psi \mathd r)
  \]
  is well defined. If $GF \in L^2 (\mu)$, then
  \begin{equation}
    \label{eq:selection-comparison} \langle P_t^{\nu} F - F, \Psi \rangle -
    \int_0^t \langle P_r^{\nu} GF, \Psi \rangle \mathd r =
    -\mathfrak{m}_t^{\nu} (F, \Psi) .
  \end{equation}
\end{proposition}

\begin{proof}
  We use the properties of $\Gamma (J_{\varepsilon})$ from
  Lemma~\ref{lem:regularization}.

  Fix $t, \nu > 0$ and set $V_t = \int_0^t (P_r^{\nu})^{\ast} \Psi \mathd r$.
  Lemma~\ref{lem:weak-kolmogorov} and Cauchy--Schwarz give $V_t \in
  \mathcal{H}^1_{\beta}$ for every $\beta \in \mathbb{R}$. Integrating the
  weak adjoint equation yields
  \begin{equation}
    \label{eq:selection-integrated} (P_t^{\nu})^{\ast} \Psi - \Psi = \nu L_0
    V_t - GV_t .
  \end{equation}
  For $0 < s < 1 / 2$ we have $\|GV_t \|_{\mathcal{H}^{- 1 + s}_2} \lesssim_s
  \|V_t \|_{\mathcal{H}^{1 / 2 + s}_3} < \infty$. Consequently
  \[ \nu (1 - L_0) V_t = \nu V_t + \Psi - (P_t^{\nu})^{\ast} \Psi - GV_t \in
     \mathcal{H}^{- 1 + s}_2, \]
  so $V_t \in \mathcal{H}^{1 + s}_2$. Applying $\Gamma (J_{\varepsilon})^2$
  to~\eqref{eq:selection-integrated} and pairing with $F$ gives
  \[ \langle F, \Gamma (J_{\varepsilon})^2 ((P_t^{\nu})^{\ast} \Psi - \Psi)
     \rangle = - \langle \Gamma (J_{\varepsilon})^2 F, GV_t \rangle - \nu
     \mathcal{B}_{\varepsilon} (F, V_t) . \]
  Since $\Gamma (J_{\varepsilon})^2 F \to F$ in $L^2 (\mu)$ with uniformly
  bounded BV seminorm by Lemma~\ref{lem:regularization},
  Lemma~\ref{lem:selection-trace} gives $\langle \Gamma (J_{\varepsilon})^2 F,
  GV_t \rangle \to \langle F, GV_t \rangle$. This proves existence of the
  limit and gives
  \[ \mathfrak{m}_t^{\nu} (F, \Psi) = - \langle P_t^{\nu} F - F, \Psi \rangle
     - \langle F, GV_t \rangle . \]
  If $GF \in L^2 (\mu)$, density of $\mathcal{P}$ in $\mathcal{H}^{1 + s}_2$
  gives $- \langle F, GV_t \rangle = \langle GF, V_t \rangle$, which
  proves~\eqref{eq:selection-comparison}.
\end{proof}

We say that $F \in \mathcal{A}_{\mathrm{BV}}$ has vanishing viscosity defect
if
\begin{equation}
  \label{eq:vanishing-defect} \lim_{\nu \downarrow 0} \mathfrak{m}_t^{\nu} (F,
  \Psi) = 0 \qquad (t > 0, \Psi \in \mathcal{C}) .
\end{equation}
This condition only involves the positive-viscosity semigroups. Set
\[ \mathcal{D}_{\mathfrak{m}} = \{F \in \mathcal{A}_{\mathrm{BV}} : GF \in L^2
   (\mu) \; \text{and} \;
   \eqref{eq:vanishing-defect} \; \text{holds} \} . \]
\begin{theorem}
  \label{thm:defect-core}
  Let $\lambda > 0$ and $\Phi \in L^2 (\mu)$. A weak
  solution of $(\lambda - G) F = \Phi$ equals $R_{\lambda} \Phi$ if and only
  if its viscosity defect vanishes, and for this it suffices that the limit
  in~\eqref{eq:vanishing-defect} is zero for one fixed $t > 0$ and all $\Psi
  \in \mathcal{C}$. For $\Phi \in \mathcal{A}_{\mathrm{BV}}$ the resolvent
  $R_{\lambda} \Phi$ is a weak solution, so a weak solution with vanishing
  defect exists. Moreover,
  \[ \mathcal{D}_{\mathfrak{m}} = D (L) \cap \mathcal{A}_{\mathrm{BV}}, \qquad
     L|_{\mathcal{D}_{\mathfrak{m}}} = G|_{\mathcal{D}_{\mathfrak{m}}}, \qquad
     L = \overline{G|_{\mathcal{D}_{\mathfrak{m}}}} . \]
  The corresponding statements for $L^{\ast}$ hold with $- G$ and
  $\mathfrak{m}_t^{\nu, \ast} (F, \Phi) =\mathfrak{m}_t^{\nu} (J F, J \Phi)$.
\end{theorem}

\begin{proof}
  Recall that $L \int_0^t P_r \mathd r = P_t - I$. For a weak solution,
  substitute $GF = \lambda F - \Phi$ in~\eqref{eq:selection-comparison} and
  use strong convergence to obtain
  \begin{equation}
    \label{eq:defect-resolvent} \lim_{\nu \downarrow 0} \mathfrak{m}_t^{\nu}
    (F, \Psi) = \langle (\lambda - L) \int_0^t P_r \mathd r (F - R_{\lambda}
    \Phi), \Psi \rangle .
  \end{equation}
  Indeed, $(\lambda - L) \int_0^t P_r \mathd r R_{\lambda} \Phi = \int_0^t
  P_r \mathd r \Phi$. By density of $\mathcal{C}$ and injectivity of $\lambda
  - L$, \eqref{eq:vanishing-defect} is equivalent to $\int_0^t P_r \mathd r (F
  - R_{\lambda} \Phi) = 0$ for every $t > 0$. But if $\int_0^t P_r \mathd r W
  = 0$, then $(P_t - I) W = L \int_0^t P_r \mathd r W = 0$. Then
  Lemma~\ref{lem:strict-dissipation} implies that $W$ is constant, and
  therefore $W = \frac{1}{t} \int_0^t P_r \mathd r W = 0$. This proves that $F
  = R_{\lambda} \Phi$ if and only if $\mathfrak{m}_t^{\nu} (F, \Psi)
  \rightarrow 0$. Since the argument applies to each $t > 0$ separately, one
  fixed $t$ suffices.

  For $\Phi \in \mathcal{A}_{\mathrm{BV}}$, existence follows from
  Corollaries~\ref{cor:BV-contraction} and~\ref{cor:selection-extension} and
  the first claim.

  For $F \in \mathcal{D}_{\mathfrak{m}}$, apply the first claim to $\Phi =
  \lambda F - GF$ to obtain $F \in D (L)$ and $LF = GF$. Conversely, let $F
  \in D (L) \cap \mathcal{A}_{\mathrm{BV}}$. By the preceding resolvent
  bounds, $F_n = nR_n F$ satisfies
  \[ [F_n]_{\mathrm{BV}} \leqslant [F]_{\mathrm{BV}}, \qquad GF_n = LF_n =
     nR_n LF. \]
  Since $F_n \to F$ and $LF_n \to LF$ in $L^2 (\mu)$,
  Lemma~\ref{lem:selection-trace} yields
  \[ \langle LF, V \rangle = - \lim_{n \to \infty} \langle F_n, GV \rangle = -
     \langle F, GV \rangle, \qquad V \in \mathcal{P}. \]
  Thus $GF = LF$ and the defect vanishes by the first assertion. The core
  property follows since $R_{\lambda} \mathcal{C} \subseteq
  \mathcal{D}_{\mathfrak{m}}$ is a core by Section~\ref{sec:generator}. Conjugation by $J$
  gives the adjoint statements.
\end{proof}

\subsection{A sufficient one-sided BV condition}\label{sec:one-sided-bv}

We now give a condition on the height derivative of $F$ which implies the
vanishing defect condition \eqref{eq:vanishing-defect}. The proof of the mixed
Dirichlet form estimate in Lemma~\ref{lem:mixed-dirichlet} uses exterior
monotonicity of a majorant of the height derivative. Following the argument
of~\cite[Section~7]{Observables}, we encode this property in a one-sided BV
seminorm. This will give a bound of order $\nu$ on the defect.

\subsubsection{The one-sided BV seminorms}

Recall from Lemma~\ref{lem:malliavin-BV-bound} that for $F \in L^2 (\mu)$ with
$[F]_{\mathrm{BV}} < \infty$ the distribution $- \partial_x D F$ is a random
finite signed measure. By Corollary~\ref{cor:resolvent-first-malliavin}, for
$\Phi \in \mathcal{C}$ and $\nu, t > 0$ we have
\[ [P_t^{\nu} \Phi]_{\mathrm{BV}} \leqslant [\Phi]_{\mathrm{BV}} \leqslant \|
   \partial_x D \Phi \|_{L^1_x L^{\infty}_{\mu}} \]
and moreover
\[ | \partial_x D P_t^{\nu} \Phi | (\mathd y) \leqslant K_{t, \Phi}^{\nu} (B,
   \mathd y) \coloneqq \int_{\mathbb{R}} \| \partial_x D_x \Phi
   \|_{L^{\infty}_{\mu}} \mathbb{E}_{\xi} [\pi_{t, x}^{\nu} (B, \mathd y)]
   \mathd x. \]
An important additional property of $K_{t, \Phi}^{\nu}$ is that raising the
initial height outside an interval decreases the mass assigned to that
interval. Indeed, let $I \subseteq \mathbb{R}$ be a bounded interval and let
$g \in C_c^{\infty} (\mathbb{R})$ be nonnegative and vanishing on a
neighbourhood of $I$. Then by Lemma~\ref{lem:polymer-tilt}
\begin{equation}
  K_{t, \Phi}^{\nu} (B + g, I) \leqslant K_{t, \Phi}^{\nu} (B, I) .
  \label{eq:K-monotone}
\end{equation}
This is the integrated version of the monotonicity property used in the proof
of Lemma~\ref{lem:mixed-dirichlet}. Note that even for linear observables
$\Phi$ the measure $- \partial_x DP_t^{\nu} \Phi$ is in general signed, and
cancellations prevent us from directly showing~\eqref{eq:K-monotone} for its
total variation.

To exploit the monotonicity in~\eqref{eq:K-monotone}, recall the mollifier
$j_{\varepsilon}$ from Lemma~\ref{lem:regularization} and write
\[ I_{\varepsilon, x} \coloneqq [x - \varepsilon, x + \varepsilon], \qquad
   j_{\varepsilon, x} = j_{\varepsilon} (x - \cdot) . \]
For every nonnegative $h \in C_c^{\infty} (\mathbb{R})$ vanishing on a
neighbourhood of $I_{\varepsilon, x}$, we have
\[ | D_{j_{\varepsilon, x}'} P_t^{\nu} \Phi (u + h') | \leqslant
   \int_{\mathbb{R}} j_{\varepsilon, x} (y) K_{t, \Phi}^{\nu} (B + h, \mathd
   y) \leqslant \int_{\mathbb{R}} j_{\varepsilon, x} (y) K_{t, \Phi}^{\nu} (B,
   \mathd y) . \]
Here we used~\eqref{eq:resolvent-first-malliavin-K-bound} in the first step
and~\eqref{eq:K-monotone} in the second step, approximating $j_{\varepsilon,
x}$ by nonnegative step functions supported on $I_{\varepsilon, x}$. Note that
the right hand side is independent of $h$. This motivates the following
definition.

\begin{definition}
  \label{def:selection-order}
  Let $F \in L^{\infty} (\mu)$ with
  $[F]_{\mathrm{BV}} < \infty$. For $\varepsilon > 0$ and $x \in \mathbb{R}$
  set
  \[ A_{\varepsilon}^{\downarrow} F (x, u) \coloneqq
     \operatorname*{ess\,sup}_{\substack{
       h \in C_c^{\infty} (\mathbb{R}), \, h \geqslant 0\\
       \mathrm{supp} h \cap I_{\varepsilon, x} = \emptyset
     }} | D_{j_{\varepsilon, x}'} F (u + h') | \]
  and define the one-sided BV seminorm
  \[ [F]_{\mathrm{BV}, \downarrow} \coloneqq \sup_{0 < \varepsilon < 1}
     \int_{\mathbb{R}} \mathbb{E} [A_{\varepsilon}^{\downarrow} F (x)] \mathd
     x. \]
  Replacing $u + h'$ by $u - h'$ defines $A_{\varepsilon}^{\uparrow} F$ and
  $[F]_{\mathrm{BV}, \uparrow}$.

  We define
  \[ \mathcal{A}_{\downarrow} \coloneqq \{F \in L^{\infty} (\mu) :
     [F]_{\mathrm{BV}} + [F]_{\mathrm{BV}, \downarrow} < \infty\}, \]
  and similarly for $\mathcal{A}_{\uparrow}$.
\end{definition}

The essential supremum is taken with respect to $\mu$. It admits a jointly
measurable version in $(x, u)$. Indeed, for fixed $\varepsilon > 0$ choose a
countable dense subset of the nonnegative functions in $C_c^{\infty}
(\mathbb{R})$ supported outside $I_{\varepsilon, 0}$, with respect to the
metric $(h, k) \mapsto \|h' - k' \|_{L^2 (\mathbb{R})}$. Translating these
functions by $x$ gives a countable dense family of admissible perturbations at
$x$. Since Cameron--Martin translations are continuous in probability, the
supremum over this family realizes the essential supremum.

By construction, $A_{\varepsilon}^{\downarrow} F$ satisfies the exterior
monotonicity property
\begin{equation}
  \label{eq:selection-order} A_{\varepsilon}^{\downarrow} F (x, u + g')
  \leqslant A_{\varepsilon}^{\downarrow} F (x, u)
\end{equation}
almost surely for every fixed nonnegative $g \in C_c^{\infty} (\mathbb{R})$
vanishing on a neighbourhood of $I_{\varepsilon, x}$. Indeed, if $h$ is
admissible in the definition of $A_{\varepsilon}^{\downarrow} F (x)$, then so
is $h + g$, and Cameron--Martin translations preserve essential suprema by
quasi-invariance of $\mu$.

Moreover, since the zero perturbation is admissible,
\[ | (j_{\varepsilon} \ast (- \partial_x DF)) (x) | = |D_{j_{\varepsilon, x}'}
   F| \leqslant A_{\varepsilon}^{\downarrow} F (x) . \]
On the other hand, by Lemma~\ref{lem:malliavin-BV-bound} and the
Cameron--Martin theorem, for every admissible $h$ we have almost surely
\[ |D_{j_{\varepsilon, x}'} F (u + h') | \leqslant \|j_{\varepsilon, x}
   \|_{\infty} \|(- \partial_x DF) (u + h')\|_{\mathcal{M} (\mathbb{R})}
   \leqslant \varepsilon^{- 1} \|j\|_{\infty} [F]_{\mathrm{BV}} . \]
Taking the essential supremum over $h$ gives
\begin{equation}
  \label{eq:BV-down-by-BV} A_{\varepsilon}^{\downarrow} F (x) \leqslant
  \varepsilon^{- 1} \|j\|_{\infty} [F]_{\mathrm{BV}} \qquad \text{almost
  surely} .
\end{equation}
Clearly $\mathcal{A}_{\downarrow}$ and $\mathcal{A}_{\uparrow}$ are vector
spaces and
\[ [JF]_{\mathrm{BV}, \uparrow} = [F]_{\mathrm{BV}, \downarrow}, \qquad
   J\mathcal{A}_{\downarrow} =\mathcal{A}_{\uparrow} . \]
By Lemma~\ref{lem:selection-mollifier} the one-sided BV seminorms are
independent of the choice of the mollifier $j$, and the supremum over
$\varepsilon \in (0, 1)$ in their definition can equivalently be replaced by
the limit as $\varepsilon \downarrow 0$.

\subsubsection{Stability of the one-sided BV condition}

The following stability property allows us to pass to the vanishing viscosity
limit.

\begin{lemma}
  \label{lem:selection-closure}
  Let $(F_n)_n \subseteq
  \mathcal{A}_{\downarrow}$ with
  \[ \sup_n (\|F_n \|_{\infty} + [F_n]_{\mathrm{BV}} + [F_n]_{\mathrm{BV},
     \downarrow}) < \infty \]
  and assume that $F_n \to F$ weakly in $L^2 (\mu)$. Then $F \in
  \mathcal{A}_{\downarrow}$ with
  \[ [F]_{\mathrm{BV}, \downarrow} \leqslant \liminf_{n \to \infty}
     [F_n]_{\mathrm{BV}, \downarrow} . \]
  The corresponding statement holds for $\mathcal{A}_{\uparrow}$.
\end{lemma}

\begin{proof}
  By lower semicontinuity, $\|F\|_{\infty} \leqslant \liminf_n \|F_n
  \|_{\infty}$. For every $g \in C_c^{\infty} (\mathbb{R})$ and $V \in
  \mathcal{C} \cup \mathcal{P}$ we have by \eqref{eq:selection-ibp},
  \[ \mathbb{E} [VD_{g'} F_n] =\mathbb{E} [F_n (u (g') V - D_{g'} V)]
     \longrightarrow \mathbb{E} [F (u (g') V - D_{g'} V)] . \]
  Since by Lemma~\ref{lem:malliavin-BV-bound}
  \[ |\mathbb{E}[VD_{g'} F_n] | \leqslant [F_n]_{\mathrm{BV}} \|g\|_{\infty}
     \|V\|_{L^1 (\mu)}, \]
  we obtain by duality that the weak directional derivative $D_{g'} F$ exists
  with
  \[ \|D_{g'} F\|_{L^{\infty} (\mu)} \leqslant \|g\|_{\infty} \liminf_n
     [F_n]_{\mathrm{BV}} . \]
  Consequently, by Lemma~\ref{lem:malliavin-BV-bound},
  \[ [F]_{\mathrm{BV}} \leqslant \liminf_n [F_n]_{\mathrm{BV}}, \]
  and by density of $\mathcal{C}$ in $L^1 (\mu)$,
  \[ D_{g'} F_n \rightharpoonup^{\ast} D_{g'} F \qquad \text{in } L^{\infty}
     (\mu) . \]
  By the Cameron--Martin formula this convergence is preserved under
  translations by $h' \in L^2 (\mathbb{R})$. Indeed, for $V \in L^1 (\mu)$,
  \[ \mathbb{E} [V (u) D_{g'} F_n (u + h')] =\mathbb{E} \left[ V (u - h') e^{u
     (h') - \frac{1}{2} \|h' \|_{L^2}^2} D_{g'} F_n (u) \right], \]
  where the factor multiplying $D_{g'} F_n$ belongs to $L^1 (\mu)$.

  Now fix $\varepsilon \in (0, 1)$ and $x \in \mathbb{R}$ and let $(h_i)_i$ be
  a countable dense subset of the admissible perturbations in
  Definition~\ref{def:selection-order}, with respect to the metric $d (h, k) =
  \|h' - k' \|_{L^2 (\mathbb{R})}$. Since for bounded random variables $X_1,
  \ldots, X_m$ we have
  \[ \mathbb{E} [\max_{i = 1, \ldots, m} |X_i |] =
     \sup_{\substack{
       V_1, \ldots, V_m \in L^{\infty} (\mu)\\
       \sum_i |V_i | \leqslant 1
     }} \sum_{i = 1}^m \mathbb{E} [V_i X_i], \]
  the weak-star convergence established above gives
  \[ \mathbb{E} [\max_{i = 1, \ldots, m} |D_{j_{\varepsilon, x}'} F (u + h_i')
     |] \leqslant \liminf_{n \to \infty} \mathbb{E} [\max_{i = 1, \ldots, m}
     |D_{j_{\varepsilon, x}'} F_n (u + h_i') |] \leqslant \liminf_{n \to
     \infty} \mathbb{E} [A_{\varepsilon}^{\downarrow} F_n (x)] . \]
  Letting $m \to \infty$ and applying monotone convergence, we obtain
  \[ \mathbb{E} [A_{\varepsilon}^{\downarrow} F (x)] \leqslant \liminf_{n \to
     \infty} \mathbb{E} [A_{\varepsilon}^{\downarrow} F_n (x)] . \]
  Integrating in $x$, applying Fatou's lemma and taking the supremum over
  $\varepsilon \in (0, 1)$ concludes the proof.
\end{proof}

\begin{corollary}
  \label{cor:selection-stability}
  For every $t \geqslant 0$, $\lambda > 0$ and
  $\nu \geqslant 0$, with the convention $P_t^0 = P_t$ and $R_{\lambda}^0 =
  R_{\lambda}$, we have
  \[ P_t^{\nu} \mathcal{C} \subseteq \mathcal{A}_{\downarrow}, \qquad
     R_{\lambda}^{\nu} \mathcal{C} \subseteq \mathcal{A}_{\downarrow}, \]
  with
  \[ [P_t^{\nu} \Phi]_{\mathrm{BV}, \downarrow} \leqslant \| \partial_x D \Phi
     \|_{L^1_x L^{\infty}_{\mu}}, \qquad [R_{\lambda}^{\nu}
     \Phi]_{\mathrm{BV}, \downarrow} \leqslant \lambda^{- 1} \| \partial_x D
     \Phi \|_{L^1_x L^{\infty}_{\mu}}, \qquad \Phi \in \mathcal{C}. \]
  The corresponding statements for the adjoint semigroups and resolvents hold
  with $\mathcal{A}_{\uparrow}$ and $[\cdot]_{\mathrm{BV}, \uparrow}$.
\end{corollary}

\begin{proof}
  For $t, \nu > 0$ we have seen before Definition~\ref{def:selection-order}
  that
  \[ A_{\varepsilon}^{\downarrow} (P_t^{\nu} \Phi) (x) \leqslant
     (j_{\varepsilon} \ast K_{t, \Phi}^{\nu} (B)) (x) . \]
  Consequently, by Fubini's theorem,
  \[ \int_{\mathbb{R}} \mathbb{E} [A_{\varepsilon}^{\downarrow} (P_t^{\nu}
     \Phi) (x)] \mathd x \leqslant \mathbb{E} [K_{t, \Phi}^{\nu} (B,
     \mathbb{R})] = \| \partial_x D \Phi \|_{L^1_x L^{\infty}_{\mu}} . \]
  The same argument applies for $t = 0$ with $K_{0, \Phi}^{\nu} (B, \mathd x)
  = \| \partial_x D_x \Phi \|_{L^{\infty}_{\mu}} \mathd x$.

  Since $\|P_t^{\nu} \Phi \|_{\infty} \leqslant \| \Phi \|_{\infty}$ and
  $[P_t^{\nu} \Phi]_{\mathrm{BV}} \leqslant [\Phi]_{\mathrm{BV}}$,
  Proposition~\ref{prop:semigroup-convergence} and
  Lemma~\ref{lem:selection-closure} give the claim for $\nu = 0$.

  For the resolvent with $\nu \geqslant 0$, strong continuity gives
  \[ R_{\lambda}^{\nu} \Phi = \lim_{n \to \infty} \sum_{k = 0}^{n^2 - 1}
     \left( \int_{k / n}^{(k + 1) / n} e^{- \lambda r} \mathd r \right) P_{k /
     n}^{\nu} \Phi \qquad \text{in } L^2 (\mu) . \]
  The coefficients are nonnegative and sum to at most $\lambda^{- 1}$. By
  subadditivity of the seminorms, the Riemann sums are therefore bounded in
  $L^{\infty} (\mu)$, $[\cdot]_{\mathrm{BV}}$ and $[\cdot]_{\mathrm{BV},
  \downarrow}$ by
  \[ \lambda^{- 1} \| \Phi \|_{\infty}, \qquad \lambda^{- 1}
     [\Phi]_{\mathrm{BV}}, \qquad \lambda^{- 1} \| \partial_x D \Phi
     \|_{L^1_x L^{\infty}_{\mu}}, \]
  respectively. Another application of Lemma~\ref{lem:selection-closure} gives
  the claim for the resolvent. The adjoint statements follow by conjugation
  with $J$.
\end{proof}

\subsubsection{Estimating the viscosity defect}

We now estimate the defect. Here we use the one-sided BV condition to dominate
the regularized height derivative by a function with the exterior monotonicity
needed for Harris's inequality. Following~\cite[Lemma~7.3]{Observables}, we
condition on the white noise in a small neighbourhood of the point where the
derivatives are paired. The properties of the regularization $\Gamma
(J_{\varepsilon})$ are collected in Lemma~\ref{lem:regularization}.

\begin{lemma}
  \label{lem:selection-mixed}
  Let $F \in \mathcal{A}_{\downarrow}$ and $\Psi
  \in \mathcal{C}$. Then for every $\nu > 0$ we have
  \[ \limsup_{\varepsilon \downarrow 0} \sup_{r \geqslant 0} | \langle F, (-
     L_0) \Gamma (J_{\varepsilon})^2 (P_r^{\nu})^{\ast} \Psi \rangle |
     \leqslant [F]_{\mathrm{BV}, \downarrow} \| \partial_x D \Psi
     \|_{L^{\infty}_x L^{\infty}_{\mu}} . \]
\end{lemma}

\begin{proof}
  By Corollary~\ref{cor:resolvent-first-malliavin}, letting $K_{0, \Psi}^{\nu}
  (- B, \mathd x) = \| \partial_x D_x \Psi \|_{L^{\infty}_{\mu}} \mathd x$,
  \begin{gather*}
    | - \partial_x D (P_r^{\nu})^{\ast} \Psi | \leqslant K_{r, \Psi}^{\nu} (-
    B), \qquad K_{r, \Psi}^{\nu} (- B, \mathbb{R}) = \| \partial_x D \Psi
    \|_{L^1_x L^{\infty}_{\mu}},\\
    \mathbb{E} [K_{r, \Psi}^{\nu} (- B, \mathd y)] \leqslant \| \partial_x D
    \Psi \|_{L^{\infty}_x L^{\infty}_{\mu}} \mathd y.
  \end{gather*}

  For fixed $\varepsilon \in (0, 1)$, $r \geqslant 0$ and $x \in \mathbb{R}$
  write
  \[ X (x) \coloneqq \Gamma (J_{\varepsilon}) (A_{\varepsilon}^{\downarrow} F
     (x, \cdot)), \qquad Y (x) \coloneqq \Gamma (J_{\varepsilon})
     ((j_{\varepsilon} \ast K_{r, \Psi}^{\nu} (- B)) (x)) . \]
  By \eqref{eq:selection-regularization}, positivity of $\Gamma
  (J_{\varepsilon})$ and the definition of $A_{\varepsilon}^{\downarrow} F$,
  we have
  \begin{align*}
    | \langle F, (- L_0) \Gamma (J_{\varepsilon})^2 (P_r^{\nu})^{\ast} \Psi
    \rangle | & = | \langle (- L_0)^{1 / 2} \Gamma (J_{\varepsilon}) F, (-
    L_0)^{1 / 2} \Gamma (J_{\varepsilon}) (P_r^{\nu})^{\ast} \Psi \rangle |\\
    & \leqslant \int_{\mathbb{R}} \mathbb{E} [X (x) Y (x)] \mathd x.
  \end{align*}

  Fix $x \in \mathbb{R}$ and let $I_{2 \varepsilon, x} = [x - 2 \varepsilon, x
  + 2 \varepsilon]$. Let $g \in C_c^{\infty} (\mathbb{R})$ be nonnegative and
  vanish on a neighbourhood of $I_{2 \varepsilon, x}$. Then $J_{\varepsilon}
  g$ is nonnegative and vanishes on a neighbourhood of $I_{\varepsilon, x}$.
  Consequently, by \eqref{eq:selection-order}, Lemma~\ref{lem:polymer-tilt}
  and \eqref{eq:T-eps-shift},
  \begin{align*}
    X (x, u + g') & \leqslant X (x, u),\\
    Y (x, u + g') & \geqslant Y (x, u) .
  \end{align*}

  Moreover, let $f \in L^2 (\mathbb{R})$ be supported in $I_{2 \varepsilon,
  x}$ and let $g$ be a primitive of $f$. Then
  \[ \mathrm{osc} (J_{\varepsilon} g) \leqslant \mathrm{osc} (g) \leqslant
     \int_{I_{2 \varepsilon, x}} |f (y) | \mathd y \leqslant 2
     \sqrt{\varepsilon} \|f\|_{L^2} . \]
  Since by Lemma~\ref{lem:polymer-tilt}, for any bounded continuous height
  perturbation $h$,
  \[ K_{r, \Psi}^{\nu} (- B - h, \mathd y) \leqslant e^{\mathrm{osc} (h) /
     \nu} K_{r, \Psi}^{\nu} (- B, \mathd y), \]
  we obtain by \eqref{eq:T-eps-shift}
  \[ Y (x, u + f) \leqslant e^{2 \sqrt{\varepsilon} \|f\|_{L^2} / \nu} Y (x,
     u) . \]
  Thus, for sufficiently small $\varepsilon > 0$ depending on $\nu$, the
  quantitative Harris inequality in Lemma~\ref{lem:quantitative-Harris} gives
  \[ \mathbb{E} [X (x) Y (x)] \leqslant \mathbb{E} [Y (x)] \left(
     \mathbb{E}[X (x)] + C_{\nu, \Psi} \sqrt{\varepsilon} \|X (x)\|_{L^{4 /
     3} (\mu)} \right) . \]
  By invariance of $\mu$ under $\Gamma (J_{\varepsilon})$ and the bounds on
  $K_{r, \Psi}^{\nu} (- B)$, we have
  \begin{align*}
    \|Y\|_{L^{\infty}_x L^1_{\mu}} & \leqslant \| \partial_x D \Psi
    \|_{L^{\infty}_x L^{\infty}_{\mu}},\\
    \|Y\|_{L^1_x L^1_{\mu}} & = \| \partial_x D \Psi \|_{L^1_x
    L^{\infty}_{\mu}},
  \end{align*}
  and therefore by interpolation
  \[ \|Y\|_{L^4_x L^1_{\mu}} \lesssim_{\Psi} 1. \]
  On the other hand, by invariance of $\mu$ under $\Gamma (J_{\varepsilon})$,
  \[ \|X\|_{L^1_x L^1_{\mu}} = \int_{\mathbb{R}} \mathbb{E}
     [A_{\varepsilon}^{\downarrow} F (x)] \mathd x \leqslant [F]_{\mathrm{BV},
     \downarrow}, \]
  while by contractivity of $\Gamma (J_{\varepsilon})$ on $L^{\infty} (\mu)$
  and by~\eqref{eq:BV-down-by-BV}
  \[ \|X\|_{L^{\infty}_x L^{\infty}_{\mu}} \leqslant \|
     A_{\varepsilon}^{\downarrow} F (x, \cdot) \|_{L^{\infty}_x
     L^{\infty}_{\mu}} \leqslant \varepsilon^{- 1} \|j\|_{\infty}
     [F]_{\mathrm{BV}} . \]
  Consequently, by interpolation,
  \[ \|X\|_{L^{4 / 3}_x L^{4 / 3}_{\mu}} \leqslant \|X\|_{L^1_x L^1_{\mu}}^{3
     / 4} \|X\|_{L^{\infty}_x L^{\infty}_{\mu}}^{1 / 4} \lesssim
     \varepsilon^{- 1 / 4} [F]_{\mathrm{BV}, \downarrow}^{3 / 4}
     [F]_{\mathrm{BV}}^{1 / 4} . \]
  Combining these estimates and applying H{\"o}lder's inequality, we obtain
  \begin{align*}
    | \langle F, (- L_0) \Gamma (J_{\varepsilon})^2 (P_r^{\nu})^{\ast} \Psi
    \rangle | & \leqslant \| Y \|_{L^{\infty}_x L^1_{\mu}} \| X \|_{L^1_x
    L^1_{\mu}} + C_{\nu, \Psi} \sqrt{\varepsilon} \| Y \|_{L^4_x L^1_{\mu}} \|
    X \|_{L^{4 / 3}_x L^{4 / 3}_{\mu}}\\
    & \leqslant \| \partial_x D \Psi \|_{L^{\infty}_x L^{\infty}_{\mu}}
    [F]_{\mathrm{BV}, \downarrow} + C_{\nu, \Psi} \varepsilon^{1 / 4}
    [F]_{\mathrm{BV}, \downarrow}^{3 / 4} [F]_{\mathrm{BV}}^{1 / 4},
  \end{align*}
  uniformly in $r \geqslant 0$. Letting $\varepsilon \downarrow 0$ concludes
  the proof.
\end{proof}

For $F \in \mathcal{A}_{\downarrow}$ we have
\[ |\mathfrak{m}_t^{\nu} (F, \Psi) | \leqslant \nu t \limsup_{\varepsilon
   \downarrow 0} \sup_{0 \leqslant r \leqslant t} |\mathcal{B}_{\varepsilon}
   (F, (P_r^{\nu})^{\ast} \Psi) | . \]
Consequently Lemma~\ref{lem:selection-mixed} gives
\begin{equation}
  \label{eq:one-sided-defect} |\mathfrak{m}_t^{\nu} (F, \Psi) | \leqslant \nu
  t [F]_{\mathrm{BV}, \downarrow} \| \partial_x D \Psi \|_{L_x^{\infty}
  L_{\mu}^{\infty}} .
\end{equation}
\begin{corollary}
  \label{thm:selection-core}
  Let $\mathcal{D}_{\downarrow} = \{F \in
  \mathcal{A}_{\downarrow} : GF \in L^2 (\mu)\}$. Then for every $\lambda >
  0$,
  \[ R_{\lambda} \mathcal{C} \subseteq \mathcal{D}_{\downarrow} \subseteq
     \mathcal{D}_{\mathfrak{m}}, \qquad L =
     \overline{G|_{\mathcal{D}_{\downarrow}}} . \]
  For $\Phi \in \mathcal{C}$, the unique weak solution of $(\lambda - G) F =
  \Phi$ in $\mathcal{A}_{\downarrow}$ is $R_{\lambda} \Phi$. The adjoint
  statements hold with $- G$ and $\mathcal{A}_{\uparrow}$.
\end{corollary}

\begin{proof}
  The first inclusion follows from Corollary~\ref{cor:selection-stability} and
  the weak resolvent equation. The second follows
  from~\eqref{eq:one-sided-defect}. Theorem~\ref{thm:defect-core} now gives
  uniqueness and identifies the action of $L$ on $\mathcal{D}_{\downarrow}$.
  Since this space contains the core $R_{\lambda} \mathcal{C}$, the closure is
  $L$. Conjugate by $J$ for the adjoint.
\end{proof}

\begin{remark}[Submodularity of the height evolution]
  The one-sided BV condition has a natural interpretation in terms of
  submodularity of the height evolution, see also Section~12.4
  of~\cite{KPZKinetic} for a formulation in terms of conditional
  expectations. Let $h_t$ be a random height evolution which is order
  preserving, commutes with the addition of constants and is submodular, i.e.
  \[ h_t (f \vee g) + h_t (f \wedge g) \leqslant h_t (f) + h_t (g), \]
  where all initial conditions are evolved with the same randomness. For an
  initial height $h$, nonnegative $f, g \in C_c^{\infty} (\mathbb{R})$ with
  disjoint supports and $\delta > 0$, applying this inequality with $\tilde{f}
  = h + f$ and $\tilde{g} = h + \delta g$ gives
  \begin{equation}
    0 \leqslant h_t (h + f + \delta g) - h_t (h + f) \leqslant h_t (h + \delta
    g) - h_t (h) . \label{eq:submodular}
  \end{equation}
  Suppose that, for every $t > 0$ and $x \in \mathbb{R}$, the derivative of
  the height evolution with respect to the initial condition admits the
  representation
  \[ \partial_{\delta} h_t (h + \delta g) (x) |_{\delta = 0} =
     \int_{\mathbb{R}} g (y) \pi_{t, x} (h, \mathd y), \qquad g \in
     C_c^{\infty} (\mathbb{R}), \]
  for a random positive measure $\pi_{t, x} (h, \mathd y)$. Since $h_t$ is
  order preserving and commutes with the addition of constants, we obtain the
  contraction property
  \begin{equation}
    \label{eq:contraction} \|h_t (h + g) - h_t (h)\|_{\infty} \leqslant
    \|g\|_{\infty},
  \end{equation}
  and therefore $\pi_{t, x} (h, \mathbb{R}) \leqslant 1$. By
  \eqref{eq:submodular}, for every bounded interval $I$ and every nonnegative
  $f \in C_c^{\infty} (\mathbb{R})$ vanishing on a neighbourhood of $I$,
  \begin{equation}
    \label{eq:submodularity-2} \pi_{t, x} (h + f, I) \leqslant \pi_{t, x} (h,
    I) .
  \end{equation}
  Now write
  \[ P_t \Phi (u) =\mathbb{E} [\Phi (\partial_x h_t (B))], \qquad \partial_x B
     = u, \]
  where the expectation is taken over the randomness of the height evolution.
  For $\Phi \in \mathcal{C}$, differentiating under the expectation gives
  \[ D_{g'} P_t \Phi (u) = -\mathbb{E} \left[ \int_{\mathbb{R}} \partial_x D_x
     \Phi (\partial_x h_t (B)) \int_{\mathbb{R}} g (y) \pi_{t, x} (B, \mathd
     y) \mathd x \right] . \]
  Here we use the contraction property~\eqref{eq:contraction} of the height
  evolution to justify dominated convergence. In particular, since $\pi_{t, x}
  (B, \mathbb{R}) \leqslant 1$, Lemma~\ref{lem:malliavin-BV-bound} gives
  \[ [P_t \Phi]_{\mathrm{BV}} \leqslant \| \partial_x D \Phi \|_{L^1_x
     L^{\infty}_{\mu}} . \]
  Moreover, for every nonnegative $f \in C_c^{\infty} (\mathbb{R})$ vanishing
  on a neighbourhood of $I_{\varepsilon, y}$, by~\eqref{eq:submodularity-2},
  \begin{align*}
    |D_{j_{\varepsilon, y}'} P_t \Phi (u + f') | & \leqslant \int_{\mathbb{R}}
    \| \partial_x D_x \Phi \|_{L^{\infty}_{\mu}} \mathbb{E} [\pi_{t, x} (B +
    f, j_{\varepsilon, y})] \mathd x\\
    & \leqslant \int_{\mathbb{R}} \| \partial_x D_x \Phi
    \|_{L^{\infty}_{\mu}} \mathbb{E} [\pi_{t, x} (B, j_{\varepsilon, y})]
    \mathd x.
  \end{align*}

  Taking the essential supremum over $f$, integrating in $y$ and using again
  that $\pi_{t, x} (B, \mathbb{R}) \leqslant 1$, we obtain $[P_t
  \Phi]_{\mathrm{BV}, \downarrow} \leqslant \| \partial_x D \Phi \|_{L^1_x
  L^{\infty}_{\mu}}$. In particular, $P_t \mathcal{C} \subseteq
  \mathcal{A}_{\downarrow}$.
\end{remark}

\section{A weak Burgers formulation of the KPZ fixed point}\label{sec:weak-burgers}

\subsection{The weak equation and uniqueness in law}

We formulate the inviscid Burgers equation $\partial_t u = \partial_x u^2$ by
testing against functions of the past. This gives a version of the observable
equation of~\cite[Section~7]{Observables} for processes whose Markov
property is not assumed. We then identify the law of the stationary KPZ slope
among weak solutions by a condition on the viscosity defect.

\begin{definition}
  \label{def:burgers-weak}
  Let $u$ be a continuous distribution-valued process
  with $\mathrm{law} (u_t) = \mu$ for all $t \geqslant 0$. Let $s \geqslant 0$
  and
  \[ \Psi = \prod_{i = 1}^m \Psi^{(i)} (u_{s_i}), \qquad 0 \leqslant s_1
     \leqslant \cdots \leqslant s_m \leqslant s, \qquad \Psi^{(i)} \in
     \mathcal{C}. \]
  We call $u$ a weak solution of the inviscid Burgers equation if for every
  such $s, \Psi$, every $t \geqslant s$ and every $V \in \mathcal{P}$ the
  limit on the right exists and we have
  \begin{equation}
    \mathbb{E} [\Psi (V (u_t) - V (u_s))] = - \lim_{\varepsilon \downarrow 0}
    \mathbb{E} \left[ \Psi \int_s^t \int_{\mathbb{R}} \partial_x D_x V (u_r)
    (j_{\varepsilon} \ast u_r) (x)^2 \mathd x \mathd r \right] .
    \label{eq:burgers-weak}
  \end{equation}
\end{definition}

Formally, \eqref{eq:burgers-weak} is simply the chain rule
\[ \partial_t V (u_t) = \int_{\mathbb{R}} D_x V (u_t) \partial_x u_t^2 \mathd
   x = - \int_{\mathbb{R}} \partial_x D_x V (u_t) u_t^2 \mathd x, \]
integrated in time and tested against functions of the past. In particular,
taking $V (v) = v (f)$ with $f \in C_c^{\infty} (\mathbb{R})$, we recover
\begin{equation}
  \label{eq:burgers-linear} \mathbb{E} [\Psi (u_t (f) - u_s (f))] = -
  \lim_{\varepsilon \downarrow 0} \mathbb{E} \left[ \Psi \int_s^t
  \int_{\mathbb{R}} f' (x) (j_{\varepsilon} \ast u_r) (x)^2 \mathd x \mathd r
  \right] .
\end{equation}
Here we take the limit only after taking the expectation. Later we will
discuss in which sense we can take the limit on the process level.

\begin{remark}
  For $\Psi$ as in Definition~\ref{def:burgers-weak} and $r, t \geqslant s$,
  write
  \begin{equation}
    \label{eq:burgers-U} \Psi_r (v) =\mathbb{E} [\Psi \mid u_r = v], \qquad
    \Psi_{[s, t]} = \int_s^t \Psi_r \mathd r.
  \end{equation}
  The map $r \mapsto \Psi_r$ is weakly continuous in $L^2 (\mu)$. Indeed
  $\langle \Psi_r, \Phi \rangle =\mathbb{E} [\Psi \Phi (u_r)]$ is continuous
  for $\Phi \in \mathcal{C}$, and $\| \Psi_r \|_{\infty} \leqslant \| \Psi
  \|_{\infty}$. In particular $\| \Psi_{[s, t]} \|_{\infty} \leqslant (t - s)
  \| \Psi \|_{\infty}$.

  If $[\Psi_{[s, t]}]_{\mathrm{BV}} < \infty$, the limit
  in~\eqref{eq:burgers-weak} exists by Lemma~\ref{lem:selection-trace}. Indeed
  the Wick correction integrates to zero since $\int_{\mathbb{R}} \partial_x
  D_x V \mathd x = 0$. Conditioning on $u_r$ gives
  \[ \mathbb{E} \left[ \Psi \int_s^t G_{\varepsilon} V (u_r) \mathd r \right]
     = \int_s^t \langle \Psi_r, G_{\varepsilon} V \rangle \mathd r = \langle
     \Psi_{[s, t]}, G_{\varepsilon} V \rangle \longrightarrow \langle
     \Psi_{[s, t]}, GV \rangle . \]
  Thus under this ordinary BV bound the weak equation is equivalent to
  \begin{equation}
    \label{eq:weak-Burgers-with-U} \langle \Psi_t - \Psi_s, V \rangle =
    \langle \Psi_{[s, t]}, GV \rangle, \qquad V \in \mathcal{P}.
  \end{equation}
  In particular, for a weak solution with this bound, $- G \Psi_{[s, t]} =
  \Psi_t - \Psi_s \in L^2 (\mu)$.
\end{remark}

Since the past is conditioned on a later slope, we need the adjoint version of
Proposition~\ref{prop:selection-comparison}. For $F \in L^2 (\mu)$ of finite
BV seminorm put
\[ \mathfrak{m}_h^{\nu, \ast} (F, \Phi) =\mathfrak{m}_h^{\nu} (JF, J \Phi) =
   \nu \lim_{\varepsilon \downarrow 0} \mathcal{B}_{\varepsilon} \left( F,
   \int_0^h P_r^{\nu} \Phi \mathd r \right) . \]
Here we used $JP_r^{\nu} J = (P_r^{\nu})^{\ast}$ and the commutation of $J$
with $\Gamma (J_{\varepsilon})$ and $L_0$, see Lemma~\ref{lem:regularization}.
For a weak solution with $[\Psi_{[s, t]}]_{\mathrm{BV}} < \infty$,
conjugating~\eqref{eq:selection-comparison} by $J$ and using $JGJ = - G$ gives
\[ \mathfrak{m}_h^{\nu, \ast} (\Psi_{[s, t]}, \Phi) = \int_0^h \langle \Psi_t
   - \Psi_s, P_r^{\nu} \Phi \rangle \mathd r - \langle \Psi_{[s, t]},
   (P_h^{\nu} - I) \Phi \rangle . \]
The duration $h$ of the viscous test is independent of the time $t$
in~\eqref{eq:burgers-U}.

\begin{theorem}
  \label{thm:burgers-weak}
  Let $u$ be a weak solution in the sense of
  Definition~\ref{def:burgers-weak} and assume $[\Psi_{[s, t]}]_{\mathrm{BV}}
  < \infty$ for every $s, \Psi, t$ as above. Then $u$ has the law of the
  stationary slope $\mathfrak{u}$ of the KPZ fixed point if and only if
  \begin{equation}
    \label{eq:burgers-defect} \lim_{\nu \downarrow 0} \mathfrak{m}_h^{\nu,
    \ast} (\Psi_{[s, t]}, \Phi) = 0 \qquad \text{for all } s, \Psi, t, \quad h
    > 0, \Phi \in \mathcal{C}.
  \end{equation}
  It suffices to test one fixed $h > 0$. Under this condition $u$ is Markov
  with semigroup $(P_t)_{t \geqslant 0}$.
\end{theorem}

\begin{proof}
  By~\eqref{eq:weak-Burgers-with-U} and the adjoint version of
  Theorem~\ref{thm:defect-core}, condition~\eqref{eq:burgers-defect} is
  equivalent to
  \[ \Psi_{[s, t]} \in D (L^{\ast}), \qquad L^{\ast} \Psi_{[s, t]} = - G
     \Psi_{[s, t]} = \Psi_t - \Psi_s \]
  for every $s, \Psi, t$. If $u$ has the law of $\mathfrak{u}$, the Markov
  property and invariance of $\mu$ give $\Psi_r = P_{r - s}^{\ast} \Psi_s$.
  The assertion follows from the integrated semigroup equation for $\Psi_{[s,
  t]} = \int_s^t P_{r - s}^{\ast} \Psi_s \mathd r$.

  Conversely, assume~\eqref{eq:burgers-defect}. Now fix $t > s$ and $\Phi \in
  D (L)$. Since $r \mapsto \Psi_r$ is weakly continuous, $\Psi_{[s, \cdot]}$
  is weakly continuously differentiable with $\partial_r \Psi_{[s, r]} =
  \Psi_r$. Moreover, $P_{t - r} \Phi \in D (L)$ is continuously differentiable
  in $L^2 (\mu)$. Consequently,
  \begin{align*}
    \partial_r \langle \Psi_{[s, r]}, P_{t - r} \Phi \rangle & = \langle
    \Psi_r, P_{t - r} \Phi \rangle - \langle \Psi_{[s, r]}, L P_{t - r} \Phi
    \rangle\\
    & = \langle L^{\ast} \Psi_{[s, r]} + \Psi_s, P_{t - r} \Phi \rangle -
    \langle \Psi_{[s, r]}, LP_{t - r} \Phi \rangle\\
    & = \langle \Psi_s, P_{t - r} \Phi \rangle .
  \end{align*}

  Integrating from $s$ to $t$ and using $\Psi_{[s, s]} = 0$, we obtain
  \[ \langle \Psi_{[s, t]}, \Phi \rangle = \int_s^t \langle \Psi_s, P_{t - r}
     \Phi \rangle \mathd r = \left\langle \int_s^t P_{r - s}^{\ast} \Psi_s
     \mathd r, \Phi \right\rangle . \]
  By density of $D (L)$ in $L^2 (\mu)$ this yields
  \[ \Psi_{[s, t]} = \int_s^t P_{r - s}^{\ast} \Psi_s \mathd r, \]
  and therefore $\Psi_t = P_{t - s}^{\ast} \Psi_s$ for all $t \geqslant s$ by
  weak continuity of $r \mapsto \Psi_r$. Consequently, for every $\Phi \in L^2
  (\mu)$,
  \[ \mathbb{E} [\Psi \Phi (u_t)] = \langle \Psi_t, \Phi \rangle = \langle
     \Psi_s, P_{t - s} \Phi \rangle =\mathbb{E} [\Psi (P_{t - s} \Phi) (u_s)]
     . \]
  A monotone class argument then gives $\mathbb{E} [\Phi (u_t) \mid
  \mathcal{F}_s] = (P_{t - s} \Phi) (u_s)$. Thus, $u$ is Markov with
  transition semigroup $(P_t)_{t \geqslant 0}$ and initial distribution $\mu$,
  which determines its law uniquely.
\end{proof}

We say that $u$ satisfies the one-sided BV condition if
\begin{equation}
  \label{eq:weak-burgers-one-sided} \Psi_{[s, t]} \in \mathcal{A}_{\uparrow}
  \qquad \text{for every } s, \Psi, t \; \text{as in
  Definition~\ref{def:burgers-weak}.}
\end{equation}
\begin{corollary}
  \label{cor:burgers-one-sided}
  The stationary slope $\mathfrak{u}$ is a weak
  solution satisfying the one-sided BV condition. Every weak solution
  satisfying this condition has the law of $\mathfrak{u}$.
\end{corollary}

\begin{proof}
  By~\eqref{eq:one-sided-defect} applied to $J \Psi_{[s, t]}$ and $J \Phi$,
  \[ |\mathfrak{m}_h^{\nu, \ast} (\Psi_{[s, t]}, \Phi) | \leqslant \nu h
     [\Psi_{[s, t]}]_{\mathrm{BV}, \uparrow} \| \partial_x D \Phi
     \|_{L_x^{\infty} L_{\mu}^{\infty}} . \]
  Thus~\eqref{eq:burgers-defect} holds. Uniqueness follows from
  Theorem~\ref{thm:burgers-weak}. It remains to verify the weak equation
  and~\eqref{eq:weak-burgers-one-sided} for $\mathfrak{u}$.

  For $\nu > 0$ let $u^{\nu}$ be the stationary energy solution to the
  stochastic Burgers equation and define $\Psi^{\nu}, \Psi_r^{\nu}$ and
  $\Psi_{[s, t]}^{\nu}$ as above with $u^{\nu}$ in place of $\mathfrak{u}$.

  By stationarity and the Markov property under time-reversal,
  \[ \Psi_r^{\nu} = (P_{r - s_m}^{\nu})^{\ast} (\Psi^{(m)} (P_{s_m - s_{m -
     1}}^{\nu})^{\ast} (\Psi^{(m - 1)} \cdots (P_{s_2 - s_1}^{\nu})^{\ast}
     \Psi^{(1)})), \]
  and similarly for $\Psi_r$. Consequently, by the strong convergence of the
  adjoint semigroups and dominated convergence,
  \[ \Psi_r^{\nu} \to \Psi_r, \qquad \Psi_{[s, t]}^{\nu} \to \Psi_{[s, t]}
     \qquad \text{in } L^2 (\mu) . \]
  We next verify the one-sided BV condition. Since $(P_r^{\nu})^{\ast} = J
  P_r^{\nu} J$, $J^2 = \mathrm{id}$ and $J (FH) = (JF) (JH)$, writing $t_i = r
  - s_i$ we obtain
  \begin{align*}
    \Psi_r^{\nu} (v) & = P_{t_m}^{\nu} ((J \Psi^{(m)}) P_{t_{m - 1} -
    t_m}^{\nu} ((J \Psi^{(m - 1)}) \cdots P_{t_1 - t_2}^{\nu} (J
    \Psi^{(1)}))) (- v)\\
    & =\mathbb{E}_{\xi} \left[ \prod_{i = 1}^m \Psi^{(i)} (- u_{t_i}^{\nu} (-
    v)) \right],
  \end{align*}
  where in the second step we used the Markov property of the forward process
  $u^{\nu} (- v)$ started in $- v$. Therefore, by Leibniz's rule and the same
  argument as in the proof of Corollary~\ref{cor:resolvent-first-malliavin},
  \[ | - \partial_x D \Psi_r^{\nu} | \leqslant \sum_{i = 1}^m \left( \prod_{j
     \neq i} \| \Psi^{(j)} \|_{\infty} \right) K_{t_i, \Psi^{(i)}}^{\nu} (- B)
     \coloneqq K_r^{\nu}, \]
  where $\partial_x B = v$ and we set $K_{0, F}^{\nu} (- B, \mathd x) = \|
  \partial_x D_x F \|_{L^{\infty}_{\mu}} \mathd x$. In particular, by
  Lemma~\ref{lem:malliavin-BV-bound},
  \[ [\Psi_r^{\nu}]_{\mathrm{BV}}, K_r^{\nu} (\mathbb{R}) \leqslant \sum_{i =
     1}^m \left( \prod_{j \neq i} \| \Psi^{(j)} \|_{\infty} \right) \|
     \partial_x D \Psi^{(i)} \|_{L^1_x L^{\infty}_{\mu}} \coloneqq M_{\Psi} . \]
  Moreover, for every nonnegative $h \in C_c^{\infty} (\mathbb{R})$ vanishing
  on a neighbourhood of $I_{\varepsilon, x}$, by~\eqref{eq:K-monotone},
  \[ |D_{j_{\varepsilon, x}'} \Psi_r^{\nu} (v - h') | \leqslant
     \int_{\mathbb{R}} j_{\varepsilon, x} (y) K_r^{\nu} (v - h', \mathd y)
     \leqslant \int_{\mathbb{R}} j_{\varepsilon, x} (y) K_r^{\nu} (v, \mathd
     y) . \]
  Consequently,
  \[ A_{\varepsilon}^{\uparrow} \Psi_r^{\nu} (x) \leqslant (j_{\varepsilon}
     \ast K_r^{\nu}) (x), \qquad [\Psi_r^{\nu}]_{\mathrm{BV}, \uparrow}
     \leqslant M_{\Psi} . \]
  Approximating the integral defining $\Psi_{[s, t]}^{\nu}$ by Riemann sums
  and applying Lemma~\ref{lem:selection-closure}, as in the proof of
  Corollary~\ref{cor:selection-stability}, we obtain
  \[ \Psi_{[s, t]}^{\nu} \in \mathcal{A}_{\uparrow}, \qquad [\Psi_{[s,
     t]}^{\nu}]_{\mathrm{BV}}, \quad [\Psi_{[s, t]}^{\nu}]_{\mathrm{BV},
     \uparrow} \leqslant (t - s) M_{\Psi} . \]
  Another application of Lemma~\ref{lem:selection-closure} gives $\Psi_{[s,
  t]} \in \mathcal{A}_{\uparrow}$.

  Finally, since $\Psi_r^{\nu} = (P_{r - s}^{\nu})^{\ast} \Psi_s^{\nu}$, by
  Lemma~\ref{lem:weak-kolmogorov} with $\alpha = 0$, for every $V \in
  \mathcal{P}$ we have
  \[ \langle \Psi_t^{\nu} - \Psi_s^{\nu}, V \rangle = \nu \langle \Psi_{[s,
     t]}^{\nu}, L_0 V \rangle + \langle \Psi_{[s, t]}^{\nu}, GV \rangle . \]
  Since $\| \Psi_{[s, t]}^{\nu} \|_2 \leqslant (t - s) \prod_{i = 1}^m \|
  \Psi^{(i)} \|_{\infty}$, the first term on the right hand side vanishes as
  $\nu \to 0$. By Lemma~\ref{lem:selection-trace} and the uniform bound on
  $[\Psi_{[s, t]}^{\nu}]_{\mathrm{BV}}$, the second term converges to $\langle
  \Psi_{[s, t]}, GV \rangle$. This proves \eqref{eq:weak-Burgers-with-U} and
  concludes the proof.
\end{proof}

\subsection{An energy estimate for the quadratic current}

We now strengthen \eqref{eq:burgers-linear} to an identity in $L^2
(\mathbb{P})$. The quadratic current of the stationary KPZ fixed point was
constructed in \cite[Theorem~1.1]{KPZCurrent}, where for fixed mollifier
profiles convergence is obtained in $p$-variation for every $p > 3 / 2$ and in
every finite moment. Here we give a short argument starting from the weak
Burgers equation. We exploit the decorrelation of the approximation errors at
different spatial scales to obtain an energy estimate for a suitable
approximate identity. The resulting time regularity suffices to derive an
It{\^o} formula for cylinder functions, see Proposition~\ref{prop:burgers-ito}
below.

Let $\rho_k = j_{2^{- k}}$ for $k \geqslant 1$, with $j$ an even smooth
probability density supported in $[- 1, 1]$. For $n \geqslant 2$ set
\[ H_n \coloneqq \sum_{k = n}^{\lfloor e^{n^2} \rfloor} \frac{1}{k}, \qquad
   \eta_n \coloneqq \frac{1}{H_n} \sum_{k = n}^{\lfloor e^{n^2} \rfloor}
   \frac{\rho_k}{k}, \]
so $\eta_n$ is a smooth probability density supported in $[- 2^{- n}, 2^{-
n}]$, obtained by averaging the mollifiers $\rho_n, \ldots, \rho_{\lfloor
e^{n^2} \rfloor}$. We then define, for $\mathfrak{u}$ the slope of the KPZ
fixed point,
\[ A^n_{s, t} (f) \coloneqq - \int_s^t \int_{\mathbb{R}} f' (x) (\eta_n \ast
   \mathfrak{u}_r) (x)^2 \mathd x \mathd r. \]

\begin{proposition}
  \label{prop:burgers-energy}
  Let $f \in C_c^{\infty} (\mathbb{R})$ and $0
  \leqslant s < t \leqslant T$. Then we have for all $\varepsilon > 0$
  \begin{equation}
    \label{eq:burgers-energy} \mathbb{E} [|A^n_{s, t} (f) - (\mathfrak{u}_t
    (f) -\mathfrak{u}_s (f)) |^2] \lesssim_{f, j, T, \varepsilon} H_n^{- 1} |t
    - s|^{4 / 3 - \varepsilon} .
  \end{equation}
\end{proposition}

Note that the shape of our approximate identity varies with $n$. Our argument
does not give \eqref{eq:burgers-energy} for ordinary dilations of a fixed
mollifier.

\begin{proof}
  It suffices to consider $\varepsilon \in (0, 1 / 3)$. By stationarity, we
  may assume that $s = 0$. Implicit constants may depend on the mollifier $j$,
  which we no longer indicate, since the letter $j$ also serves as an index
  below. Consider for $k, \ell \in \mathbb{N}$
  \[ B_{k \ell} (v) \coloneqq - \int_{\mathbb{R}} f' (x) (\rho_k \ast v) (x)
     (\rho_{\ell} \ast v) (x) \mathd x, \]
  so that
  \[ A^n_{0, t} (f) = \frac{1}{H_n^2} \sum_{k, \ell = n}^{\lfloor e^{n^2}
     \rfloor} \frac{1}{k \ell} \int_0^t B_{k \ell} (\mathfrak{u}_r) \mathd r.
  \]
  Our aim is to show that for $k \leqslant \ell$ and $i \leqslant j$,
  \begin{align}
    & \left| \mathbb{E} \left[ \left( \int_0^t B_{k \ell} (\mathfrak{u}_r)
    \mathd r - (\mathfrak{u}_t -\mathfrak{u}_0) (f) \right) \left( \int_0^t
    B_{ij} (\mathfrak{u}_r) \mathd r - (\mathfrak{u}_t -\mathfrak{u}_0) (f)
    \right) \right] \right| \nonumber\\
    & \qquad \lesssim_{f, T} t^{4 / 3 - \varepsilon} 2^{- 3 \varepsilon |k -
    i| / 2} \sqrt{ki} . \label{eq:burgers-decorrelation}
  \end{align}

  Taking \eqref{eq:burgers-decorrelation} for granted, by symmetry and
  bounding $\frac{1}{\sqrt{k i}} \lesssim \frac{1}{k} + \frac{1}{i}$ we obtain
  \begin{align*}
    \mathbb{E} [|A^n_{0, t} (f) - (\mathfrak{u}_t -\mathfrak{u}_0) (f) |^2] &
    \lesssim \frac{t^{4 / 3 - \varepsilon}}{H_n^4} \sum_{k, i = n}^{\lfloor
    e^{n^2} \rfloor} \frac{2^{- 3 \varepsilon |k - i| / 2}}{\sqrt{k i}}
    \sum_{\ell = k}^{\lfloor e^{n^2} \rfloor} \frac{1}{\ell} \sum_{j =
    i}^{\lfloor e^{n^2} \rfloor} \frac{1}{j}\\
    & \lesssim_{\varepsilon} \frac{t^{4 / 3 - \varepsilon}}{H_n^2} \sum_{k
    = n}^{\lfloor e^{n^2} \rfloor} \frac{1}{k} = \frac{t^{4 / 3 -
    \varepsilon}}{H_n} .
  \end{align*}
  To prove \eqref{eq:burgers-decorrelation}, we may assume that $i \leqslant
  k$. By time reversal and \eqref{eq:burgers-linear} with $\Psi = (J \Phi)
  (\mathfrak{u}_0)$, we have for $\Phi \in \mathcal{C}$
  \begin{equation}
    \mathbb{E} \left[ \left( \int_0^t B_{k \ell} (\mathfrak{u}_r) \mathd r -
    (\mathfrak{u}_t -\mathfrak{u}_0) (f) \right) \Phi (\mathfrak{u}_t) \right]
    = \lim_{m \to \infty} \int_0^t \langle B_{k \ell} - B_{mm}, P_r \Phi
    \rangle \mathd r. \label{eq:burgers-reversal}
  \end{equation}
  Here we used that $B_{k \ell}$ is even and that $(\mathfrak{u}_r)_{r \in [0,
  t]}$ and $(-\mathfrak{u}_{t - r})_{r \in [0, t]}$ have the same law.

  \noindent\emph{Integration by parts at the finer scale.} Recall the
  directed landscape representation of the stationary KPZ fixed point. Let $B$
  be the two-sided Brownian motion with $B' =\mathfrak{u}_0$ and $B (0) = 0$,
  and let $\mathcal{L}$ be an independent directed landscape in our
  normalization. Then we may realize $\mathfrak{u}_r = \partial_x
  \mathfrak{h}_r$ with
  \[ \mathfrak{h}_r (x) = \sup_{z \in \mathbb{R}} \{B (z) +\mathcal{L}(0, z ;
     r, x)\} . \]
  For $r > 0$ let
  \[ z_r (x) = \max \operatorname*{arg\,max}_{z \in \mathbb{R}} \{B (z) +\mathcal{L}(0, z
     ; r, x)\} \]
  be the rightmost maximizer, and set $z_0 (x) = x$. Recall that almost surely
  $x \mapsto z_r (x)$ is nondecreasing and right-continuous, and that for
  every fixed $r > 0$ and $x \in \mathbb{R}$ the maximizer is almost surely
  unique, see \cite[Section~2, after (2.4) and (2.8)]{Pimentel2022}.

  Writing $D$ for the Malliavin derivative with respect to $\mathfrak{u}_0$,
  by \cite[Remark~1]{Pimentel2022} we have in our normalization for $g,
  \varphi \in C_c^{\infty} (\mathbb{R})$
  \[ D_{g'} (\mathfrak{u}_r (\varphi)) = - \int_{\mathbb{R}} (g (z_r (x)) - g
     (0)) \varphi' (x) \mathd x = - \int_{\mathbb{R}} g (z_r (x)) \varphi' (x)
     \mathd x, \]
  and thus by the chain rule, for $\Phi \in \mathcal{C}$,
  \[ D_{g'} (\Phi (\mathfrak{u}_r)) = - \int_{\mathbb{R}} g (z_r (x))
     \partial_x D_x \Phi (\mathfrak{u}_r) \mathd x. \]
  We apply this identity to compare $B_{k \ell}$ with $B_{mm}$ for $m
  \geqslant \ell$. Write
  \[ B_{k \ell} - B_{mm} = (B_{k \ell} - B_{m \ell}) + (B_{\ell m} - B_{mm})
  \]
  and let
  \[ g_{k, m} (y, z) \coloneqq \int_{y - z}^{\infty} (\rho_k - \rho_m) (x)
     \mathd x. \]
  Since $\int_{\mathbb{R}} (\rho_k - \rho_m) = 0$, we have $g_{k, m} (y,
  \cdot) \in C_c^{\infty} (\mathbb{R})$. By Gaussian integration by parts,
  \begin{align*}
    \langle B_{k \ell} - B_{m \ell}, P_r \Phi \rangle & = - \int_{\mathbb{R}}
    f' (y) \mathbb{E} [\mathfrak{u}_0 ((\rho_k - \rho_m) (y - \cdot))
    (\rho_{\ell} \ast \mathfrak{u}_0) (y) \Phi (\mathfrak{u}_r)]
    \mathd y\\
    & = - \int_{\mathbb{R}} f' (y) \mathbb{E} [(\rho_{\ell} \ast
    \mathfrak{u}_0) (y) D_{\partial_z g_{k, m} (y, \cdot)} (\Phi
    (\mathfrak{u}_r))] \mathd y\\
    & = \int_{\mathbb{R}^2} f' (y) \mathbb{E} [(\rho_{\ell} \ast
    \mathfrak{u}_0) (y) g_{k, m} (y, z_r (x)) \partial_x D_x \Phi
    (\mathfrak{u}_r)] \mathd x \mathd y
  \end{align*}
  where we used in the second step that
  \[ D_{\partial_z g_{k, m} (y, \cdot)} (\rho_{\ell} \ast \mathfrak{u}_0) (y)
     = \langle \rho_k - \rho_m, \rho_{\ell} \rangle_{L^2 (\mathbb{R})} \]
  is independent of $y$ and thus integrates to zero against $f'$.

  Applying the same argument to $B_{\ell m} - B_{mm}$, we obtain
  \begin{equation}
    \label{eq:burgers-fine} \langle B_{k \ell} - B_{mm}, P_r \Phi \rangle
    =\mathbb{E} \left[ \int_{\mathbb{R}} Q (z_r (x)) \partial_x D_x \Phi
    (\mathfrak{u}_r) \mathd x \right],
  \end{equation}
  where
  \[ Q (z) = \int_{\mathbb{R}} f' (y) (g_{k, m} (y, z) (\rho_{\ell} \ast
     \mathfrak{u}_0) (y) + g_{\ell, m} (y, z) (\rho_m \ast \mathfrak{u}_0)
     (y)) \mathd y. \]
  We claim that uniformly in $m \geqslant \ell \geqslant k$,
  \begin{equation}
    \label{eq:burgers-q} \| \|Q\|_{\infty} \|_{L^p} \lesssim_f 2^{- k / 2}
    \sqrt{k + p}, \qquad p \geqslant 2.
  \end{equation}
  Indeed, for fixed $z$ we have
  \[ |g_{k, m} (y, z) | \leqslant \mathbf{1}_{\{|y - z| \leqslant
     2^{- k} \}}, \qquad \partial_y g_{k, m} (y, z) = (\rho_m - \rho_k) (y -
     z), \]
  and therefore
  \[ \int_{\mathbb{R}} | \partial_y (f' (y) g_{k, m} (y, z)) | \mathd y
     \leqslant \|f'' \|_{L^1} + 2 \|f' \|_{\infty} . \]
  Using $\mathfrak{u}_0 = B'$ and integrating by parts, we obtain
  \begin{align*}
    \left| \int_{\mathbb{R}} f' (y) g_{k, m} (y, z) (\rho_{\ell} \ast
    \mathfrak{u}_0) (y) \mathd y \right| & = \left| \int_{\mathbb{R}}
    \partial_y (f' (y) g_{k, m} (y, z)) ((\rho_{\ell} \ast B) (y) - B (z))
    \mathd y \right|\\
    & \lesssim_f \sup_{|y - z| \leqslant 2^{- k}} | (\rho_{\ell} \ast B) (y)
    - B (z) |\\
    & \leqslant \sup_{|y - z| \leqslant 2^{1 - k}} |B (y) - B (z) |,
  \end{align*}
  where in the last step we used that $\ell \geqslant k$. The second term in
  $Q$ is bounded in the same way, so that for a fixed compact interval $K$
  containing $\mathrm{supp} f + [- 2, 2]$,
  \[ \|Q\|_{\infty} \lesssim_f \sup_{\substack{
       y, z \in K\\
       |y - z| \leqslant 2^{1 - k}
     }} |B (y) - B (z) | . \]
  This gives \eqref{eq:burgers-q} by the Brownian modulus of continuity.

  Indeed, cover $K$ by $O (2^k)$ overlapping intervals $I$ of length $2^{2 -
  k}$ such that every pair $y, z \in K$ with $|y - z| \leqslant 2^{1 - k}$
  belongs to some common interval. By Brownian scaling and the reflection
  principle,
  \[ \| \sup_{y, z \in I} |B (y) - B (z) | \|_{L^{p + k}} \lesssim 2^{- k / 2}
     \sqrt{p + k}, \]
  and taking the maximum over the intervals costs at most a factor $O (2^{k /
  (p + k)}) \lesssim 1$.

  Finally, by \eqref{eq:burgers-fine}, \eqref{eq:burgers-q} and stationarity,
  \[ | \langle B_{k \ell} - B_{mm}, P_r \Phi \rangle | \lesssim_f 2^{- k / 2}
     \sqrt{k} \left\| \int_{\mathbb{R}} | \partial_x D_x \Phi | \mathd x
     \right\|_{L^2 (\mu)} . \]
  By approximation of $\Phi$ by $(\Phi_n) \subset \mathcal{C}$ in the norm
  \[ \| \Phi \|_2 + \left\| \int_{\mathbb{R}} | \partial_x D_x \Phi | \mathd x
     \right\|_{L^2 (\mu)}, \]
  both \eqref{eq:burgers-reversal} and \eqref{eq:burgers-fine} extend to $\Phi
  (v) = v (f)$ and $\Phi = B_{ij}$. For $B_{i j}$, the approximations are
  obtained by Riemann sums for the spatial integral followed by smooth
  truncation of the resulting polynomial cylinder functions.

  \noindent\emph{Coalescence at the coarser scale.} We next show that for
  $0 < r \leqslant T$,
  \begin{equation}
    \label{eq:burgers-coalescence} | \langle B_{k \ell} - B_{mm}, P_r B_{ij}
    \rangle | \lesssim_T 2^{- (k - i) / 2} \sqrt{ki} r^{- 2 / 3} .
  \end{equation}
  We have $B_{ij} = I_2 (K_{ij})$, where $K_{ij}$ is the symmetrization of
  \[ (x, z) \mapsto - \int_{\mathbb{R}} f' (y) \rho_i (y - x) \rho_j (y - z)
     \mathd y, \]
  which satisfies
  \[ |K_{ij} (x, z) | + 2^{- i} | \partial_x K_{ij} (x, z) | \lesssim 2^i
     \mathbf{1}_{\{|x - z| \leqslant 2^{1 - i} \}}, \]
  where if the derivative acts on $\rho_j$ we integrate by parts in $y$.
  Moreover, $K_{i j}$ is compactly supported in $\mathbb{R}^2$, which is
  inherited from the compact supports of $f'$ and $\rho_i, \rho_j$. Therefore,
  $\|B_{ij} \|_2 \lesssim 2^{i / 2}$.

  We now partition $\mathbb{R}$ into intervals $I$ of length $2^{- i}$ and
  write
  \[ \partial_x D_x B_{ij} (\mathfrak{u}_r) = 2 \sum_I \mathfrak{u}_r
     (\mathbf{1}_I \partial_x K_{ij} (x, \cdot)) . \]
  Each summand is supported in $I + [- 2^{1 - i}, 2^{1 - i}]$ and integrates
  to zero in $x$. Its contribution to \eqref{eq:burgers-fine} therefore
  vanishes whenever $z_r$ is constant on $I + [- 2^{1 - i}, 2^{1 - i}]$. By
  Theorem~1.1, (2.1) and Proposition~2.3 of \cite{Zhang2026}, the
  probability that two geodesics started at distance $d$ have different
  maximizing exits at time $T$ under stationary Brownian terminal data is
  bounded by a constant times $dT^{- 2 / 3}$. By flip symmetry and time
  stationarity of the directed landscape \cite[Lemma~10.2]{Dauvergne2022},
  this gives in our normalization for $a < b$
  \[ \mathbb{P} (z_r (a) \neq z_r (b)) \lesssim (b - a) r^{- 2 / 3} . \]
  Since $z_r$ is nondecreasing and $|I + [- 2^{1 - i}, 2^{1 - i}] | \lesssim
  2^{- i}$, we conclude that
  \[ \mathbb{P} (z_r \text{ is not constant on } I + [- 2^{1 - i}, 2^{1 - i}])
     \lesssim 2^{- i} r^{- 2 / 3} . \]
  Moreover, by stationarity,
  \[ \|\mathfrak{u}_r (\mathbf{1}_I \partial_x K_{ij} (x,
     \cdot))\|_{L^{2 p}} \lesssim \sqrt{p} 2^{3 i / 2} . \]
  Writing $A_I = \{z_r \text{ is not constant on } I^+ \coloneqq I + [- 2^{1 -
  i}, 2^{1 - i}]\}$, we therefore obtain by \eqref{eq:burgers-fine} and
  H{\"o}lder's inequality with exponents $2 p, 2 p, p / (p - 1)$, for $p
  \geqslant 2$,
  \begin{align*}
    | \langle B_{k \ell} - B_{mm}, P_r B_{ij} \rangle | & \leqslant 2 \sum_I
    \int_{I^+} \mathbb{E} \left[ \|Q\|_{\infty} |\mathfrak{u}_r
    (\mathbf{1}_I \partial_x K_{ij} (x, \cdot)) |
    \mathbf{1}_{A_I} \right] \mathd x\\
    & \leqslant 2 \sum_I \int_{I^+} \| \|Q\|_{\infty} \|_{L^{2 p}}
    \|\mathfrak{u}_r (\mathbf{1}_I \partial_x K_{ij} (x,
    \cdot))\|_{L^{2 p}} \mathbb{P} (A_I)^{1 - 1 / p} \mathd x\\
    & \lesssim 2^{- k / 2} \sqrt{k + 2 p} \sqrt{p} 2^{3 i / 2} (2^{- i} r^{-
    2 / 3})^{1 - 1 / p}\\
    & = 2^{- (k - i) / 2} r^{- 2 / 3} \sqrt{k + 2 p} \sqrt{p} 2^{i / p} r^{2
    / (3 p)}
  \end{align*}
  where we used \eqref{eq:burgers-q} and that the lengths of the relevant
  $I^+$ sum to $O (1)$. Taking $p = \max (2, i)$ and recalling that $i
  \leqslant k$, we obtain \eqref{eq:burgers-coalescence}.

  \noindent\emph{Conclusion.} By additivity and time reversal,
  \begin{align*}
    & \mathbb{E} \left[ \left( \int_0^t B_{k \ell} (\mathfrak{u}_{r_1})
    \mathd r_1 - (\mathfrak{u}_t -\mathfrak{u}_0) (f) \right) \int_0^t B_{ij}
    (\mathfrak{u}_{r_2}) \mathd r_2 \right]\\
    & \quad = 2 \int_0^t \mathbb{E} \left[ \left( \int_0^{r_2} B_{k \ell}
    (\mathfrak{u}_{r_1}) \mathd r_1 - (\mathfrak{u}_{r_2} -\mathfrak{u}_0) (f)
    \right) B_{ij} (\mathfrak{u}_{r_2}) \right] \mathd r_2 .
  \end{align*}

  Indeed, splitting the integral with respect to $r_1$ at time $r_2$, the
  contribution from $[r_2, t]$ equals that from $[0, t - r_2]$ after time
  reversal. By \eqref{eq:burgers-reversal} and \eqref{eq:burgers-coalescence},
  the absolute value of this expression is bounded by
  \[ C_T 2^{- (k - i) / 2} \sqrt{ki} \int_0^t (t - r) r^{- 2 / 3} \mathd r
     \lesssim_T t^{4 / 3} 2^{- (k - i) / 2} \sqrt{ki} . \]
  Similarly, by time reversal and
  \eqref{eq:burgers-reversal}--\eqref{eq:burgers-q},
  \begin{align*}
    & \left| \mathbb{E} \left[ \left( \int_0^t B_{k \ell} (\mathfrak{u}_r)
    \mathd r - (\mathfrak{u}_t -\mathfrak{u}_0) (f) \right) (\mathfrak{u}_t
    -\mathfrak{u}_0) (f) \right] \right|\\
    & \quad = 2 \left| \mathbb{E} \left[ \left( \int_0^t B_{k \ell}
    (\mathfrak{u}_r) \mathd r - (\mathfrak{u}_t -\mathfrak{u}_0) (f) \right)
    \mathfrak{u}_t (f) \right] \right| \lesssim t 2^{- k / 2} \sqrt{k} .
  \end{align*}

  For $t \geqslant 2^{- 3 k / 2}$ this proves
  \eqref{eq:burgers-decorrelation}, since $t 2^{- k / 2} \leqslant t^{4 / 3 -
  \varepsilon} 2^{- 3 \varepsilon k / 2}$.

  For $t \leqslant 2^{- 3 k / 2}$ we use instead the trivial bound
  \[ \left\| \int_0^t B_{k \ell} (\mathfrak{u}_r) \mathd r \right\|_{L^2}
     \lesssim t 2^{k / 2} \leqslant t^{2 / 3}, \]
  and similarly for $B_{ij}$. Moreover, by the two-point formula
  \cite[Theorem~1]{Pimentel2022} we have in our normalization
  \[ \mathbb{E} [\mathfrak{u}_0 (f)\mathfrak{u}_t (f)] =\mathbb{E} [\langle f,
     f (\cdot + z_t (0)) \rangle_{L^2 (\mathbb{R})}] . \]
  Since $z_t (0) \overset{(d)}{=} t^{2 / 3} z_1 (0)$ with $\mathbb{E} [|z_1
  (0) |^2] < \infty$ by \cite[Lemma~1]{Pimentel2022}, stationarity gives
  \begin{align*}
    \mathbb{E} [| (\mathfrak{u}_t -\mathfrak{u}_0) (f) |^2] & =\mathbb{E} [\|f
    (\cdot + z_t (0)) - f\|_{L^2 (\mathbb{R})}^2] \leqslant t^{4 / 3}
    \mathbb{E} [|z_1 (0) |^2] \|f' \|_{L^2 (\mathbb{R})}^2 .
  \end{align*}

  Thus the left hand side of \eqref{eq:burgers-decorrelation} is bounded by a
  constant times
  \[ t^{4 / 3} \leqslant t^{4 / 3 - \varepsilon} 2^{- 3 \varepsilon k / 2}, \]
  which concludes the proof.
\end{proof}

\begin{remark}
  For later reference, we record the following consequence
  of~\eqref{eq:burgers-q} from the previous proof: For $F \in L^{\infty}
  (\mu)$ with $[F]_{\mathrm{BV}} < \infty$ and $V \in \mathcal{P}$, we have
  for $k \leqslant \ell \leqslant m$:
  \begin{equation}
    \label{eq:burgers-fine-zero} | \langle FV, B_{k \ell} - B_{mm} \rangle |
    \lesssim_{f, V} 2^{- k / 2} \sqrt{k} (\|F\|_{\infty} +
    [F]_{\mathrm{BV}}) .
  \end{equation}
  Indeed, by \eqref{eq:selection-ibp}, \eqref{eq:burgers-fine} holds for $r =
  0$, where $z_0 (x) = x$, with $\Phi$ replaced by $FV$ and $\partial_x D (FV)
  = V \partial_x DF + F \partial_x DV$ interpreted as a random measure. The
  claim follows from \eqref{eq:burgers-q} and Cauchy--Schwarz, since
  \[ \| \partial_x D (FV)\|_{\mathcal{M} (\mathbb{R})} \leqslant |V|
     [F]_{\mathrm{BV}} + \|F\|_{\infty} \| \partial_x DV\|_{L^1 (\mathbb{R})}
     . \]
\end{remark}

\subsection{Energy Lagrangian flows}

The notion of an energy Lagrangian flow introduced in \cite{Perkowski2026}
is inspired by the theory of regular Lagrangian flows of DiPerna and Lions
\cite{DiPerna1989} and Ambrosio \cite{Ambrosio2004}, and in particular by
its stochastic counterparts developed by Le Bris and Lions \cite{LeBris2019}
and Figalli \cite{Figalli2008}. The idea is to consider a measurable family
of laws of solutions indexed by their initial conditions, and to impose
suitable regularity conditions after averaging over the initial condition with
respect to a reference measure.

We adapt the notion of an energy Lagrangian flow from
\cite[Definition~3.1]{Perkowski2026} by imposing an energy estimate on the
quadratic current. The energy estimate in condition~(\ref{it:flow-energy}) below is inspired by
the notion of energy solutions introduced by Gon{\c c}alves and
Jara~\cite{Goncalves2014}, see also \cite{Goncalves2018} for its extension
to the fractional stochastic Burgers equation at KPZ scaling.

\begin{definition}
  \label{def:burgers-flow}
  An energy Lagrangian flow for the regularization
  $(\eta_n)$ as above is a measurable family $(\mathbb{P}_v)_v$ of probability
  measures on $C (\mathbb{R}_+, \mathcal{S}' (\mathbb{R}))$ with the following
  properties.
  \begin{enumerate}
    \item For $\mu$-almost every $v$, under $\mathbb{P}_v$ the canonical
    process starts at $v$ and for every $f \in C_c^{\infty} (\mathbb{R})$
    satisfies
    \[ u_t (f) = v (f) + \lim_{n \to \infty} A^n_{0, t} (f) \]
    in probability, locally uniformly in $t$.

    \item\label{it:flow-energy}
    Under $\mathbb{P}= \int \mathbb{P}_v \mu (\mathd v)$ the one-time
    marginals are $\mu$ and for every $f \in C_c^{\infty} (\mathbb{R})$,
    $\varepsilon > 0$ and $0 \leqslant s < t \leqslant T$,
    \[ \mathbb{E} [|A^n_{s, t} (f) - A^{n'}_{s, t} (f) |^2] \lesssim_{f, j, T,
       \varepsilon} (H_n^{- 1} + H_{n'}^{- 1}) |t - s|^{4 / 3 - \varepsilon}
       . \]
  \end{enumerate}
  We say that the flow has vanishing viscosity defect if, under $\mathbb{P}=
  \int \mathbb{P}_v \, \mu (\mathd v)$, the functions $\Psi_{[s,
  t]}$ in~\eqref{eq:burgers-U} have finite BV seminorm for every $s, \Psi, t$
  and satisfy~\eqref{eq:burgers-defect}. The one-sided BV condition for a flow
  is~\eqref{eq:weak-burgers-one-sided} under the same law.
\end{definition}

It would be sufficient to replace $| t - s |^{4 / 3 - \varepsilon}$ by $| t -
s |^{1 + \varepsilon}$ on the right hand side. In particular, by Kolmogorov's
continuity criterion, for every $f \in C_c^{\infty} (\mathbb{R})$ and $T > 0$,
\[ A^n_{0, \cdot} (f) \longrightarrow (u_{\cdot} - u_0) (f) \qquad \text{in }
   L^2 (\mathbb{P}; C ([0, T])) . \]
The temporal regularity provided by the energy estimate allows us to derive an
It{\^o} formula for cylinder functions.

\begin{proposition}[It{\^o} formula]
  \label{prop:burgers-ito}
  Let $(\mathbb{P}_v)_v$ be an energy Lagrangian flow.
  Then for every $F \in \mathcal{P} \cup \mathcal{C}$ and $0 \leqslant s < t$,
  \begin{equation}
    \label{eq:burgers-chain} F (u_t) - F (u_s) = - \lim_{n \to \infty}
    \int_s^t \int_{\mathbb{R}} \partial_x D_x F (u_r) (\eta_n \ast u_r) (x)^2
    \mathd x \mathd r,
  \end{equation}
  where the convergence holds in $L^1 (\mathbb{P})$.
\end{proposition}

\begin{proof}
  By Definition~\ref{def:burgers-flow} and Fatou's lemma we obtain
  \[ \mathbb{E} [|A^n_{s, t} (f) - (u_t - u_s) (f) |^2] \lesssim_{f, j, T,
     \varepsilon} H_n^{- 1} |t - s|^{4 / 3 - \varepsilon} . \]
  In particular,
  \[ A^n_{0, \cdot} (f) \longrightarrow (u_{\cdot} - u_0) (f) \qquad \text{in
     } C^{2 / 3 - \varepsilon / 2} ([0, T] ; L^2 (\mathbb{P})), \]
  where the regularity of $u_{\cdot} (f)$ follows by comparison with $A^2_{0,
  \cdot} (f)$.

  Write $F (v) = \varphi (v (f_1), \ldots, v (f_d))$ and $X_t = (u_t (f_1),
  \ldots, u_t (f_d))$. Interpolating with the Gaussian marginal moments, we
  obtain $X \in C^{\beta} ([0, T] ; L^q (\mathbb{P}))$ for some $\beta > 1 /
  2$ and $q > 2$. Since $\varphi$ is a polynomial or in $C^{\infty}_b
  (\mathbb{R}^d)$, H{\"o}lder's inequality gives
  \[ \partial_i \varphi (X) \in C^{\beta} ([0, T] ; L^2 (\mathbb{P})) . \]
  Thus by continuity of the Young integral with respect to the multiplication
  map $L^2 (\mathbb{P}) \times L^2 (\mathbb{P}) \to L^1 (\mathbb{P})$,
  \begin{align*}
    - \int_s^t \int_{\mathbb{R}} \partial_x D_x F (u_r) (\eta_n \ast u_r)
    (x)^2 \mathd x \mathd r & = \sum_{i = 1}^d \int_s^t \partial_i \varphi
    (X_r) \mathd A^n_{0, r} (f_i)\\
    & \longrightarrow \sum_{i = 1}^d \int_s^t \partial_i \varphi (X_r) \mathd
    X_r^i = \varphi (X_t) - \varphi (X_s)
  \end{align*}
  in $L^1 (\mathbb{P})$. The last identity follows by summing Taylor's formula
  along partitions with vanishing mesh, since by H{\"o}lder's inequality
  \[ \left| \varphi (X_t) - \varphi (X_s) - \sum_{i = 1}^d \partial_i \varphi
     (X_s) (X_t^i - X_s^i) \right|_{L^1} \lesssim_{F, T} |t - s|^{2 \beta} .
  \qedhere \]
\end{proof}

\begin{theorem}
  There exists a unique energy Lagrangian flow with vanishing viscosity
  defect, up to a $\mu$-null set of initial conditions. It is given by the
  conditional laws of $\mathfrak{u}$ given $\mathfrak{u}_0 = v$ and satisfies
  the one-sided BV condition. In particular it is also the unique flow
  satisfying the one-sided BV condition.

  Moreover, for $\mu$-almost every $v$, the convergence in
  Definition~\ref{def:burgers-flow} holds $\mathbb{P}_v$-almost surely,
  locally uniformly in time and simultaneously for all $f \in C_c^{\infty}
  (\mathbb{R})$.
\end{theorem}

\begin{proof}
  For existence, disintegrate the law of $\mathfrak{u}$ with respect to its
  initial condition. The energy estimate follows from
  Proposition~\ref{prop:burgers-energy}. Corollary~\ref{cor:burgers-one-sided}
  and its proof give the one-sided BV condition and the vanishing defect.

  To verify the first condition of Definition~\ref{def:burgers-flow}, note
  that for $f$ supported in a fixed compact set $K$ the constant in
  \eqref{eq:burgers-energy} is bounded by $C_{K, j, T, \varepsilon}
  \|f\|_{C^2}^2$. Hence by Kolmogorov's continuity criterion,
  \[ \mathbb{E} [\sup_{t \leqslant T} |A^n_{0, t} (f) - (u_t - u_0) (f) |^2]
     \lesssim_{K, j, T} H_n^{- 1} \|f\|_{C^2}^2 . \]
  Testing against the Fourier basis on a larger torus multiplied by a smooth
  cutoff equal to one on $K$, and summing with weights $(1 + k^2)^{- 4}$, we
  obtain convergence of the error to zero in $C ([0, T] ; H^{-
  4}_{\mathrm{loc}})$ almost surely, since $\sum_n H_n^{- 1} < \infty$ because
  $H_n \simeq n^2$. The claim follows by disintegration.

  Conversely, let $(\mathbb{P}_v)_v$ be an energy Lagrangian flow with
  vanishing viscosity defect. We show that under $\mathbb{P}$ the canonical
  process satisfies the weak Burgers equation in the sense of
  Definition~\ref{def:burgers-weak}. For $V (v) = \varphi (v (f_1), \ldots, v
  (f_d)) \in \mathcal{P}$ write
  \[ B_n V (v) \coloneqq - \int_{\mathbb{R}} \partial_x D_x V (v) (\eta_n \ast
     v) (x)^2 \mathd x. \]
  By Proposition~\ref{prop:burgers-ito}, for $s, \Psi, t$ as in
  Definition~\ref{def:burgers-weak} we have
  \begin{align*}
    \mathbb{E} [\Psi (V (u_t) - V (u_s))] & = \lim_{n \to \infty} \mathbb{E}
    \left[ \Psi \int_s^t B_n V (u_r) \mathd r \right] = \lim_{n \to \infty}
    \langle \Psi_{[s, t]}, B_n V \rangle .
  \end{align*}

  It remains to identify the limit with $\langle \Psi_{[s, t]}, GV \rangle$.
  Let
  \[ B_{k \ell}^{f_i} \coloneqq - \int_{\mathbb{R}} f_i' (x) (\rho_k \ast u) (x)
     (\rho_{\ell} \ast u) (x) \mathd x, \]
  Identifying $\partial_i \varphi$ with the corresponding polynomial cylinder
  function, we have with $N_n = \lfloor e^{n^2} \rfloor$
  \[ B_n V - G_{2^{- N_n}} V = \frac{1}{H_n^2} \sum_{k, \ell = n}^{N_n}
     \frac{1}{k \ell} \sum_{i = 1}^d \partial_i \varphi (B_{k \ell}^{f_i} -
     B_{N_n N_n}^{f_i}) . \]
  Since $\| \Psi_{[s, t]} \|_{\infty} \leqslant (t - s) \| \Psi \|_{\infty}$
  and $[\Psi_{[s, t]}]_{\mathrm{BV}} < \infty$,
  by~\eqref{eq:burgers-fine-zero} and symmetry in $k, \ell$,
  \[ | \langle \Psi_{[s, t]}, B_n V - G_{2^{- N_n}} V \rangle |
     \lesssim_{\Psi_{[s, t]}, V} \frac{1}{H_n^2} \sum_{k, \ell = n}^{N_n}
     \frac{1}{k \ell} 2^{- \min (k, \ell) / 2} \sqrt{\min (k, \ell)} \lesssim
     2^{- n / 2} \sqrt{n} . \]
  Consequently, by Lemma~\ref{lem:selection-trace},
  \[ \lim_{n \to \infty} \langle \Psi_{[s, t]}, B_n V \rangle = \lim_{n \to
     \infty} \langle \Psi_{[s, t]}, G_{2^{- N_n}} V \rangle = \langle
     \Psi_{[s, t]}, GV \rangle . \]
  This proves~\eqref{eq:weak-Burgers-with-U}, hence the weak equation.
  By~\eqref{eq:burgers-defect} and Theorem~\ref{thm:burgers-weak},
  $\mathbb{P}$ is the law of $\mathfrak{u}$. Since $\mathbb{P}_v (u_0 = v) =
  1$ for $\mu$-almost every $v$, we have for every measurable set $A$ in path
  space and every measurable $B \subseteq \mathcal{S}' (\mathbb{R})$
  \[ \mathbb{P} (A \cap \{u_0 \in B\}) = \int_B \mathbb{P}_v (A) \mu (\mathd
     v) . \]
  Thus $(\mathbb{P}_v)_v$ is a regular conditional distribution of
  $\mathbb{P}$ given $u_0$ and hence uniquely determined up to a $\mu$-null
  set.
\end{proof}

\section{Short-time asymptotics of the KPZ fixed point}\label{sec:short-times}

For the stochastic Burgers equation, the two operators $G$ and $L_0$ appear in
the generator as $G + \nu L_0$. In the limit $\nu \to 0$ only $G$ remains in
the weak Kolmogorov equation. We show that we can still recover $L_0$ from the
short-time behaviour of the limiting semigroup. It appears in the first
correction to the inviscid equation, at order $t^{4 / 3}$. We will then study
the fluctuations of the stationary slope on the corresponding scale $t^{2 /
3}$.

Recall the maximizer $z_t (x)$ in the directed landscape representation of
$\mathfrak{h}_t (x)$ and set
\[ c_{\mathrm{KPZ}} \coloneqq \mathbb{E} [z_1 (0)^2] \in (0, \infty), \]
see \cite[Lemma~1]{Pimentel2022}, where we use our normalization throughout.

\begin{theorem}[Short-time expansion]
  \label{thm:short-time-expansion}
  Let $\Phi, \Psi \in \mathcal{C}$. Then, as
  $t \downarrow 0$,
  \[ \langle \Psi, P_t \Phi \rangle = \langle \Psi, \Phi \rangle + t \langle
     \Psi, G \Phi \rangle + \frac{c_{\mathrm{KPZ}}}{2} t^{4 / 3} \langle \Psi,
     L_0 \Phi \rangle + o (t^{4 / 3}) . \]
\end{theorem}

\begin{proof}
  Write $\eta =\mathfrak{u}_0 = B'$ and set
  \[ H_t (x) \coloneqq \mathfrak{h}_t (x) - B (x) -\mathbb{E} [\mathfrak{h}_t
     (x) - B (x)], \qquad \Delta_t (f) \coloneqq (\mathfrak{u}_t - \eta) (f) = -
     \int_{\mathbb{R}} f' (x) H_t (x) \mathd x, \]
  where we used that the expectation is independent of $x$. We will expand
  $\Phi (\mathfrak{u}_t)$ around $\eta$ to second order. Unless specified
  otherwise, all cylinder functions are evaluated at $\eta$.

  By the two-point formula \cite[Theorem~1]{Pimentel2022}, for $f, g \in
  C_c^{\infty} (\mathbb{R})$,
  \begin{align}
    \mathbb{E} [\eta (g) \Delta_t (f)] & =\mathbb{E} [\langle g, f (\cdot +
    t^{2 / 3} z_1 (0)) - f \rangle_{L^2 (\mathbb{R})}] \nonumber\\
    & = - \frac{c_{\mathrm{KPZ}}}{2} t^{4 / 3} \langle f', g' \rangle_{L^2
    (\mathbb{R})} + o (t^{4 / 3}), \label{eq:short-linear}
  \end{align}
  where we used that $z_1 (0)$ is centered and square integrable.
  Consequently, by stationarity,
  \begin{align*}
    \mathbb{E} [\Delta_t (f) \Delta_t (g)] & = -\mathbb{E} [\eta (g) \Delta_t
    (f)] -\mathbb{E} [\eta (f) \Delta_t (g)]\\
    & = c_{\mathrm{KPZ}} t^{4 / 3} \langle f', g' \rangle_{L^2 (\mathbb{R})}
    + o (t^{4 / 3}) .
  \end{align*}

  \noindent\emph{Localization.} Recall the variational representation
  \[ \mathfrak{h}_t (x) - B (x) = \sup_{y \in \mathbb{R}} \{B (y) - B (x)
     +\mathcal{L}(0, y ; t, x)\} . \]
  For $R \geqslant 1$ set
  \[ \mathfrak{h}_{t, R} (x) \coloneqq \sup_{|y - x| \leqslant Rt^{2 / 3}} \{B
     (y) +\mathcal{L}(0, y ; t, x)\} \]
  and
  \[ H_{t, R} (x) \coloneqq \mathfrak{h}_{t, R} (x) - B (x) -\mathbb{E}
     [\mathfrak{h}_{t, R} (x) - B (x)] . \]
  Note that $H_{t, R} (x)$ depends on $\eta$ only through its restriction to
  $[x - Rt^{2 / 3}, x + Rt^{2 / 3}]$, since $B (y) - B (x) = \int_x^y \eta
  (\mathd z)$. Moreover,
  \[ \mathfrak{h}_{t, R} (x) =\mathfrak{h}_t (x) \qquad \text{on } \{|z_t (x)
     - x| \leqslant Rt^{2 / 3} \} . \]
  We claim that for all $p \in [1, \infty)$ and $m > 0$
  \begin{equation}
    \label{eq:short-localization} \|H_t (x)\|_{L^p} + R^m \|H_t (x) - H_{t,
    R} (x)\|_{L^p} \lesssim_{p, m} t^{1 / 3} .
  \end{equation}
  Indeed, by spatial stationarity and scaling of the directed landscape
  \cite[Lemma~10.2]{Dauvergne2022}, together with stationarity and scaling
  of Brownian increments, we have
  \[ (H_t (x), H_{t, R} (x)) \overset{(d)}{=} t^{1 / 3} (H_1 (0), H_{1, R}
     (0)) . \]
  It therefore suffices to consider $t = 1$ and $x = 0$. By
  \cite[Corollary~10.7]{Dauvergne2022}, in our normalization, there exists a
  random variable $C_1$ such that
  \[ \left| \mathcal{L}(0, y ; 1, 0) + \frac{y^2}{4} \right| \leqslant C_1
     \log^2 (2 + |y|), \qquad y \in \mathbb{R}, \]
  where $C_1$ has moments of every order. Moreover, $C_2 \coloneqq \sup_{y \in
  \mathbb{R}} (B (y) - |y|)$ satisfies $\mathbb{P} (C_2 > r) \leqslant 2 e^{-
  2 r}$ for $r > 0$ by the exponential martingale inequality on each
  half-line. Therefore,
  \[ B (y) +\mathcal{L} (0, y ; 1, 0) \leqslant C_2 + |y| + C_1 \log^2 (2 +
     |y|) - \frac{y^2}{4} \leqslant C - \frac{y^2}{8}, \]
  where $C$ has moments of every order. In particular,
  \[ \mathcal{L} (0, 0 ; 1, 0) \leqslant \mathfrak{h}_{1, R} (0) \leqslant
     \mathfrak{h}_1 (0) \leqslant C \]
  and
  \begin{align*}
    0 & \leqslant \mathfrak{h}_1 (0) -\mathfrak{h}_{1, R} (0)\\
    & \leqslant \max \{ \mathfrak{h}_{1, R} (0), \sup_{|y| > R} \{B (y)
    +\mathcal{L}(0, y ; 1, 0)\} \} -\mathfrak{h}_{1, R} (0)\\
    & \leqslant \max \left\{ \mathfrak{h}_{1, R} (0), C - \frac{R^2}{8}
    \right\} -\mathfrak{h}_{1, R} (0)\\
    & \leqslant \left( C - \frac{R^2}{8} -\mathcal{L}(0, 0 ; 1, 0)
    \right)^+ .
  \end{align*}
  Since $(x - a)^+ \leqslant x \mathbf{1}_{x \geqslant a} \leqslant a^{- m /
  2} x^{1 + m / 2}$, we obtain
  \[ \| \mathfrak{h}_1 (0) -\mathfrak{h}_{1, R} (0) \|_{L^p} \lesssim_m R^{-
     m} \| C -\mathcal{L}(0, 0 ; 1, 0) \|_{L^{p (1 + m / 2)}}^{1 + m / 2}
     \lesssim_{p, m} R^{- m}, \]
  since $\mathcal{L} (0, 0 ; 1, 0)$ also has moments of every order and
  centering costs at most a factor $2$, this proves
  \eqref{eq:short-localization}. The same estimates hold before centering and
  if we add $a (y - x)$ to the variational problem, uniformly in $t \leqslant
  1$ and $|a| \leqslant A$. Indeed, by scaling and spatial stationarity,
  \[ \sup_{y \in \mathbb{R}} \{B (y) - B (x) +\mathcal{L}(0, y ; t, x) + a (y
     - x)\} \overset{(d)}{=} t^{1 / 3} \sup_{z \in \mathbb{R}} \{B (z)
     +\mathcal{L}(0, z ; 1, 0) + a t^{1 / 3} z\}, \]
  jointly with the corresponding restricted suprema. Since
  \[ B (z) +\mathcal{L} (0, z ; 1, 0) + at^{1 / 3} z \leqslant C -
     \frac{z^2}{8} + A |z| \leqslant C + 4 A^2 - \frac{z^2}{16}, \]
  the previous arguments apply also in this case.

  \noindent\emph{The first moment.} We claim that for $F \in \mathcal{C}$,
  \begin{equation}
    \mathbb{E} [F \Delta_t (f)] = - t \int_{\mathbb{R}} f' (x) \mathbb{E}
    [D^2_{x, x} F] \mathd x - \frac{c_{\mathrm{KPZ}}}{2} t^{4 / 3}
    \int_{\mathbb{R}} f' (x) \mathbb{E} [\partial_x D_x F] \mathd x + o (t^{4
    / 3}) . \label{eq:short-first}
  \end{equation}
  By \eqref{eq:short-linear} it remains to consider
  \[ \tilde{F} = F -\mathbb{E} [F] - \eta (\mathbb{E}[D F]) . \]
  Set $\varepsilon = t^{3 / 5}$, $I = [x - \varepsilon, x + \varepsilon]$ and
  $R = t^{- 2 / 3} \varepsilon = t^{- 1 / 15}$. This choice of $\varepsilon$
  is motivated to guarantee $t^{2 / 3} = o (\varepsilon)$ and $t^{1 / 3}
  \varepsilon^2 = o (t^{4 / 3})$. Recall that $\mathcal{F}_I = \sigma (u (g) :
  \operatorname{supp} (g) \subset I)$. Since $H_{t, R} (x)$ is measurable with respect
  to $\mathcal{F}_I \vee \sigma (\mathcal{L})$ and $\mathcal{L}$ is
  independent of $\eta$, we have
  \begin{equation}
    \label{eq:short-pr1} \mathbb{E} [\tilde{F} H_{t, R} (x)] =\mathbb{E}
    [\mathbb{E}[\tilde{F} \mid \mathcal{F}_I \vee \sigma (\mathcal{L})] H_{t,
    R} (x)] =\mathbb{E} [\mathbb{E}[\tilde{F} \mid \mathcal{F}_I] H_{t, R}
    (x)] .
  \end{equation}
  Now by Lemma~1.2.5 and Exercise~1.2.6 of~\cite{Nualart2006}, we have
  \[ \mathbb{E} [\tilde{F} \mid \mathcal{F}_I] = \sum_{n = 2}^{\infty} I_n
     (\mathbf{1}_I^{\otimes n} \mathbb{E}[D^n F] / n!) \]
  For $n = 2, 3$ replacing $\mathbb{E} [D^n F]$ by its value on the diagonal
  at $x$ costs $O (\varepsilon^{1 + n / 2})$ in $L^2$. By the chaos isometry,
  writing $F = \sum_{n \geqslant 0} I_n (f_n)$, the squared norm of the
  remaining chaoses is bounded by
  \[ \sum_{n = 4}^{\infty} n! \| \mathbf{1}_I^{\otimes n} f_n \|_{L^2
     (\mathbb{R}^n)}^2 \leqslant \frac{1}{4!} \int_{I^4} \mathbb{E}
     [|D^4_{y_1, \ldots, y_4} F|^2] \mathd y_1 \cdots \mathd y_4 \lesssim_F
     \varepsilon^4, \]
  where we used that $F \in \mathcal{C}$. Therefore,
  \begin{equation}
    \label{eq:short-pr2} \mathbb{E} [\tilde{F} \mid \mathcal{F}_I] =
    \frac{1}{2} \mathbb{E} [D^2_{x, x} F] I_2 (\mathbf{1}_I^{\otimes
    2}) + \frac{1}{6} \mathbb{E} [D^3_{x, x, x} F] I_3
    (\mathbf{1}_I^{\otimes 3}) + O_{L^2} (\varepsilon^2),
  \end{equation}
  uniformly in $x$.

  To identify the contributions of the second and third chaoses, let $a \in
  \mathbb{R}$. By the Cameron--Martin formula,
  \begin{align*}
    \mathbb{E} \left[ H_{t, R} (x) \exp \left( a \eta (\mathbf{1}_I)
    - \frac{a^2}{2} |I| \right) \right] & =\mathbb{E} [\sup_{y \in I} \{B (y)
    - B (x) + a (y - x) +\mathcal{L}(0, y ; t, x)\}]\\
    & \qquad -\mathbb{E} [\sup_{y \in I} \{B (y) - B (x) +\mathcal{L}(0, y ;
    t, x)\}],
  \end{align*}
  since shifting $\eta$ by $a \mathbf{1}_I$ amounts to shifting $B
  (y) - B (x)$ by $a (y - x)$, for all $y \in I$. We first remove the
  restriction to $I$ in the two suprema. Indeed, by
  \eqref{eq:short-localization} and its extension to tilted initial
  conditions, replacing $I$ by $\mathbb{R}$ in both suprema costs at most
  \[ O_{a, m} (t^{1 / 3} R^{- m}) = O_{a, m} (t^{1 / 3 + m / 15}) \]
  for every $m > 0$, since $R = t^{- 1 / 15}$. To compute the difference of
  the two expectations with supremum over $\mathbb{R}$, set
  \[ \mathcal{A} (y) \coloneqq \mathcal{L} (0, y ; t, x) + \frac{(y - x)^2}{4
     t}, \]
  which in our normalization is stationary in $y$ by
  \cite[Lemma~10.2]{Dauvergne2022}. Completing the square and translating
  $y$, we obtain
  \begin{align*}
    & \sup_{y \in \mathbb{R}} \{B (y) - B (x) + a (y - x) +\mathcal{L}(0, y ;
    t, x)\}\\
    & \quad = a^2 t + \sup_{y \in \mathbb{R}} \left\{ B (y) - B (x)
    +\mathcal{A}(y) - \frac{(y - x - 2 at)^2}{4 t} \right\}\\
    & \quad = a^2 t + B (x + 2 at) - B (x)\\
    & \qquad + \sup_{y \in \mathbb{R}} \left\{ B (y + 2 at) - B (x + 2 at)
    +\mathcal{A}(y + 2 at) - \frac{(y - x)^2}{4 t} \right\} .
  \end{align*}

  By stationarity of Brownian increments and of $\mathcal{A}$, together with
  their independence, the last supremum has the same law as
  \[ \sup_{y \in \mathbb{R}} \{B (y) - B (x) +\mathcal{L}(0, y ; t, x)\} . \]
  Since $\mathbb{E} [B (x + 2 at) - B (x)] = 0$, taking expectations gives
  \[ \mathbb{E} \left[ H_{t, R} (x) \exp \left( a \eta (\mathbf{1}_I)
     - \frac{a^2}{2} |I| \right) \right] = a^2 t + o (t^{4 / 3}) . \]
  Since the remaining chaoses of the exponential have $L^2$ norm $O_a
  (\varepsilon^2)$, expanding the Wick exponential up to order three gives
  \[ \sum_{n = 1}^3 \frac{a^n}{n!} \mathbb{E} [H_{t, R} (x) I_n
     (\mathbf{1}_I^{\otimes n})] = a^2 t + o (t^{4 / 3}), \]
  so by comparing coefficients
  \begin{align*}
    \frac{1}{2} \mathbb{E} [H_{t, R} (x) I_2 (\mathbf{1}_I^{\otimes
    2})] & = t + o (t^{4 / 3}),\\
    \mathbb{E} [H_{t, R} (x) I_3 (\mathbf{1}_I^{\otimes 3})] & = o
    (t^{4 / 3}) .
  \end{align*}

  Combining these with \eqref{eq:short-pr1} and \eqref{eq:short-pr2} and using
  \eqref{eq:short-localization} once more, we obtain
  \[ \mathbb{E} [\tilde{F} H_t (x)] = t\mathbb{E} [D^2_{x, x} F] + o (t^{4 /
     3}) \]
  uniformly in $x$. Integrating against $- f'$ proves \eqref{eq:short-first}.

  \noindent\emph{The second moment.} We claim that for $F \in
  \mathcal{C}$,
  \begin{equation}
    \label{eq:short-second} \mathbb{E} [F \Delta_t (f) \Delta_t (g)] =
    c_{\mathrm{KPZ}} t^{4 / 3} \mathbb{E} [F] \langle f', g' \rangle_{L^2
    (\mathbb{R})} + o (t^{4 / 3}) .
  \end{equation}
  We have already proved this for $F = 1$. To reduce the general case to this
  one, we show that the rescaled increments are asymptotically independent of
  any fixed finite-dimensional projection of the initial white noise.

  For $g \in C_c^{\infty} (\mathbb{R})$ we have by the Malliavin derivative
  formula \cite[Lemma~3]{Pimentel2022},
  \begin{align*}
    t^{- 2 / 3} D_g \Delta_t (f) & = - t^{- 2 / 3} \int_{\mathbb{R}} f' (x)
    \int_x^{z_t (x)} g (y) \mathd y \mathd x\\
    & = - \int_{\mathbb{R}} f' (x) g (x) \frac{z_t (x) - x}{t^{2 / 3}} \mathd
    x + O_{L^2} (t^{2 / 3}) .
  \end{align*}

  Here we used that by spatial stationarity and scaling of the directed
  landscape \cite[Lemma~10.2]{Dauvergne2022}, together with stationarity and
  scaling of Brownian increments, the process $x \mapsto z_t (x) - x$ is
  stationary and
  \begin{equation}
    \label{eq:maximizer-scaling} (z_t (x) - x)_{x \in \mathbb{R}}
    \overset{(d)}{=} t^{2 / 3} (z_1 (t^{- 2 / 3} x) - t^{- 2 / 3} x)_{x \in
    \mathbb{R}},
  \end{equation}
  and in particular, $z_t (x) - x \overset{(d)}{=} t^{2 / 3} z_1 (0)$, and
  that $z_1 (0)$ has finite moments of any order. The stationary process $x
  \mapsto z_1 (x) - x$ is centered and mixing, since it is a translation
  covariant functional of the white noise and the independent directed
  landscape, which is mixing under spatial translations by
  \cite[Proposition~3.3]{Himwich2025}. Thus, for $x \neq y$ we get
  \[ \mathbb{E} \left[ \frac{z_t (x) - x}{t^{2 / 3}} \frac{z_t (y) - y}{t^{2 /
     3}} \right] = \operatorname{Cov} \left( \frac{z_t (x) - x}{t^{2 / 3}}, \frac{z_t
     (y) - y}{t^{2 / 3}} \right) \longrightarrow 0, \]
  as $t \rightarrow 0$. Expanding the square and applying dominated
  convergence gives
  \[ \|D_g \Delta_t (f)\|_{L^2} = o (t^{2 / 3}) . \]
  Let $\mathcal{X}$ be a finite-dimensional subspace of $C_c^{\infty}
  (\mathbb{R})$ with $L^2 (\mathbb{R})$-orthonormal basis $g_1, \ldots, g_k$,
  and let $\mathcal{G}= \sigma (\mathcal{L}, \eta (g) : g \in
  \mathcal{X}^{\perp})$. By the Gaussian Poincar{\'e} inequality in the
  coordinates $\eta (g_1), \ldots, \eta (g_k)$,
  \begin{equation}
    \label{eq:short-independence} \| \Delta_t (f) -\mathbb{E}[\Delta_t (f)
    \mid \mathcal{G}]\|_{L^2}^2 \leqslant \sum_{j = 1}^k \|D_{g_j} \Delta_t
    (f)\|_{L^2}^2 = o (t^{4 / 3}) .
  \end{equation}
  Taking $\mathcal{X}$ to contain the test functions defining $F$, we may
  therefore replace both increments in \eqref{eq:short-second} by their
  conditional expectations at a cost of $o (t^{4 / 3})$, by Cauchy--Schwarz
  and boundedness of $F$. Since $\mathcal{G}$ is independent of $F$, this
  proves the claim.

  \noindent\emph{Conclusion.} Write $\Phi (u) = \varphi (u (f_1), \ldots,
  u (f_d))$ and identify the derivatives of $\varphi$ with the corresponding
  cylinder functions. By \eqref{eq:short-linear} we have $\| \Delta_t
  (f)\|_{L^2} \lesssim_f t^{2 / 3}$ and by \eqref{eq:short-localization}, $\|
  \Delta_t (f)\|_{L^6} \lesssim_f t^{1 / 3}$, so that by H{\"o}lder's
  inequality with $p = 4 / 3$ and $p' = 4$:
  \[ \mathbb{E} [| \Delta_t (f) |^3] \leqslant \| \Delta_t (f)\|_{L^2}^{3 / 2}
     \| \Delta_t (f)\|_{L^6}^{3 / 2} \lesssim_f t^{3 / 2} . \]
  Taylor's formula therefore gives
  \[ \langle \Psi, P_t \Phi - \Phi \rangle = \sum_i \mathbb{E} [\Psi
     \partial_i \varphi \Delta_t (f_i)] + \frac{1}{2} \sum_{i, j} \mathbb{E}
     [\Psi \partial_{ij} \varphi \Delta_t (f_i) \Delta_t (f_j)] + o (t^{4 /
     3}) . \]
  Applying \eqref{eq:short-first} and \eqref{eq:short-second}, the coefficient
  of $t$ is
  \[ - \sum_i \int_{\mathbb{R}} f_i' (x) \mathbb{E} [D^2_{x, x} (\Psi
     \partial_i \varphi)] \mathd x = \langle \Psi, G \Phi \rangle, \]
  where the equality follows by two Gaussian integrations by parts in the Wick
  regularization $G_{\varepsilon}$ and passage to the limit. The coefficient
  of $c_{\mathrm{KPZ}} t^{4 / 3} / 2$ is
  \begin{align*}
    & - \sum_i \int_{\mathbb{R}} f_i' (x) \mathbb{E} [\partial_x D_x (\Psi
    \partial_i \varphi)] \mathd x + \sum_{i, j} \mathbb{E} [\Psi \partial_{ij}
    \varphi] \langle f_i', f_j' \rangle_{L^2 (\mathbb{R})}\\
    & \quad = - \int_{\mathbb{R}} \mathbb{E} [\partial_x D_x \Psi \partial_x
    D_x \Phi] \mathd x = \langle \Psi, L_0 \Phi \rangle,
  \end{align*}
  where the terms involving $\partial_{ij} \varphi$ cancel by the product
  rule. This concludes the proof.
\end{proof}

\begin{corollary}
  \label{cor:short-time-generator}
  Let $\Phi \in \mathcal{C}$ and set
  \[ \mathcal{E}_0 (\Phi) = \|(- L_0)^{1 / 2} \Phi \|_2^2 = \int_{\mathbb{R}}
     \mathbb{E} [| \partial_x D_x \Phi |^2] \mathd x. \]
  Then
  \begin{align*}
    (2^{1 / 3} - 1)^2 c_{\mathrm{KPZ}} \mathcal{E}_0 (\Phi) & \leqslant
    \liminf_{t \downarrow 0} \frac{\|P_t \Phi - \Phi \|_2^2}{t^{4 / 3}}
    \leqslant \limsup_{t \downarrow 0} \frac{\|P_t \Phi - \Phi \|_2^2}{t^{4 /
    3}} \leqslant c_{\mathrm{KPZ}} \mathcal{E}_0 (\Phi) .
  \end{align*}

  The same estimates hold for the adjoint semigroup. In particular, for every
  nonconstant $\Phi \in \mathcal{C}$,
  \[ \|P_t \Phi - \Phi \|_2 \simeq_{\Phi} t^{2 / 3} \simeq_{\Phi} \|P_t^{\ast}
     \Phi - \Phi \|_2 \]
  as $t \downarrow 0$, and consequently $D (L) \cap \mathcal{C}= D (L^{\ast})
  \cap \mathcal{C}=\mathbb{R}$ consists only of constants.
\end{corollary}

\begin{proof}
  By Theorem~\ref{thm:short-time-expansion} and skew-symmetry of $G$,
  \[ \langle \Phi, (P_t - I) \Phi \rangle = - \frac{c_{\mathrm{KPZ}}}{2} t^{4
     / 3} \mathcal{E}_0 (\Phi) + o (t^{4 / 3}) . \]
  Consequently, by contractivity,
  \begin{align*}
    \|P_t \Phi - \Phi \|_2^2 & \leqslant 2 \langle \Phi, (I - P_t) \Phi
    \rangle\\
    & = c_{\mathrm{KPZ}} t^{4 / 3} \mathcal{E}_0 (\Phi) + o (t^{4 / 3}),
  \end{align*}
  and similarly for $P_t^{\ast}$. On the other hand, by the semigroup
  property,
  \begin{align*}
    \langle (P_t^{\ast} - I) \Phi, (P_t - I) \Phi \rangle & = \langle \Phi,
    (P_{2 t} - 2 P_t + I) \Phi \rangle\\
    & = - (2^{1 / 3} - 1) c_{\mathrm{KPZ}} t^{4 / 3} \mathcal{E}_0 (\Phi) + o
    (t^{4 / 3}) .
  \end{align*}

  The lower bounds therefore follow by the Cauchy--Schwarz inequality and the
  upper bounds just established. Since $\mathcal{E}_0 (\Phi) > 0$ for every
  nonconstant $\Phi \in \mathcal{C}$, the remaining assertions follow from the
  definition of the infinitesimal generator.
\end{proof}

By \eqref{eq:short-second} the increments of the slope, tested against smooth
functions, are of order $t^{2 / 3}$ in $L^2$. We now identify the limiting
process on this scale.

\begin{theorem}[Fractional Brownian fluctuations]
  \label{thm:short-fbm}
  Let $\mathcal{B}$ be a cylindrical fractional Brownian
  motion on $L^2 (\mathbb{R})$ with Hurst parameter $2 / 3$, independent of
  $\eta =\mathfrak{u}_0$. Thus $\mathcal{B}$ is a centered Gaussian family
  with covariance
  \[ \mathbb{E} [\mathcal{B}_t (f)\mathcal{B}_s (g)] = \tfrac{1}{2} (t^{4 / 3}
     + s^{4 / 3} - |t - s|^{4 / 3}) \langle f, g \rangle_{L^2 (\mathbb{R})} .
  \]
  Let $T > 0$, $0 < \alpha < 2 / 3$ and $f_1, \ldots, f_d \in C_c^{\infty}
  (\mathbb{R})$. Then, as $\varepsilon \downarrow 0$,
  \[ (\varepsilon^{- 2 / 3} (\mathfrak{u}_{\varepsilon t} -\mathfrak{u}_0)
     (f_i))_{i = 1}^d \Longrightarrow \sqrt{c_{\mathrm{KPZ}}} \,
     (\mathcal{B}_t (f_i'))_{i = 1}^d \]
  in $C^{\alpha} ([0, T], \mathbb{R}^d)$. The convergence is stable with
  respect to $\sigma (\eta)$, i.e. it holds jointly with every bounded $\sigma
  (\eta)$-measurable random variable.
\end{theorem}

\begin{proof}
  We use the notation of the proof of Theorem~\ref{thm:short-time-expansion}
  and write
  \[ X_t^{\varepsilon} (f) \coloneqq \varepsilon^{- 2 / 3} \Delta_{\varepsilon
     t} (f) . \]
  By stationarity, for $0 \leqslant s \leqslant t$,
  \[ \mathbb{E} [\Delta_t (f) \Delta_s (g)] =\mathbb{E} [\eta (g) (\Delta_{t -
     s} (f) - \Delta_t (f))] -\mathbb{E} [\eta (f) \Delta_s (g)] . \]
  Consequently, by \eqref{eq:short-linear},
  \[ \lim_{\varepsilon \downarrow 0} \mathbb{E} [X_t^{\varepsilon} (f)
     X_s^{\varepsilon} (g)] = \frac{c_{\mathrm{KPZ}}}{2} (t^{4 / 3} + s^{4 /
     3} - |t - s|^{4 / 3}) \langle f', g' \rangle_{L^2 (\mathbb{R})}, \]
  that is, the covariance converges to that of $\sqrt{c_{\mathrm{KPZ}}}
  \mathcal{B}$.

  \noindent\emph{Gaussianity of the limit points.} By scaling of the
  directed landscape \cite[Lemma~10.2(5)]{Dauvergne2022} and Brownian
  scaling, we have $H_{\varepsilon t} (\varepsilon^{2 / 3} x)
  \overset{(d)}{=} \varepsilon^{1 / 3} H_t (x)$ jointly in $t, x$, and
  therefore by a change of variables
  \begin{equation}
    \label{eq:short-spatial-average} X_t^{\varepsilon} (f) \overset{(d)}{=} -
    \varepsilon^{1 / 3} \int_{\mathbb{R}} f' (\varepsilon^{2 / 3} x) H_t (x)
    \mathd x,
  \end{equation}
  jointly in $t$ and $f$. Thus it suffices to prove a central limit theorem
  for spatial averages of the height increments.

  Writing $\mathrm{cum}$ for the joint cumulant, we claim that for $k
  \geqslant 2$, $m > 0$ and $t_1, \ldots, t_k \in [0, T]$,
  \begin{equation}
    \label{eq:short-cumulant} | \mathrm{cum} (H_{t_1} (x_1), \ldots, H_{t_k}
    (x_k)) | \lesssim_{k, m, T} (1 + \max_{i, j} |x_i - x_j |)^{- m} .
  \end{equation}
  Indeed, assume that $x_1 \leqslant \ldots \leqslant x_k$ and split the
  points at a largest gap $R = x_{j + 1} - x_j \geqslant (x_k - x_1) / (k -
  1)$. By \eqref{eq:short-localization} and the moment-cumulant formula, the
  joint cumulant is uniformly bounded in $x_1, \ldots, x_k$ and $t_1, \ldots,
  t_k \in [0, T]$. Since $x_k - x_1 \leqslant (k - 1) R$, it therefore
  suffices to consider $R \geqslant 4 T^{2 / 3} \vee 1$. By
  \eqref{eq:short-localization} and the moment-cumulant formula, replacing
  each $H_{t_i} (x_i)$ by $H_{t_i, R / (4 T^{2 / 3})} (x_i)$ costs at most
  $O_{k, m, T} (R^{- m})$ in every joint moment of a subcollection and hence
  also in the joint cumulant. It therefore suffices to prove the bound for the
  localized variables.

  Let $F_-$ and $F_+$ be products of $H_{t_i, R / (4 T^{2 / 3})} (x_i)$
  (allowing omissions and repetitions) for $i \leqslant j$ or $i \geqslant j +
  1$, respectively, that is $F_-$ and $F_+$ depend on the localized variables
  to the left and right of the largest gap, respectively. Since $F_-$ and
  $F_+$ depend on disjoint restrictions of the initial white noise, which is
  independent of $\mathcal{L}$, they are conditionally independent given
  $\mathcal{L}$. Thus $\mathbb{E} [F_- F_+] =\mathbb{E} [\mathbb{E}[F_- \mid
  \mathcal{L}]\mathbb{E}[F_+ \mid \mathcal{L}]]$, and therefore
  \[ | \mathrm{Cov} (F_-, F_+) | = | \mathrm{Cov} (\mathbb{E}[F_- \mid
     \mathcal{L}], \mathbb{E}[F_+ \mid \mathcal{L}]) | \lesssim_T e^{- c_T
     R^3} \|F_- \|_{L^4} \|F_+ \|_{L^4} \lesssim_{k, T} e^{- c_T R^3}, \]
  by \cite[Proposition~3.3]{Himwich2025} and scaling, since the two
  conditional expectations depend on restrictions of the landscape separated
  in space by at least $R / 2$.

  Consequently, replacing $(H_{t_i, R / (4 T^{2 / 3})} (x_i))_{i = j + 1,
  \ldots, k}$ by an independent copy costs at most $O_{k, T} (e^{- c_T R^3})$
  in each joint moment of a subcollection, since this amounts to replacing
  $\mathbb{E} [F_- F_+]$ by $\mathbb{E} [F_-] \mathbb{E} [F_+]$. Since all
  moments are uniformly bounded, the same estimate holds for the joint
  cumulant by the moment-cumulant formula. But the joint cumulant vanishes for
  two independent groups, which proves \eqref{eq:short-cumulant}.

  Combining \eqref{eq:short-spatial-average} and \eqref{eq:short-cumulant}, we
  obtain for fixed test functions and $m > k - 1$,
  \begin{align*}
    | \mathrm{cum} (X_{t_1}^{\varepsilon} (f_1), \ldots, X_{t_k}^{\varepsilon}
    (f_k)) | & \lesssim \varepsilon^{k / 3} \int_{\mathbb{R}^k}
    \frac{\prod_{i = 1}^k |f_i' (\varepsilon^{2 / 3} x_i) |}{(1 + \max_{i, j}
    |x_i - x_j |)^m} \mathd x_1 \cdots \mathd x_k\\
    & \lesssim \varepsilon^{k / 3} \int_{\mathbb{R}} |f_1' (\varepsilon^{2 /
    3} x_1) | \mathd x_1 \int_{\mathbb{R}^{k - 1}} \frac{\mathd y}{(1 +
    \max_i | y_i |)^m} \lesssim \varepsilon^{(k - 2) / 3},
  \end{align*}
  where we used the change of variables $y = (x_2 - x_1, \ldots, x_k - x_1)$
  and bounded $f_2', \ldots, f_k'$ in $L^{\infty}$. Thus all cumulants of
  order $k \geqslant 3$ vanish in the limit. Together with the convergence of
  the covariances this gives convergence of the finite-dimensional
  distributions by the method of moments.

  \noindent\emph{Tightness.} By the cumulant bounds at time $1$ and the
  moment-cumulant formula, we have $\sup_{0 < \varepsilon \leqslant 1}
  \|X_1^{\varepsilon} (f)\|_{L^p} < \infty$ for all $p \in [1, \infty)$. Hence
  by stationarity, for $\varepsilon T \leqslant 1$ and $0 \leqslant s < t
  \leqslant T$,
  \[ \|X_t^{\varepsilon} (f) - X_s^{\varepsilon} (f)\|_{L^p} = (t - s)^{2 / 3}
     \|X_1^{\varepsilon (t - s)} (f)\|_{L^p} \lesssim_{p, f} (t - s)^{2 / 3} .
  \]
  Choosing $p$ and $\beta$ such that $\alpha < \beta < 2 / 3 - 1 / p$,
  Kolmogorov's criterion and the compact embedding of $C^{\beta}$ into
  $C^{\alpha}$ give tightness in $C^{\alpha}$. Here we may work throughout in
  the separable closure of the smooth functions in $C^{\alpha}$.

  \noindent\emph{Stable convergence.} Let $\mathcal{X}$ and $\mathcal{G}$
  be as in \eqref{eq:short-independence}. For every fixed $t$ and $f$ we have
  by \eqref{eq:short-independence}
  \[ \|X_t^{\varepsilon} (f) -\mathbb{E}[X_t^{\varepsilon} (f) \mid
     \mathcal{G}]\|_{L^2} \longrightarrow 0. \]
  Since the conditional expectations are independent of $\eta
  |_{\mathcal{X}}$, the finite-dimensional convergence holds jointly with
  every bounded function of $\eta |_{\mathcal{X}}$, with independence in the
  limit. By tightness this extends to convergence in $C^{\alpha}$.
  Approximating bounded $\sigma (\eta)$-measurable random variables in $L^1$
  by bounded cylinder functions concludes the proof.
\end{proof}

\begin{remark}
  For $\Phi (u) = \varphi (u (f_1), \ldots, u (f_d)) \in \mathcal{C}$ we
  obtain in the same topology, again stably with respect to $\sigma (\eta)$,
  \[ \varepsilon^{- 2 / 3} (\Phi (\mathfrak{u}_{\varepsilon t}) - \Phi (\eta))
     \Longrightarrow \sqrt{c_{\mathrm{KPZ}}} \, \mathcal{B}_t
     (\partial_x D_x \Phi (\eta)) . \]
  Indeed, writing $X^{\varepsilon} (f) = (X^{\varepsilon} (f_i))_{i = 1}^d$
  and $\eta (f) = (\eta (f_i))_{i = 1}^d$, we have
  \[ \| \varepsilon^{- 2 / 3} (\varphi (\eta (f) + \varepsilon^{2 / 3}
     X^{\varepsilon} (f)) - \varphi (\eta (f))) - \nabla \varphi (\eta (f))
     \cdot X^{\varepsilon} (f) \|_{C^{\alpha}} \lesssim_{\varphi}
     \varepsilon^{2 / 3} \|X^{\varepsilon} (f) \|_{C^{\alpha}}^2 . \]
  The right hand side tends to zero in probability by tightness. The claim now
  follows from the stable convergence in Theorem~\ref{thm:short-fbm}, since
  $\partial_x D_x \Phi (\eta) = \sum_i \partial_i \varphi (\eta (f)) f_i'
  (x)$. Conditionally on $\eta$ the limit is a fractional Brownian motion with
  variance at time one given by
  \[ c_{\mathrm{KPZ}} \int_{\mathbb{R}} | \partial_x D_x \Phi (\eta) |^2
     \mathd x. \]
  Averaging over $\eta$ gives $- c_{\mathrm{KPZ}} \langle \Phi, L_0 \Phi
  \rangle$, in agreement with Theorem~\ref{thm:short-time-expansion}.
\end{remark}

\appendix
\section{Auxiliary results}

\subsection{Correlation inequalities on Wiener space}

Here we prove a conditional version of Harris's inequality on Wiener space,
which we use both for the mixed Dirichlet form estimate and for the selection
of the generator.

For a Borel set $I \subseteq \mathbb{R}$ we denote by
\[ \mathcal{F}_I \coloneqq \sigma (u (f) : f \in L^2 (\mathbb{R}),
   \, f = 0 \text{ a.e. on } I^c) \]
the $\sigma$-algebra generated by the white noise on $I$.

\begin{lemma}[Conditional Harris's inequality]
  \label{lem:Harris}
  Let $I = [a, b] \subseteq \mathbb{R}$ with $a \leqslant b$
  and let $F, H$ be nonnegative measurable functionals of the white noise $u$.
  Assume that
  \[ F (u + g') \leqslant F (u), \qquad H (u + g') \geqslant H (u) \]
  almost surely for every fixed nonnegative $g \in C_c^{\infty} (\mathbb{R})$
  vanishing on a neighbourhood of $I$. Then almost surely
  \[ \mathbb{E} [FH \mid \mathcal{F}_I] \leqslant \mathbb{E} [F \mid
     \mathcal{F}_I] \mathbb{E} [H \mid \mathcal{F}_I] . \]
  In particular, for $I = \{y\}$ we have
  \[ \mathbb{E} [FH] \leqslant \mathbb{E} [F] \mathbb{E} [H] . \]
\end{lemma}

\begin{proof}
  By truncation and monotone convergence we may assume that $F$ and $H$ are
  bounded. First note that the monotonicity assumption extends to shifts by
  positive multiples of
  \[ \mathbf{1}_{[c, d]}, \qquad b < c < d, \qquad \text{and} \qquad -
     \mathbf{1}_{[c, d]}, \qquad c < d < a. \]
  Indeed, these functions are the derivatives of nonnegative piecewise linear
  functions vanishing on a neighbourhood of $I$, and in the first case can be
  approximated in $L^2$ by $g_n' = \mathbf{1}_{[c, d]} - \frac{d - c}{n}
  \mathbf{1}_{[d, d + n]}$ with nonnegative $(g_n)_n \subset \operatorname{Lip}
  (\mathbb{R})$, which can be brought to $C^{\infty}_c (\mathbb{R})$ by
  smoothing, and similarly in the second case. Then we use that Gaussian
  translations are continuous in probability. By another $L^2$ approximation
  we can also allow $c = b$ in the first case and $d = a$ in the second case.

  Let $J_1, \ldots, J_n$ be disjoint bounded intervals in $\mathbb{R}
  \setminus I$ and set
  \[ e_i = \frac{\mathbf{1}_{J_i}}{\sqrt{|J_i |}} (\mathbf{1}_{J_i
     \subseteq (b, \infty)} - \mathbf{1}_{J_i \subseteq (- \infty, a)}),
     \qquad X_i = u (e_i) . \]
  By orthogonality, we have the decomposition
  \[ u = u|_I + \sum_{i = 1}^n X_i e_i + v, \]
  where $u|_I, X_1, \ldots, X_n, v$ are independent. Consequently, writing
  $\mathcal{G}_n = \sigma (u|_I, X_1, \ldots, X_n)$, we have,
  \[ \mathbb{E} [F \mid \mathcal{G}_n] = f (u|_I, X), \qquad f (w, x)
     =\mathbb{E}_v \left[ F \left( w + \sum_{i = 1}^n x_i e_i + v \right)
     \right] . \]
  Since $F (u + \delta e_i) \leqslant F (u)$ almost surely for every $\delta >
  0$, integrating out $v$ gives
  \[ f (w, x + \delta \varepsilon_i) \leqslant f (w, x) \]
  for almost all $(w, x)$, where $\varepsilon_i$ denotes the $i$-th standard
  basis vector of $\mathbb{R}^n$. By Fubini's theorem this inequality holds
  for almost every ordered pair of values of the $i$-th coordinate, with the
  remaining coordinates fixed almost everywhere. Similarly, the conditional
  expectation of $H$ is increasing in every coordinate.

  Recall that for independent real random variables $X_1, \ldots, X_n$ and
  bounded coordinatewise decreasing and increasing functions $f$ and $g$,
  respectively, Harris's inequality (see e.g. Lemma~5.20 and Exercise~5.18 in
  \cite{Biskup2020}) gives
  \[ \mathbb{E} [f (X) g (X)] \leqslant \mathbb{E} [f (X)] \mathbb{E} [g (X)]
     . \]
  Applying this inequality conditionally on $\mathcal{F}_I = \sigma (u|_I)$,
  we obtain
  \[ \mathbb{E} [\mathbb{E}[F \mid \mathcal{G}_n]\mathbb{E}[H \mid
     \mathcal{G}_n] \mid \mathcal{F}_I] \leqslant \mathbb{E} [F \mid
     \mathcal{F}_I] \, \mathbb{E} [H \mid \mathcal{F}_I] . \]
  Now consider a sequence of finite interval partitions of $[a - n, a) \cup
  (b, b + n]$ with mesh size $2^{- n}$, each refining the previous one on its
  domain. Denoting the corresponding $\sigma$-fields by $\mathcal{G}_n$, we
  have $\mathcal{G}_n \uparrow \sigma (u)$, since the associated step
  functions are dense in $L^2 (\mathbb{R} \setminus I)$. By martingale
  convergence,
  \[ \mathbb{E} [F \mid \mathcal{G}_n] \to F, \qquad \mathbb{E} [H \mid
     \mathcal{G}_n] \to H \]
  in $L^2$, and therefore
  \[ \mathbb{E} [\mathbb{E}[F \mid \mathcal{G}_n]\mathbb{E}[H \mid
     \mathcal{G}_n] \mid \mathcal{F}_I] \to \mathbb{E} [FH \mid \mathcal{F}_I]
  \]
  in $L^1$, which concludes the proof.
\end{proof}

If we assume more on $H$, we can get rid of the conditioning:

\begin{lemma}[Quantitative Harris's inequality]
  \label{lem:quantitative-Harris}
  Let $I = [a, b] \subseteq \mathbb{R}$ with $a
  \leqslant b$ and let $F, H$ be bounded nonnegative functionals of the white
  noise satisfying the assumptions of Lemma~\ref{lem:Harris}. Assume moreover
  that
  \[ H (u + f) \leqslant e^{\varepsilon \|f\|_{L^2}} H (u) \]
  almost surely for every $f \in L^2 (\mathbb{R})$ supported in $I$. Then
  there exists a universal constant $C > 0$ such that for all sufficiently
  small $\varepsilon > 0$,
  \[ \mathbb{E} [F H] \leqslant \mathbb{E} [H] (\mathbb{E}[F] + C \varepsilon
     \|F\|_{L^{4 / 3} (\mu)}) . \]
\end{lemma}

\begin{proof}
  Let $Y =\mathbb{E} [H \mid \mathcal{F}_I]$. By independence of the white
  noise on $I$ and $I^c$, for every $f \in L^2 (\mathbb{R})$ we have
  \[ Y (u + f) =\mathbb{E} [H (u + \mathbf{1}_I f) \mid \mathcal{F}_I]
     \leqslant e^{\varepsilon \|f\|_{L^2}} Y (u) . \]
  Applying the same estimate with $- f$ at $u + f$ and using the
  Cameron--Martin theorem, we obtain for $\delta > 0$
  \[ \left| \frac{Y (u + \delta f) - Y (u)}{\delta} \right| \leqslant
     \frac{e^{\delta \varepsilon \|f\|_{L^2}} - 1}{\delta} Y (u) . \]
  Consequently, by the Cameron--Martin formula, as in the proof of
  Lemma~\ref{lem:malliavin-BV-bound}, for every $\Psi \in \mathcal{P}$ we have
  \begin{align*}
    |\mathbb{E}[Y (u (f) \Psi - D_f \Psi)] | & = \left| \lim_{\delta
    \downarrow 0} \mathbb{E} \left[ \Psi (u) \frac{Y (u + \delta f) - Y
    (u)}{\delta} \right] \right| \leqslant \varepsilon \|f\|_{L^2} \mathbb{E}
    [| \Psi |Y] .
  \end{align*}

  Thus the weak directional derivative $D_f Y$ exists and satisfies almost
  surely
  \[ |D_f Y| \leqslant \varepsilon \|f\|_{L^2} Y \in L^{\infty} (\mu) . \]
  Taking a countable dense rational vector subspace of $L^2 (\mathbb{R})$ and
  applying the Riesz representation theorem, we conclude that $Y \in
  \mathbb{D}^{1, 2}$ with
  \[ \|DY\|_{L^2 (\mathbb{R})} \leqslant \varepsilon Y. \]
  By the Gaussian Poincar{\'e} inequality in $L^4$ (which follows by applying
  the usual $L^2$ Gaussian Poincar{\'e} inequality to $Y$ and $(Y
  -\mathbb{E}[Y])^2$, see also \cite{Linares2024}),
  \[ \|Y -\mathbb{E}[Y]\|_{L^4} \lesssim \| \|DY\|_{L^2 (\mathbb{R})} \|_{L^4}
     \leqslant \varepsilon \|Y\|_{L^4} . \]
  For sufficiently small $\varepsilon$ we can bound $\|Y\|_{L^4} \leqslant
  \mathbb{E} [Y] + \|Y -\mathbb{E}[Y]\|_{L^4}$ and then absorb $\|Y
  -\mathbb{E}[Y]\|_{L^4}$ on the left hand side, to obtain
  \[ \|Y -\mathbb{E}[Y]\|_4 \lesssim \varepsilon \mathbb{E} [Y] . \]
  Therefore, by Lemma~\ref{lem:Harris} and H{\"o}lder's inequality,
  \begin{align*}
    \mathbb{E} [F H] & \leqslant \mathbb{E} [F Y]\\
    & \leqslant \mathbb{E} [F] \mathbb{E} [Y] + \|F\|_{4 / 3} \|Y
    -\mathbb{E}[Y]\|_4\\
    & \leqslant \mathbb{E} [H] (\mathbb{E}[F] + C \varepsilon \|F\|_{4 / 3}),
  \end{align*}
  which concludes the proof.
\end{proof}

\subsection{Regularity estimates on Wiener space}

Here we derive a bound in $\mathcal{H}^s_0$ norms that can be obtained by
controlling $[\cdot]_{\mathrm{BV}}$. We start by an auxiliary lemma which
illustrates how to use $[\cdot]_{\mathrm{BV}}$. We write $\mathcal{M}
(\mathbb{R})$ for the space of finite signed Borel measures on $\mathbb{R}$,
equipped with the total variation norm
\[ \|m\|_{\mathcal{M} (\mathbb{R})} \coloneqq |m| (\mathbb{R}) =
   \sup_{\substack{
     g \in C_c^{\infty} (\mathbb{R})\\
     \|g\|_{\infty} \leqslant 1
   }} \left| \int_{\mathbb{R}} g (x) m (\mathd x) \right| . \]
\begin{definition}
  For $F \in L^2 (\mu)$ and $f \in L^2 (\mathbb{R})$ we say that $D_f F \in
  L^2 (\mu)$ is the weak directional derivative of $F$ in direction $f$ if
  \begin{equation}
    \label{eq:selection-ibp} \mathbb{E} [\Psi D_f F] =\mathbb{E} [F (u (f)
    \Psi - D_f \Psi)], \qquad \Psi \in \mathcal{C} \cup \mathcal{P}.
  \end{equation}
  We use the convention that $\|D_f F\|_{L^{\infty} (\mu)} = \infty$ if the
  weak directional derivative does not exist.

  In particular, for $g \in C_c^{\infty} (\mathbb{R})$ we interpret $D_{g'} F$
  as the weak directional derivative with respect to the height and write
  \begin{equation}
    \langle - \partial_x DF, g \rangle \coloneqq D_{g'} F.
  \end{equation}
\end{definition}

\begin{lemma}
  \label{lem:malliavin-BV-bound}
  For every $F \in L^2 (\mu)$ we have
  \[ [F]_{\mathrm{BV}} = \sup_{0 \neq g \in C_c^{\infty} (\mathbb{R})}
     \frac{\|D_{g'} F\|_{L^{\infty} (\mu)}}{\|g\|_{\infty}} . \]
  If this quantity is finite, then $- \partial_x DF$ is a random finite signed
  measure on $\mathbb{R}$ and
  \[ [F]_{\mathrm{BV}} = \| \|- \partial_x D F\|_{\mathcal{M}(\mathbb{R})}
     \|_{L^{\infty} (\mu)} . \]
\end{lemma}

\begin{proof}
  Let $g \in C_c^{\infty} (\mathbb{R})$ and $\Psi \in \mathcal{C} \cup
  \mathcal{P}$. By the Cameron--Martin formula,
  \begin{align*}
    \mathbb{E} \left[ \Psi (u) \frac{F (u + \delta g') - F (u)}{\delta}
    \right] & =\mathbb{E} \left[ F (u) \frac{\Psi (u - \delta g') e^{\delta u
    (g') - \frac{\delta^2}{2} \|g' \|_2^2} - \Psi (u)}{\delta} \right]\\
    & \longrightarrow \mathbb{E} [F (u) (u (g') \Psi - D_{g'} \Psi)]
  \end{align*}
  as $\delta \to 0$, since the difference quotient in the second line
  converges in $L^2 (\mu)$. If $[F]_{\mathrm{BV}} < \infty$, the left hand
  side is bounded in absolute value by
  \[ [F]_{\mathrm{BV}} \|g\|_{\infty} \| \Psi \|_{L^1 (\mu)} . \]
  Consequently, by duality there exists $D_{g'} F \in L^{\infty} (\mu)$
  satisfying \eqref{eq:selection-ibp} with
  \[ \|D_{g'} F\|_{L^{\infty} (\mu)} \leqslant [F]_{\mathrm{BV}}
     \|g\|_{\infty} . \]
  Conversely, suppose that $\|D_{g'} F\|_{L^{\infty} (\mu)} < \infty$ and let
  $\Psi \in \mathcal{C}$ vanish for $|u (g') |$ sufficiently large. By the
  Cameron--Martin formula and \eqref{eq:selection-ibp},
  \begin{align*}
    \partial_r \mathbb{E} [\Psi (u) F (u + r g')] & = \partial_r \mathbb{E}
    \left[ F (u) \Psi (u - r g') e^{ru (g') - \frac{r^2}{2} \|g' \|_2^2}
    \right]\\
    & =\mathbb{E} \left[ D_{g'} F (u) \Psi (u - rg') e^{ru (g') -
    \frac{r^2}{2} \|g' \|_2^2} \right]\\
    & =\mathbb{E} [\Psi (u) D_{g'} F (u + rg')],
  \end{align*}
  where the restriction on $\Psi$ ensures that $\Psi (u - r g') e^{ru (g') -
  \frac{r^2}{2} \|g' \|_2^2}$ belongs to $\mathcal{C}$. Integrating over $r
  \in [0, 1]$ gives
  \[ |\mathbb{E}[\Psi (u) (F (u + g') - F (u))] | \leqslant \| \Psi \|_{L^1
     (\mu)} \|D_{g'} F\|_{L^{\infty} (\mu)} . \]
  Applying this estimate to $\Psi_n (u) = \Psi (u) \chi (u (g') / n)$ with
  $\chi \in C^{\infty}_c (\mathbb{R})$ such that $\chi \equiv 1$ in a
  neighborhood of $0$ and letting $n \rightarrow \infty$, this extends to all
  $\Psi \in \mathcal{C}$, and therefore
  \[ \|F (\cdot + g') - F\|_{L^{\infty} (\mu)} \leqslant \|D_{g'}
     F\|_{L^{\infty} (\mu)}, \]
  which after dividing by $\| g \|_{\infty}$ and taking the supremum in $g$
  proves the converse inequality and thus the first identity.

  Finally, suppose that $[F]_{\mathrm{BV}} < \infty$. Taking a countable
  rational vector subspace of $C_c^{\infty} (\mathbb{R})$ which is dense in
  $C_0 (\mathbb{R})$ with respect to the uniform norm, we can choose a common
  exceptional null set outside of which $g \mapsto D_{g'} F$ extends to a
  bounded linear functional on $C_0 (\mathbb{R})$ with norm bounded by
  $[F]_{\mathrm{BV}}$. By the Riesz representation theorem this defines a
  random finite signed measure $- \partial_x DF$ with
  \[ \|- \partial_x DF\|_{\mathcal{M} (\mathbb{R})} \leqslant
     [F]_{\mathrm{BV}} \]
  almost surely. The reverse inequality after taking the $L^{\infty} (\mu)$
  norm follows from the first identity.
\end{proof}

We want to derive Gaussian Sobolev regularity of $F$ with $[F]_{\mathrm{BV}} <
\infty$. For this purpose, we need the following simple and essentially
classical bound\footnote{Although we did not find exactly this form in the
literature, see e.g. \cite{Bahouri2011} for related results.} for classical
Sobolev spaces.

\begin{lemma}
  \label{lem:sobolev-classical}
  Let
  \[ \Delta^{(i)}_{\delta} f (x) \coloneqq f (x + \delta e_i) - f (x) . \]
  For $s \in (0, 1)$, the $H^s (\mathbb{R}^n)$ Sobolev norm admits the
  following increment based description:
  \[ \| f \|_{H^s (\mathbb{R}^n)}^2 \lesssim_s \| f \|_{L^2 (\mathbb{R}^n)}^2
     + \sum_{i = 1}^n \int_0^1 \frac{\| \Delta^{(i)}_{\delta} f\|_{L^2
     (\mathbb{R}^n)}^2}{\delta^{1 + 2 s}} \mathd \delta, \]
  with a constant independent of $n$.
\end{lemma}

\begin{proof}
  By Plancherel's theorem it suffices to show that
  \[ (1 + |k|^2)^s \lesssim_s 1 + \sum_{i = 1}^n \int_0^1 \frac{|e^{2 \pi i
     \delta k_i} - 1|^2}{\delta^{1 + 2 s}} \mathd \delta . \]
  Since $|e^{i x} - 1| \gtrsim |x|$ for $|x| \leqslant 1$, we have
  \begin{align*}
    \int_0^1 \frac{|e^{2 \pi i \delta k_i} - 1|^2}{\delta^{1 + 2 s}} \mathd
    \delta & \gtrsim k_i^2 \int_0^{1 \wedge |2 \pi k_i |^{- 1}} \delta^{1 - 2
    s} \mathd \delta\\
    & \gtrsim_s k_i^2 (1 + k_i^2)^{s - 1} .
  \end{align*}

  The claim now follows from
  \[ (1 + |k|^2)^s = (1 + |k|^2)^{s - 1} + \sum_{i = 1}^n k_i^2 (1 + |k|^2)^{s
     - 1} \leqslant 1 + \sum_{i = 1}^n k_i^2 (1 + k_i^2)^{s - 1} . \qedhere \]
\end{proof}

\begin{lemma}
  \label{lem:BV-to-Sobolev}
  Let $F \in L^2 (\mu)$ with $[F]_{\mathrm{BV}} <
  \infty$. Then for all $s \in (0, 1 / 2)$
  \[ \|F\|_{\mathcal{H}^s_0} \lesssim_s \|F\|_{L^2 (\mu)} + [F]_{\mathrm{BV}}
     . \]
  If moreover
  \[ \mathbb{E} [| - \partial_x D F| (\mathd x)] \leqslant M \mathd x \]
  for some $M < \infty$ which is constant in $x$, then for all $s \in (0, 1)$
  there exists $C_s > 1$ such that
  \[ \|C_s^{-\mathcal{N}} F\|_{\mathcal{H}^s_0} \lesssim_s \|F\|_{L^2 (\mu)} +
     [F]_{\mathrm{BV}} + M. \]
\end{lemma}

\begin{proof}
  We have in the distributional sense
  \[ (\partial_x DF) ((y, y + \delta]) = \Delta_{\delta} D_y F, \]
  so by Lemma~\ref{lem:malliavin-BV-bound}
  \[ \| \Delta_{\delta} D_y F\|_{L^{\infty} (\mu)} \leqslant
     [F]_{\mathrm{BV}}, \]
  as well as
  \begin{align*}
    \int_{\mathbb{R}} \mathbb{E} [| \Delta_{\delta} D_y F|] \mathd y & =
    \int_{\mathbb{R}} \mathbb{E} [| (\partial_x DF) ((y, y + \delta]) |]
    \mathd y\\
    & \leqslant \int_{\mathbb{R}} \mathbb{E} \left[ \int_{\mathbb{R}}
    \mathbf{1}_{(y, y + \delta]} (z) | \partial_x D F | (\mathd z) \right]
    \mathd y\\
    & \leqslant \delta [F]_{\mathrm{BV}} .
  \end{align*}
  Writing $F = \sum_{n \geqslant 0} I_n (f_n)$ with symmetric kernels
  $(f_n)_n$, we have
  \[ \Delta_{\delta} D_y F = \sum_{n \geqslant 1} nI_{n - 1}
     ((\Delta_{\delta}^{(1)} f_n) (y, \cdot)) \]
  in $L^2 (\mu \otimes \mathd y)$. Indeed, the left hand side belongs to this
  space by the two preceding estimates, and its chaos kernels are identified
  by testing against $\varphi \in C_c^{\infty} (\mathbb{R})$ in the spatial
  variable and using \eqref{eq:selection-ibp}. Consequently, by
  Lemma~\ref{lem:sobolev-classical}, symmetry of the kernels and the chaos
  isometry,
  \begin{align*}
    \|F\|_{\mathcal{H}^s_0}^2 & = \sum_{n = 0}^{\infty} n! \| f_n \|_{H^s
    (\mathbb{R}^n)}^2\\
    & \lesssim_s \sum_{n \geqslant 0} n! \left( \| f_n \|_{L^2
    (\mathbb{R}^n)}^2 + n \int_0^1 \frac{\| \Delta_{\delta}^{(1)} f_n \|_{L^2
    (\mathbb{R}^n)}^2}{\delta^{1 + 2 s}} \mathd \delta \right)\\
    & = \| F \|_{L^2 (\mu)}^2 + \int_0^1 \delta^{- 1 - 2 s}
    \int_{\mathbb{R}} \mathbb{E} [| (\partial_x DF) ((y, y + \delta]) |^2]
    \mathd y \mathd \delta\\
    & \leqslant \| F \|_{L^2 (\mu)}^2 + \int_0^1 \delta^{- 2 s}
    [F]_{\mathrm{BV}}^2 \mathd \delta .
  \end{align*}
  Since $s < 1 / 2$, the integral on the right hand side is finite and the
  claim follows.

  Assume now additionally that $\mathbb{E} [| \partial_x DF| (\mathd x)]
  \leqslant M \mathd x$, so that
  \[ \sup_{y \in \mathbb{R}} \mathbb{E} [| \Delta_{\delta} D_y F|] \leqslant M
     \delta . \]
  Let $p \in (1, 2)$ and set $C = (p - 1)^{- 1 / 2}$. By hypercontractivity,
  \begin{align*}
    \sum_{n \geqslant 1} n!nC^{- 2 (n - 1)} \| \Delta_{\delta}^{(1)} f_n
    \|_{L^2 (\mathbb{R}^n)}^2 & = \int_{\mathbb{R}} \|C^{-\mathcal{N}}
    \Delta_{\delta} D_y F\|_{L^2 (\mu)}^2 \mathd y\\
    & \leqslant \int_{\mathbb{R}} \| \Delta_{\delta} D_y F\|_{L^p (\mu)}^2
    \mathd y\\
    & \leqslant \int_{\mathbb{R}} \| \Delta_{\delta} D_y F\|_{L^1 (\mu)}^{2 /
    p} \| \Delta_{\delta} D_y F\|_{L^{\infty} (\mu)}^{2 - 2 / p} \mathd y\\
    & \leqslant \delta [F]_{\mathrm{BV}} (M \delta)^{2 / p - 1}
    [F]_{\mathrm{BV}}^{2 - 2 / p}\\
    & \lesssim \delta^{2 / p} ([F]_{\mathrm{BV}} + M)^2 .
  \end{align*}

  Choosing $p = 2 / (1 + s)$ and integrating against $\delta^{- 1 - 2 s}
  \mathd \delta$ on $(0, 1)$ gives the second claim with
  \[ C_s = \left( \frac{1 + s}{1 - s} \right)^{1 / 2} . \qedhere \]
\end{proof}

The following approximation result is useful to extend results from
$\mathcal{C}$ to random variables with $[F]_{\mathrm{BV}} < \infty$.

\begin{lemma}
  \label{lem:BV-approximation}
  Let $F \in L^{\infty} (\mu)$ with
  $[F]_{\mathrm{BV}} < \infty$. Then there exists a sequence $(F_n)_n
  \subseteq \mathcal{C}$ converging to $F$ in $L^2 (\mu)$ and such that
  \[ \|F_n \|_{\infty} \leqslant \|F\|_{\infty}, \qquad [F_n]_{\mathrm{BV}}
     \leqslant [F]_{\mathrm{BV}}, \qquad n \in \mathbb{N}. \]
\end{lemma}

\begin{proof}
  First note that for every bounded Lipschitz function $g$ with compactly
  supported derivative we have
  \[ \|F (\cdot + g') - F\|_{\infty} \leqslant [F]_{\mathrm{BV}}
     \|g\|_{\infty} . \]
  Indeed, multiplying $g$ by smooth cutoffs on increasing scales and
  subsequently mollifying, we obtain a sequence $(g_n)_n \subseteq
  C_c^{\infty} (\mathbb{R})$ with $\|g_n \|_{\infty} \leqslant \|g\|_{\infty}$
  and $g_n' \to g'$ in $L^2 (\mathbb{R})$. The claim follows by continuity of
  Gaussian translations in probability.

  Let $\Pi_n$ be the orthogonal projection in $L^2 (\mathbb{R})$ onto the
  space of step functions on the dyadic partition of $[- n, n]$ of mesh $2^{-
  n}$, extended by zero outside $[- n, n]$. For $g \in C_c^{\infty}
  (\mathbb{R})$ we have
  \[ \Pi_n g' = (\mathcal{I}_n g)', \]
  where $\mathcal{I}_n g$ denotes the piecewise linear interpolation of $g$ on
  the partition, extended constantly outside $[- n, n]$. In particular,
  $\|\mathcal{I}_n g\|_{\infty} \leqslant \|g\|_{\infty}$.

  Let $j \in C_c^{\infty} (\mathbb{R})$ be an even probability density, set
  $j_{1 / n} = nj (n \cdot)$, and define
  \[ A_n f \coloneqq e^{- 1 / n} j_{1 / n} \ast (\Pi_n f), \qquad F_n \coloneqq
     \Gamma (A_n) F, \]
  where $\Gamma (A_n)$ is the second quantization of $A_n$, see
  Appendix~\ref{sec:second-quantization}. Since $A_n$ has finite rank, $\|A_n
  \| < 1$, $\mathrm{ran} (A_n) \subseteq C_c^{\infty} (\mathbb{R})$ and $A_n
  \to \mathrm{id}$ strongly on $L^2 (\mathbb{R})$, we obtain from
  Appendix~\ref{sec:second-quantization} that
  \[ F_n \in \mathcal{C}, \qquad \|F_n \|_{\infty} \leqslant \|F\|_{\infty},
     \qquad F_n \to F \quad \text{in } L^2 (\mu) . \]
  Moreover, by \eqref{eq:second-quantization-shift} in
  Appendix~\ref{sec:second-quantization},
  \begin{align*}
    \|F_n (\cdot + g') - F_n \|_{\infty} & \leqslant \|F (\cdot + e^{- 1 / n}
    \Pi_n (j_{1 / n} \ast g')) - F\|_{\infty}\\
    & \leqslant [F]_{\mathrm{BV}} \|e^{- 1 / n} \mathcal{I}_n (j_{1 / n}
    \ast g) \|_{\infty}\\
    & \leqslant [F]_{\mathrm{BV}} \|g\|_{\infty},
  \end{align*}
  which concludes the proof.
\end{proof}

We conclude this subsection by showing that the one-sided BV seminorms
introduced in Definition~\ref{def:selection-order} are intrinsic.

\begin{lemma}
  \label{lem:selection-mollifier}
  Let $F \in L^{\infty} (\mu)$ with
  $[F]_{\mathrm{BV}} < \infty$. Then $[F]_{\mathrm{BV}, \downarrow}$ is
  independent of the choice of the mollifier $j$ and
  \[ [F]_{\mathrm{BV}, \downarrow} = \lim_{\varepsilon \downarrow 0}
     \int_{\mathbb{R}} \mathbb{E} [A_{\varepsilon}^{\downarrow} F (x)] \mathd
     x. \]
  The corresponding statement holds for $[F]_{\mathrm{BV}, \uparrow}$.
\end{lemma}

\begin{proof}
  Let $\tilde{j}$ be another even smooth probability density supported in $[-
  1, 1]$ and denote the corresponding essential supremum by
  $\tilde{A}_{\varepsilon}^{\downarrow} F$. Let $(\delta_n)_n$ be a sequence
  decreasing to zero. Fix $\varepsilon \in (0, 1)$, $x \in \mathbb{R}$ and a
  nonnegative $h \in C_c^{\infty} (\mathbb{R})$ with $\mathrm{supp} (h) \cap
  I_{\varepsilon, x} = \emptyset$. Since $\mathrm{dist} (\mathrm{supp} (h),
  I_{\varepsilon, x}) > 0$, we have for all sufficiently large $n$
  \[ \mathrm{supp} (h) \cap I_{\delta_n, y} = \emptyset \qquad \text{for all }
     y \in I_{\varepsilon, x} . \]
  Consequently, almost surely,
  \begin{align*}
    |D_{j_{\varepsilon, x}'} F (u + h') | & = \left| \int_{\mathbb{R}}
    j_{\varepsilon, x} (z) (- \partial_x D F) (u + h', \mathd z) \right|\\
    & = \lim_{n \to \infty} \left| \int_{\mathbb{R}} j_{\varepsilon, x} (y)
    \int_{\mathbb{R}} \tilde{j}_{\delta_n, y} (z) (- \partial_x D F) (u + h',
    \mathd z) \mathd y \right|\\
    & \leqslant \liminf_{n \to \infty} \int_{\mathbb{R}} j_{\varepsilon, x}
    (y) \tilde{A}_{\delta_n}^{\downarrow} F (y, u) \mathd y,
  \end{align*}
  where the second equality follows from the uniform convergence of
  $\tilde{j}_{\delta_n} \ast j_{\varepsilon, x}$ to $j_{\varepsilon, x}$ and
  the last step follows from the definition of
  $\tilde{A}_{\delta_n}^{\downarrow} F$ and Fubini's theorem.

  Since the right hand side is independent of $h$, taking the essential
  supremum gives
  \[ A_{\varepsilon}^{\downarrow} F (x, u) \leqslant \liminf_{n \to \infty}
     \int_{\mathbb{R}} j_{\varepsilon, x} (y)
     \tilde{A}_{\delta_n}^{\downarrow} F (y, u) \mathd y. \]
  Therefore, by Fatou's lemma and Fubini's theorem,
  \begin{align*}
    \int_{\mathbb{R}} \mathbb{E} [A_{\varepsilon}^{\downarrow} F (x)] \mathd x
    & \leqslant \liminf_{n \to \infty} \int_{\mathbb{R}} \mathbb{E}
    [\tilde{A}_{\delta_n}^{\downarrow} F (y)] \mathd y.
  \end{align*}

  Taking the supremum over $\varepsilon \in (0, 1)$ and using that
  $(\delta_n)_n$ was arbitrary, we obtain
  \[ [F]_{\mathrm{BV}, \downarrow} \leqslant \liminf_{\delta \downarrow 0}
     \int_{\mathbb{R}} \mathbb{E} [\tilde{A}_{\delta}^{\downarrow} F (y)]
     \mathd y. \]
  Taking $\tilde{j} = j$ proves the claimed limit identity. Interchanging $j$
  and $\tilde{j}$ proves independence of the mollifier. The claim for
  $[F]_{\mathrm{BV}, \uparrow}$ follows by conjugation with $J$.
\end{proof}

\subsection{Weak pairing with the Burgers generator}\label{app:weak-pairing}

Here we prove Lemma~\ref{lem:selection-trace}.

\begin{restatedlemma}
  Let $s \in (0, 1 / 2)$, let $F \in L^2 (\mu)$ with $[F]_{\mathrm{BV}} <
  \infty$, and let $V \in \mathcal{P}$. Then the pairing $\langle F, GV
  \rangle = \lim_{\varepsilon \rightarrow 0} \langle F, G_{\varepsilon} V
  \rangle$ is well defined, and it satisfies
  \[ | \langle F, GV \rangle | \lesssim_s (\|F\|_{L^2 (\mu)} +
     [F]_{\mathrm{BV}}) \|V\|_{\mathcal{H}^{1 + s}_2} . \]
  In particular, it extends continuously to $V \in \mathcal{H}^{1 + s}_2$.

  Moreover, if $F_n \to F$ weakly in $L^2 (\mu)$ and $\sup_n
  [F_n]_{\mathrm{BV}} < \infty$, then
  \[ \langle F_n, GV \rangle \longrightarrow \langle F, GV \rangle \]
  for all $V \in \mathcal{H}^{1 + s}_2$.
\end{restatedlemma}

\begin{proof}
  Write
  \[ \delta_f Y \coloneqq \delta (fY) = u (f) Y - D_f Y \]
  for the adjoint of $D_f$. Then, using that $u (f) = \delta_f + D_f$ and that
  $D_f \delta_f = \delta_f D_f + \| f \|_{L^2}^2$:
  \begin{align*}
    G_{\varepsilon} V & = - \int_{\mathbb{R}} (u (j_{\varepsilon, x})^2 -
    \| j_{\varepsilon} \|_{L^2}^2) \partial_x D_x V \mathd x\\
    & = - \int_{\mathbb{R}} \delta_{j_{\varepsilon, x}}^2 \partial_x D_x V
    \mathd x - 2 \int_{\mathbb{R}} \delta_{j_{\varepsilon, x}}
    D_{j_{\varepsilon, x}} \partial_x D_x V \mathd x - \int_{\mathbb{R}}
    D_{j_{\varepsilon, x}}^2 \partial_x D_x V \mathd x.
  \end{align*}
  We denote the first term by $G_{\varepsilon}^+ V$. For $V \in \mathcal{P}$
  the second term converges in $L^2 (\mu)$ to $G^- V$ by smoothness of the
  chaos kernels of $V$, and the last term converges in $L^2 (\mu)$ to
  \[ - \int_{\mathbb{R}} (\partial_1 D^3 V) (x, x, x) \mathd x = - \frac{1}{3}
     \int_{\mathbb{R}} \partial_x (D^3 V (x, x, x)) \mathd x = 0, \]
  by symmetry of the third Malliavin derivative.

  Moreover, by the estimate on $G^-$ from Section~\ref{sec:setup} and
  Lemma~\ref{lem:BV-to-Sobolev},
  \[ | \langle F, G^- V \rangle | \leqslant \|F\|_{\mathcal{H}^{1 / 2 - s}_0}
     \|G^- V\|_{\mathcal{H}^{- 1 / 2 + s}_0} \lesssim_s (\|F\|_2 +
     [F]_{\mathrm{BV}}) \|V\|_{\mathcal{H}^{1 + s}_2} . \]
  It remains to consider $G_{\varepsilon}^+ V$. We first assume that $V$ is
  supported on the Wiener chaoses of orders $N, \ldots, 2 N - 1$ for some $N
  \in 2^{\mathbb{N}_0}$. Set
  \[ h_{\varepsilon, x} = j_{\varepsilon, x} - j_{2 \varepsilon, x}, \qquad
     k_{\varepsilon, x} = j_{\varepsilon, x} + j_{2 \varepsilon, x} . \]
  Since $\delta_f \delta_g = \delta_g \delta_f$, we have
  \[ \delta_{j_{\varepsilon, x}}^2 - \delta_{j_{2 \varepsilon, x}}^2 =
     \delta_{h_{\varepsilon, x}} \delta_{k_{\varepsilon, x}} . \]
  Consequently, by \eqref{eq:selection-ibp},
  \begin{align*}
    & \langle F, (G_{\varepsilon}^+ - G_{2 \varepsilon}^+) V \rangle\\
    & \quad = - \int_{\mathbb{R}} \mathbb{E} [F \delta_{h_{\varepsilon, x}}
    \delta_{k_{\varepsilon, x}} \partial_x D_x V] \mathd x\\
    & \quad = - \int_{\mathbb{R}} \mathbb{E} [D_{h_{\varepsilon, x}} F
    \delta_{k_{\varepsilon, x}} \partial_x D_x V] \mathd x.
  \end{align*}

  Here we used that $h_{\varepsilon, x}$ has a smooth compactly supported
  primitive, since $\int_{\mathbb{R}} h_{\varepsilon} = 0$.

  Since $\delta_{k_{\varepsilon, x}} \partial_x D_x V$ is supported on chaoses
  of order at most $2 N$, hypercontractivity and Proposition~1.3.1 in
  \cite{Nualart2006} give for $p = 2 (1 + s / N)$
  \begin{align*}
    \| \delta_{k_{\varepsilon, x}} \partial_x D_x V\|_{L^p (\mu)} & \leqslant
    (p - 1)^N \| \delta_{k_{\varepsilon, x}} \partial_x D_x V\|_{L^2 (\mu)}\\
    & \leqslant e^{2 s} \|k_{\varepsilon} \|_{L^2} \|(1 +\mathcal{N})^{1 /
    2} \partial_x D_x V\|_{L^2 (\mu)}\\
    & \lesssim N^{1 / 2} \varepsilon^{- 1 / 2} \| \partial_x D_x V\|_{L^2
    (\mu)},
  \end{align*}
  where we used that $(p - 1)^N = (1 + 2 s / N)^N \leqslant e^{2 s}$. On the
  other hand, for $1 / p + 1 / p' = 1$ and
  \[ H_{\varepsilon} (x) \coloneqq \int_{- \infty}^x h_{\varepsilon} (y) \mathd
     y, \]
  we have $H_{\varepsilon} = H_1 (\cdot / \varepsilon)$ and therefore
  \[ \|H_{\varepsilon} \|_{L^{p'}} = \varepsilon^{1 / p'} \|H_1 \|_{L^{p'}}
     \lesssim \varepsilon^{1 / p'} . \]
  Since $D_{h_{\varepsilon, x}} F = (H_{\varepsilon} \ast \partial_x D F)
  (x)$, we obtain by Young's inequality and Lemma~\ref{lem:malliavin-BV-bound}
  almost surely
  \begin{align*}
    \|D_{h_{\varepsilon, x}} F\|_{L^{p'}_x} & \leqslant \|H_{\varepsilon}
    \|_{L^{p'}} \| \partial_x DF\|_{\mathcal{M} (\mathbb{R})} \lesssim
    \varepsilon^{1 / p'} [F]_{\mathrm{BV}} .
  \end{align*}

  Combining these estimates with H{\"o}lder's inequality gives
  \begin{align*}
    | \langle F, (G_{\varepsilon}^+ - G_{2 \varepsilon}^+) V \rangle | &
    \leqslant \|D_{h_{\varepsilon, x}} F\|_{L^{p'} (\mu \otimes \mathd x)} \|
    \delta_{k_{\varepsilon, x}} \partial_x D_x V\|_{L^p (\mu \otimes \mathd
    x)}\\
    & \lesssim \varepsilon^{1 / p' - 1 / 2} N^{1 / 2} [F]_{\mathrm{BV}} \|
    \partial_x D_x V\|_{L^p_x L^2 (\mu)} .
  \end{align*}

  Since $2 \leqslant p \leqslant 2 (1 + s)$ and $\frac{1}{2} - \frac{1}{2 (1 +
  s)} < s$, Sobolev embedding and interpolation with $L^2$ and $L^{2 (1 + s)}$
  give, uniformly in $N$,
  \[ \| \partial_x D_x V\|_{L^p_x L^2 (\mu)} \lesssim_s \| \partial_x D_x
     V\|_{H^s_x L^2 (\mu)} \leqslant \|V\|_{\mathcal{H}^{1 + s}_0} . \]
  The last bound follows by the chaos isometry and symmetry of the kernels,
  since $\sum_i k_i^2 (1 + k_i^2)^s \leqslant (1 + \sum_i k_i^2)^{1 + s}$.

  Altogether we obtain
  \begin{equation}
    \label{eq:selection-dyadic} | \langle F, (G_{\varepsilon}^+ - G_{2
    \varepsilon}^+) V \rangle | \lesssim_s \varepsilon^{s / (2 (N + s))} N^{1
    / 2} [F]_{\mathrm{BV}} \|V\|_{\mathcal{H}^{1 + s}_0} .
  \end{equation}
  Since
  \[ \sum_{\ell = 1}^{\infty} 2^{- \ell s / (2 (N + s))} = \frac{1}{2^{s / (2
     (N + s))} - 1} \lesssim_s N, \]
  the limit
  \[ \langle F, G^+ V \rangle = \lim_{\ell \to \infty} \langle F, G_{2^{-
     \ell}}^+ V \rangle \]
  exists and satisfies
  \begin{align*}
    | \langle F, G^+ V \rangle | & \leqslant | \langle F, G_1^+ V \rangle |
    + C_s N^{3 / 2} [F]_{\mathrm{BV}} \|V\|_{\mathcal{H}^{1 + s}_0}\\
    & \lesssim C_s N^{3 / 2} (\|F\|_2 + [F]_{\mathrm{BV}})
    \|V\|_{\mathcal{H}^{1 + s}_0},
  \end{align*}
  where the second step follows from estimate~(9) in \cite{Gubinelli2020}
  (more precisely from a small adaptation of that estimate, because here we
  only mollify $u$ before squaring, but not the square itself). The estimate
  \eqref{eq:selection-dyadic} holds with $2 \varepsilon$ replaced by any $\eta
  \in [\varepsilon, 2 \varepsilon]$, also for a second mollifier at scale
  $\eta$. Indeed, the difference of the two kernels has integral zero and its
  primitive is uniformly bounded and supported in $[- 2 \varepsilon, 2
  \varepsilon]$. Thus the limit as $\varepsilon \rightarrow 0$ exists and is
  independent of the mollifier.

  For general $V \in \mathcal{P}$ set $V_N = \mathbf{1}_{[N, 2 N)}
  (\mathcal{N}) V$. Summing over dyadic $N$ and applying Cauchy--Schwarz using
  that $\sum_{N \in 2^{\mathbb{N}_0}} N^{- 1} < \infty$, we obtain
  \begin{align*}
    | \langle F, G^+ V \rangle | & \lesssim_s (\|F\|_2 + [F]_{\mathrm{BV}})
    \sum_{N \in 2^{\mathbb{N}_0}} N^{3 / 2} \|V_N \|_{\mathcal{H}^{1 + s}_0}\\
    & \lesssim_s (\|F\|_2 + [F]_{\mathrm{BV}}) \left( \sum_{N \in
    2^{\mathbb{N}_0}} N^4 \|V_N \|_{\mathcal{H}^{1 + s}_0}^2 \right)^{1 / 2}\\
    & \lesssim_s (\|F\|_2 + [F]_{\mathrm{BV}}) \|V\|_{\mathcal{H}^{1 + s}_2}
    .
  \end{align*}

  This proves \eqref{eq:selection-trace}.

  Finally, let $F_n \to F$ weakly in $L^2 (\mu)$ with $\sup_n
  [F_n]_{\mathrm{BV}} < \infty$. This bound passes to $F$, since for every
  fixed $g$ the Cameron--Martin formula gives continuity of translation by
  $g'$ from $L^2 (\mu)$ to $L^1 (\mu)$, and bounded balls of $L^{\infty}
  (\mu)$ are weakly closed in $L^1 (\mu)$. By Lemma~\ref{lem:BV-to-Sobolev} we
  also have weak convergence in $\mathcal{H}^{1 / 2 - s}_0$, which gives
  convergence of the pairing with $G^- V$. For $V \in \mathcal{P}$ and fixed
  $\varepsilon > 0$ we have $G_{\varepsilon}^+ V \in L^2 (\mu)$ and therefore
  \[ \langle F_n, G_{\varepsilon}^+ V \rangle \longrightarrow \langle F,
     G_{\varepsilon}^+ V \rangle . \]
  Since $V$ has a finite chaos expansion, \eqref{eq:selection-dyadic} allows
  us to send $\varepsilon \downarrow 0$ uniformly in $n$. The claim for
  general $V \in \mathcal{H}^{1 + s}_2$ follows by density and
  \eqref{eq:selection-trace}.
\end{proof}

\subsection{Second quantization}\label{sec:second-quantization}

We briefly recall some properties of second quantization, see Section~1.4
of~\cite{Maas2009} or~\cite{Janson1997} for background. Let $A$ be a
contraction on $L^2 (\mathbb{R})$. Its second quantization is the operator
$\Gamma (A)$ on $L^2 (\mu)$ defined by
\[ \Gamma (A) F \coloneqq \sum_{n \geqslant 0} I_n (A^{\otimes n} f_n), \qquad
   F = \sum_{n \geqslant 0} I_n (f_n) . \]
By the chaos isometry, $\Gamma (A)$ is a contraction on $L^2 (\mu)$ and for
any two contractions $A, B$ we have
\[ \Gamma (A B) = \Gamma (A) \Gamma (B), \qquad \Gamma (A)^{\ast} = \Gamma
   (A^{\ast}), \qquad \Gamma (\mathrm{id}) = \mathrm{id} . \]
Moreover, if $A_n \to A$ strongly on $L^2 (\mathbb{R})$, then $\Gamma (A_n)
\to \Gamma (A)$ strongly on $L^2 (\mu)$, as follows by first considering
finite linear combinations of tensor products and then using density.

For a cylinder function $F (u) = \varphi (u (f_1), \ldots, u (f_d)) \in L^2
(\mu)$ we have the Mehler formula
\begin{equation}
  \label{eq:second-quantization-mehler} \Gamma (A) F (u) = \int_{\mathbb{R}^d}
  \varphi ((u (A f_i))_{i = 1}^d + z) \gamma_Q (\mathd z),
\end{equation}
where $\gamma_Q$ denotes the centred Gaussian measure with covariance
\[ Q_{ij} = \langle f_i, f_j \rangle - \langle Af_i, Af_j \rangle . \]
Indeed, for the Wick exponential
\[ \mathcal{E} (f) \coloneqq \exp \left( u (f) - \frac{1}{2} \|f\|_{L^2}^2
   \right) = \sum_{n \geqslant 0} \frac{1}{n!} I_n (f^{\otimes n}) \]
we have $\Gamma (A) \mathcal{E} (f) =\mathcal{E} (Af)$, which agrees with the
right hand side of \eqref{eq:second-quantization-mehler} by the formula for
Gaussian exponential moments. The general case follows by density of the
linear span of the Wick exponentials and Jensen's inequality, since for $z
\sim \gamma_Q$ independent of $u$ the vector $(u (Af_i))_{i = 1}^d + z$ has
the same law as $(u (f_i))_{i = 1}^d$.

In particular, $\Gamma (A)$ is positivity preserving, preserves $\mu$ and
extends to a contraction on $L^p (\mu)$ for every $p \in [1, \infty]$.
Moreover, for every $g \in L^2 (\mathbb{R})$,
\begin{equation}
  \label{eq:second-quantization-shift} (\Gamma (A) F) (u + g) = \Gamma (A) (F
  (\cdot + A^{\ast} g)) (u) .
\end{equation}
This follows directly from \eqref{eq:second-quantization-mehler} for cylinder
functions and extends to $F \in L^2 (\mu)$ by continuity of Cameron--Martin
translations from $L^2 (\mu)$ to $L^1 (\mu)$.

We recall two particular cases. If $\Pi$ is an orthogonal projection on $L^2
(\mathbb{R})$, then
\[ \Gamma (\Pi) F =\mathbb{E} [F \mid \sigma (u (f) : f \in \mathrm{ran}
   (\Pi))], \]
which follows from the independence of the white noise on $\mathrm{ran} (\Pi)$
and its orthogonal complement. Furthermore, the Ornstein--Uhlenbeck semigroup
is given by
\[ e^{- t\mathcal{N}} = \Gamma (e^{- t} \mathrm{id}), \qquad t \geqslant 0. \]
Finally, if $A$ has finite rank, $\|A\| < 1$ and $\mathrm{ran} (A) \subseteq
C_c^{\infty} (\mathbb{R})$, then
\[ \Gamma (A) L^{\infty} (\mu) \subseteq \mathcal{C}. \]
Indeed, let $\Pi$ be the orthogonal projection onto $\mathrm{ran} (A^{\ast})$.
Since $\Pi A^{\ast} = A^{\ast}$ and therefore $A = A \Pi$, we have $\Gamma (A)
F = \Gamma (A) \Gamma (\Pi) F$. Writing $\Gamma (\Pi) F = \varphi (u (e_1),
\ldots, u (e_d))$ for an orthonormal basis $(e_i)_{i = 1}^d$ of $\mathrm{ran}
(A^{\ast})$ and a bounded measurable function $\varphi$, the covariance matrix
in \eqref{eq:second-quantization-mehler} satisfies
\[ Q \geqslant (1 -\|A\|^2) \mathrm{id} . \]
Thus convolution with $\gamma_Q$ yields a function in $C_b^{\infty}
(\mathbb{R}^d)$, and $A e_i \in C_c^{\infty} (\mathbb{R})$ for all $i$.

\begin{lemma}[Regularization]
  \label{lem:regularization}
  Let $j \in C_c^{\infty} (\mathbb{R})$ be an even
  probability density supported in $[- 1, 1]$, set $j_{\varepsilon} =
  \varepsilon^{- 1} j (\varepsilon^{- 1} \cdot)$ for $\varepsilon > 0$ and
  denote convolution with $j_{\varepsilon}$ by $J_{\varepsilon}$. Then the
  following properties hold.
  \begin{enumerate}
    \item\label{it:smoothing-contraction}
    The operator $\Gamma (J_{\varepsilon})$ is self-adjoint, positivity
    preserving, preserves $\mu$ and is a contraction on $L^p (\mu)$ for every
    $p \in [1, \infty]$. It maps $\mathcal{C}$ into $\mathcal{C}$, commutes
    with $L_0$ and with $J$, and converges strongly to the identity on $L^2
    (\mu)$ as $\varepsilon \downarrow 0$.

    \item\label{it:smoothing-regularity}
    It maps $L^2 (\mu)$ to $\mathcal{H}^s_0$ for every $s \geqslant 0$.

    \item\label{it:smoothing-shift}
    For every $F \in L^2 (\mu)$ and $h \in L^2 (\mathbb{R})$,
    \begin{equation}
      \label{eq:T-eps-shift} (\Gamma (J_{\varepsilon}) F) (u + h) = \Gamma
      (J_{\varepsilon}) (F (\cdot + J_{\varepsilon} h)) (u) .
    \end{equation}
    If $h = g'$ for a bounded Lipschitz function $g$, then $J_{\varepsilon} h
    = (J_{\varepsilon} g)'$, where $\|J_{\varepsilon} g\|_{\infty} \leqslant
    \|g\|_{\infty}$ and $\mathrm{osc} (J_{\varepsilon} g) \leqslant
    \mathrm{osc} (g)$. If $g \geqslant 0$, then $J_{\varepsilon} g \geqslant
    0$. If $g$ vanishes on a neighbourhood of $[x - 2 \varepsilon, x + 2
    \varepsilon]$, then $J_{\varepsilon} g$ vanishes on a neighbourhood of $[x
    - \varepsilon, x + \varepsilon]$.

    \item\label{it:smoothing-bv}
    Let $F \in L^2 (\mu)$ with $[F]_{\mathrm{BV}} < \infty$. Then
    $[\Gamma (J_{\varepsilon}) F]_{\mathrm{BV}} \leqslant [F]_{\mathrm{BV}}$
    and the measure $- \partial_x D \Gamma (J_{\varepsilon}) F$ has the
    density
    \begin{equation}
      \label{eq:selection-regularization} - \partial_x D_x \Gamma
      (J_{\varepsilon}) F = \Gamma (J_{\varepsilon}) (j_{\varepsilon} \ast (-
      \partial_x DF)) (x) .
    \end{equation}
    \item For $F$ as in (\ref{it:smoothing-bv}),
    \begin{equation}
      \label{eq:semigroup-smoothing} \langle F, (1 - \Gamma (J_{\varepsilon}))
      F \rangle \leqslant \varepsilon [F]_{\mathrm{BV}}^2, \qquad \|
      \partial_x D \Gamma (J_{\varepsilon}) F\|_{L_x^{\infty}
      L_{\mu}^{\infty}} \leqslant \varepsilon^{- 1} \|j\|_{\infty}
      [F]_{\mathrm{BV}} .
    \end{equation}
  \end{enumerate}
\end{lemma}

\begin{proof}
  Since $j$ is an even probability density, $J_{\varepsilon}$ is a
  self-adjoint contraction on $L^2 (\mathbb{R})$ which converges strongly to
  the identity. The first sentence of (\ref{it:smoothing-contraction}) and the strong convergence therefore
  follow from the properties of second quantization recalled above. By the
  Mehler formula~\eqref{eq:second-quantization-mehler}, $\Gamma
  (J_{\varepsilon})$ maps $\mathcal{C}$ into $\mathcal{C}$, since
  $J_{\varepsilon}$ preserves $C_c^{\infty} (\mathbb{R})$ and convolution with
  a Gaussian measure preserves $C_b^{\infty} (\mathbb{R}^d)$. On the $n$-th
  chaos $L_0$ acts on the kernel as the Laplacian, $J$ as multiplication by
  $(- 1)^n$ and $\Gamma (J_{\varepsilon})$ as $J_{\varepsilon}^{\otimes n}$.
  These operations commute.

  For (\ref{it:smoothing-regularity}) we use the Fourier transform. For every integer $m \geqslant 1$
  there is $c_m > 0$ such that $| \hat{j} (k) | \leqslant (1 + c_m k^2)^{-
  m}$, so on the $n$-th chaos
  \[ \prod_{i = 1}^n | \hat{j} (\varepsilon k_i) | \leqslant \left( 1 + c_m
     \varepsilon^2 \sum_{i = 1}^n k_i^2 \right)^{- m} . \]
  The identity~\eqref{eq:T-eps-shift} is~\eqref{eq:second-quantization-shift}
  with $A = A^{\ast} = J_{\varepsilon}$. The remaining claims in (\ref{it:smoothing-shift}) hold
  because $J_{\varepsilon} g (y)$ is an average of the values of $g$ on $[y -
  \varepsilon, y + \varepsilon]$.

  Let $F$ be as in (\ref{it:smoothing-bv}) and $g \in C_c^{\infty} (\mathbb{R})$. Then
  $J_{\varepsilon} g \in C_c^{\infty} (\mathbb{R})$, and
  by~\eqref{eq:T-eps-shift} and contractivity on $L^{\infty} (\mu)$,
  \[ \| \Gamma (J_{\varepsilon}) F (\cdot + g') - \Gamma (J_{\varepsilon})
     F\|_{\infty} \leqslant \|F (\cdot + (J_{\varepsilon} g)') - F\|_{\infty}
     \leqslant [F]_{\mathrm{BV}} \|g\|_{\infty} . \]
  This is the bound on the BV seminorm. Differentiating \eqref{eq:T-eps-shift}
  weakly in the direction $g'$ gives
  \[ D_{g'} \Gamma (J_{\varepsilon}) F = \Gamma (J_{\varepsilon})
     D_{(J_{\varepsilon} g)'} F. \]
  Indeed, the difference quotient is uniformly bounded and its weak limit is
  identified by \eqref{eq:selection-ibp}. By
  Lemma~\ref{lem:malliavin-BV-bound} and evenness of $j$,
  \[ D_{(J_{\varepsilon} g)'} F = \langle - \partial_x DF, J_{\varepsilon} g
     \rangle = \int_{\mathbb{R}} g (x) (j_{\varepsilon} \ast (- \partial_x
     DF)) (x) \mathd x, \]
  which gives~\eqref{eq:selection-regularization}. Moreover $|j_{\varepsilon}
  \ast (- \partial_x DF) | \leqslant \|j_{\varepsilon} \|_{\infty}
  [F]_{\mathrm{BV}}$ almost surely, again by
  Lemma~\ref{lem:malliavin-BV-bound}. Contractivity on $L^{\infty} (\mu)$ then
  gives the second estimate in~\eqref{eq:semigroup-smoothing}.

  It remains to prove the first estimate in~\eqref{eq:semigroup-smoothing}.
  Let first $F \in \mathcal{C}$. Writing $F = \sum_{n \geqslant 0} I_n (f_n)$
  and using that $1 - \prod_{i = 1}^n a_i \leqslant \sum_{i = 1}^n (1 - a_i)$
  for $a_i \in [- 1, 1]$, we obtain
  \begin{align*}
    \langle F, (1 - \Gamma (J_{\varepsilon})) F \rangle & = \sum_{n \geqslant
    1} n! \int_{\mathbb{R}^n} \left( 1 - \prod_{i = 1}^n \hat{j} (\varepsilon
    k_i) \right) | \hat{f}_n (k_{1 : n}) |^2 \mathd k_{1 : n}\\
    & \leqslant \sum_{n \geqslant 1} n!n \int_{\mathbb{R}^n} (1 - \hat{j}
    (\varepsilon k_1)) | \hat{f}_n (k_{1 : n}) |^2 \mathd k_{1 : n}\\
    & = \frac{1}{2} \int_{\mathbb{R}} j_{\varepsilon} (x) \int_{\mathbb{R}}
    \mathbb{E} [|D_{y + x} F - D_y F|^2] \mathd y \mathd x,
  \end{align*}
  where we used symmetry of the chaos kernels and Plancherel's theorem
  together with
  \[ \frac{1}{2} \int_{\mathbb{R}} j_{\varepsilon} (x) |e^{2 \pi ikx} - 1|^2
     \mathd x = \int_{\mathbb{R}} j_{\varepsilon} (x) (1 - \cos (2 \pi k x))
     \mathd x = 1 - \hat{j} (\varepsilon k), \]
  since $j_{\varepsilon}$ is an even probability density. By
  Lemma~\ref{lem:malliavin-BV-bound},
  \[ \|D_{\cdot + x} F - DF\|_{L^{\infty} (\mathbb{R})} \leqslant
     [F]_{\mathrm{BV}}, \qquad \|D_{\cdot + x} F - D F\|_{L^1 (\mathbb{R})}
     \leqslant |x| [F]_{\mathrm{BV}} \]
  almost surely. Since $\int_{\mathbb{R}} j_{\varepsilon} (x) |x| \mathd x
  \leqslant \varepsilon$, this gives the estimate for $F \in \mathcal{C}$. For
  general $F$, the truncations $F^M = (F \wedge M) \vee (- M)$ satisfy
  $[F^M]_{\mathrm{BV}} \leqslant [F]_{\mathrm{BV}}$ and converge to $F$ in
  $L^2 (\mu)$. By Lemma~\ref{lem:BV-approximation} each of them is the limit
  in $L^2 (\mu)$ of cylinder functions whose BV seminorm is at most
  $[F]_{\mathrm{BV}}$. The estimate passes to the limit since its left hand
  side is continuous on $L^2 (\mu)$.
\end{proof}

\bibliographystyle{plain}
\bibliography{all}

\end{document}